\documentclass[10pt,a4paper]{article}
\usepackage{amsfonts,amssymb,amsmath,amsthm,mathtools}
\usepackage{aliascnt}
\usepackage{needspace}
\usepackage[margin=25mm]{geometry}
\usepackage[english]{babel}
\usepackage[T1]{fontenc}
\usepackage{lmodern}
\usepackage{microtype}
\ifdefined\pdfglyphtounicode
  \begingroup
  \def\mapdelimiter#1#2{\pdfglyphtounicode{#1big}{#2}\pdfglyphtounicode{#1Big}{#2}%
    \pdfglyphtounicode{#1bigg}{#2}\pdfglyphtounicode{#1Bigg}{#2}}
  \mapdelimiter{parenleft}{0028}\mapdelimiter{parenright}{0029}
  \mapdelimiter{bracketleft}{005B}\mapdelimiter{bracketright}{005D}
  \mapdelimiter{braceleft}{007B}\mapdelimiter{braceright}{007D}
  \mapdelimiter{radical}{221A}
  \pdfglyphtounicode{vextendsingle}{007C}\pdfglyphtounicode{vextenddouble}{2016}
  \pdfglyphtounicode{summationtext}{2211}\pdfglyphtounicode{summationdisplay}{2211}
  \pdfglyphtounicode{integraltext}{222B}\pdfglyphtounicode{integraldisplay}{222B}
  \pdfglyphtounicode{productdisplay}{220F}\pdfglyphtounicode{tildewide}{02DC}
  \endgroup
\fi
\usepackage[bookmarksnumbered=true,bookmarksopen=false]{hyperref}
\usepackage[nameinlink,capitalize]{cleveref}
\usepackage{url}
\hypersetup{
  colorlinks=true,
  linkcolor=blue,
  citecolor=blue,
  urlcolor=blue,
  pdftitle={A quantitative functional central limit theorem for kinetic Coulomb and Riesz systems with velocity diffusion},
  pdfauthor={Juntao Wu, Jiangwei Zhang},
  pdfsubject={Functional central limit theorem for kinetic systems with singular interactions},
  pdfkeywords={Coulomb interaction, Riesz potential, Vlasov--Poisson--Fokker--Planck equation, Gaussian fluctuations, Wasserstein distance},
  pdfdisplaydoctitle=true
}
\numberwithin{equation}{section}

\newcommand{\R}{\mathbb R}
\newcommand{\N}{\mathbb N}
\newcommand{\Pp}{\mathbb P}
\newcommand{\E}{\mathbb E}
\newcommand{\dd}{\,\mathrm d}
\newcommand{\ind}{\mathbf 1}
\newcommand{\TV}{\mathrm{TV}}
\DeclareMathOperator{\Div}{div}
\DeclareMathOperator{\Law}{Law}
\DeclareMathOperator{\supp}{supp}

\theoremstyle{plain}
\newtheorem{theorem}{Theorem}[section]

\newaliascnt{corollary}{theorem}
\newtheorem{corollary}[corollary]{Corollary}
\aliascntresetthe{corollary}
\newaliascnt{proposition}{theorem}
\newtheorem{proposition}[proposition]{Proposition}
\aliascntresetthe{proposition}
\newaliascnt{lemma}{theorem}
\newtheorem{lemma}[lemma]{Lemma}
\aliascntresetthe{lemma}
\crefname{theorem}{Theorem}{Theorems}
\Crefname{theorem}{Theorem}{Theorems}
\crefname{proposition}{Proposition}{Propositions}
\Crefname{proposition}{Proposition}{Propositions}
\crefname{lemma}{Lemma}{Lemmas}
\Crefname{lemma}{Lemma}{Lemmas}
\crefname{corollary}{Corollary}{Corollaries}
\Crefname{corollary}{Corollary}{Corollaries}
\crefname{equation}{equation}{equations}
\Crefname{equation}{Equation}{Equations}

\theoremstyle{definition}
\newaliascnt{remark}{theorem}
\newtheorem{remark}[remark]{Remark}
\aliascntresetthe{remark}
\crefname{remark}{Remark}{Remarks}
\Crefname{remark}{Remark}{Remarks}

\begin{document}

\title{\texorpdfstring{\Large\bfseries A quantitative functional central limit theorem\\
for kinetic Coulomb and Riesz systems\\with velocity diffusion}{A quantitative functional central limit theorem for kinetic Coulomb and Riesz systems with velocity diffusion}}

\author{Juntao Wu$^\mathrm{a}$\qquad Jiangwei Zhang$^\mathrm{b}$\thanks{Corresponding author, \texttt{zjwmath@163.com}.}\\[1mm]
{\small\itshape $^\mathrm{a}$ School of Mathematics and Statistics, Wuhan University, Wuhan, Hubei 430072, P. R. China}\\
{\small\itshape $^\mathrm{b}$ Institute of Applied Physics and Computational Mathematics, Beijing 100088, P. R. China}}
\date{}

\maketitle

\begin{abstract}
We prove a quantitative functional central limit theorem for the
empirical measure of a three-dimensional repulsive Coulomb system with
velocity diffusion and no cutoff. For i.i.d. initial data with polynomial
decay in position and Gaussian decay in velocity, the fluctuations
converge to a Gaussian process governed by the linearized
Vlasov--Poisson--Fokker--Planck equation with additive noise. On every
finite time interval, we obtain convergence in the first Wasserstein
distance on path space with any exponent below one quarter. After
subtracting the initial fluctuation propagated by the linearized
equation, we obtain the same rate in mean for the conditional law given
the initial sample. We also establish quantitative estimates for a class
of repulsive Riesz interactions.
\end{abstract}



\section{Introduction}

Let $d\ge2$. We consider a system of $N$ particles in $\R^d$ with
repulsive Riesz interactions and velocity diffusion. The position $X_i(t)$
and velocity $V_i(t)$ of the $i$th particle evolve according to
\begin{equation}\label{eq:intro-riesz-particle}
 \left\{
 \begin{aligned}
  \dd X_i(t)&=V_i(t)\dd t, \qquad X_i(0)=X_i^0,\\
  \dd V_i(t)&=\frac1N\sum_{j\ne i}K(X_i(t)-X_j(t))\dd t
+\sqrt{2\sigma}\dd B_i(t),\qquad V_i(0)=V_i^0,
 \end{aligned}
 \right.
\end{equation}
for $1\le i\le N$. Here $\sigma>0$ and $(B_1,\ldots,B_N)$ is a standard
Brownian motion in $\R^{dN}$ independent of the initial sample. The
interaction potential and force are
\[
 \phi(x)=c_{d,s}|x|^{-s},\qquad
 K(x)=-\nabla\phi(x)=c_{d,s}s\frac{x}{|x|^{s+2}},\qquad x\ne0.
\]
Here $c_{d,s}>0$ and $0<s<d-1$. We set $\phi(0)=+\infty$, $K(0)=0$
and write $\nu=s+1$, $\lambda_*=d-\nu>0$.

Write $Z_i=(X_i,V_i)$ and denote by $F_N(t)$ the joint law of the $N$
particles, with $k$-particle marginal $F_{N,k}(t)$. Unless otherwise
stated, $F_N(0)=F_N^0=f_0^{\otimes N}$ for a probability density $f_0$ on
$\R^{2d}$. The mean-field equation is
\begin{equation}\label{eq:intro-riesz-vpfp}
 \partial_t f+v\cdot\nabla_x f+E_f\cdot\nabla_v f=\sigma\Delta_v f,
 \qquad f|_{t=0}=f_0,
\end{equation}
where
\[
 \rho_f(t,x)=\int_{\R^d}f(t,x,v)\dd v,\qquad
 E_f(t,x)=(K*\rho_f(t))(x).
\]
For $(d,s)=(3,1)$, \eqref{eq:intro-riesz-vpfp} is the repulsive
Vlasov--Poisson--Fokker--Planck equation with $K(x)=c_{3,1}x/|x|^3$
and $\Div E_f=4\pi c_{3,1}\rho_f$ in distributions.

With $z=(x,v)$ and $f_t=f(t,\cdot)$, the empirical measure and its
fluctuations are
\[
 \mu_N(t)=\frac1N\sum_{i=1}^N\delta_{Z_i(t)},\qquad
 \eta_N(t)=\sqrt N\big(\mu_N(t)-f_t\dd z\big).
\]

In the three-dimensional Coulomb case, assume
\eqref{eq:intro-initial-decay}. For every $T>0$ and $m>7$, $\eta_N$
converges in law in $C([0,T];\mathcal H_{-m})$ to the centered Gaussian
process $\eta$ with covariance \eqref{fl:cov}. For the Wasserstein
distance induced by the uniform norm, \Cref{thm:global-coulomb} gives
\[
 W_p\big(\Law_{F_N^0}(\eta_N),\Law(\eta)\big)\le C N^{-\gamma},
 \qquad 1\le p<\frac{12}{7},\qquad 0<\gamma<\frac{12-7p}{20p}.
\]
Let $\mathcal A$ and $\mathcal A_N$ be the linear evolutions of $\eta(0)$
and $\eta_N(0)$, respectively. Then $\eta=\mathcal A+\mathcal G$, where
$\mathcal G$ is Gaussian and independent of $\eta(0)$. The $W_p$ distance
between the conditional law of $\eta_N-\mathcal A_N$ given the initial
sample and $\Law(\mathcal G)$ is $O(N^{-\gamma})$ in $L^p(F_N^0)$.
\Cref{fl:main} treats Riesz forces on intervals where $E_f$ is bounded. In
Section~\ref{sec:correlated}, a common perturbation of order $N^{-1/2}$
preserves the one-particle marginal and adds an independent non-Gaussian
term to the limit (\Cref{thm:mix}).

Braun and Hepp \cite{BraunHepp1977} proved a central limit theorem for
regular Vlasov systems. Fernandez and M\'el\'eard \cite{FernandezMeleard}
studied McKean--Vlasov fluctuations in Hilbert spaces. Wang, Zhao and Zhu
\cite{WangZhaoZhu2023} treated singular first-order systems, including the
planar vortex model. Under regularity and stability assumptions,
with the limiting variance bounded away from zero, Bourguin and
Spiliopoulos \cite[Theorem~2.9]{BourguinSpiliopoulos} obtained a
uniform-in-time $W_1$ rate of order $N^{-1/2}$ for scalar $C_b^7$
observables. For repulsive Coulomb diffusions on the torus in dimensions
two and three, Cecchin and Nikolaev
\cite[Theorem~7.18]{CecchinNikolaev} estimated the weak error for
smooth functionals at a single time, uniformly on finite intervals.

For deterministic Riesz systems, Rosenzweig \cite{Rosenzweig} identified
the fluctuation limit in a range including $0\le s\le0.902$ in dimension
three. Duerinckx and Jabin \cite{DuerinckxJabinFluctuations2026}
derived the linearized Vlasov equation near Gibbs equilibrium. Their
duality method \cite[Theorems~1.1 and~1.4]{DuerinckxJabin2026} identifies
finite-dimensional distributions, covers the planar Coulomb force and
allows non-Gaussian initial fluctuations
\cite[Remark~1.5(c)]{DuerinckxJabin2026}. With velocity diffusion in dimension
three, their hypotheses require a local integrability exponent above
$9/5$. The Coulomb force belongs to $L^p_{\rm loc}$ only
for $p<3/2$.
Hao, Zhang and Zhao
\cite[Assumption~4.1 and Theorems~4.5 and~4.10]{HaoZhangZhao2026}
proved convergence on path space under Kato and Besov assumptions. For
$C_b^2$ functions of finitely many projections against smooth compactly
supported tests, their weak error at a single time is of order $N^{-1/2}$,
uniformly on finite intervals. In the three-dimensional Coulomb case,
$|K|^2$ fails their Kato condition.

For the three-dimensional Coulomb system, Jiang, Qiao, Wu and Zhang
\cite{JQWZ} proved uniform-in-time propagation of chaos for smooth
compactly supported data. Jiang and Wu
\cite[Theorems~2.1 and~2.2]{JiangWuWeighted} obtained total variation
bounds for $0<s<d/2$ under \eqref{eq:intro-initial-decay} on intervals
where $E_f$ is bounded. For bounded real $g$ put $\bar g=g-\langle
f_t,g\rangle$. Exchangeability gives
\begin{equation}\label{eq:exchange}
 \E|\langle\eta_N(t),g\rangle|^2
 =\int\bar g^2\dd F_{N,1}(t)
 +(N-1)\int\bar g^{\otimes2}\dd\big(F_{N,2}(t)-f_t^{\otimes2}\big).
\end{equation}
For $N=1$ the second term is absent. For $N\ge2$, correlations of order
$N^{-1}$ can affect the limiting covariance. In the Coulomb case,
\cite[Theorem~2.2, (2.4)]{JiangWuWeighted} bounds this term in absolute
value by $C_{T,\varepsilon}N^\varepsilon\|g\|_\infty^2$ for
$0<\varepsilon<1$. We identify the covariance through the fluctuation equation.

Diffusion acts in velocity, while the force is singular in position.
Under the product law, if $\rho_f(t,\cdot)\ge c_0>0$ on a ball
$B_R\subset\R^3$, the Coulomb force satisfies
\[
 \iint |K(x-y)|^2\rho_f(t,x)\rho_f(t,y)\dd x\dd y
 \ge 4\pi c_{3,1}^2c_0^2 |B_{R/2}|\int_0^{R/2} r^{-2}\dd r=+\infty .
\]

We use a two-particle backward equation to estimate the time integral of
the quadratic drift. For $w\ne0$, the line $\xi+\tau w$ spends at most $2R/|w|$
units of time in a ball of radius $R$. This gives an $L^{j'}$ bound on
the velocity gradient for $j>2$, $j\lambda_*>d-1$ and $j'=j/(j-1)$.
When the force and gradient involve the same pair, we use cancellation in the
velocity derivative of the Gaussian kernel. For four distinct indices
we apply the Morawetz estimate \cite[Corollary~5.12,
(5.44)]{JiangWuWeighted} to the fourth marginal of an auxiliary system.
Nam and Nguyen \cite{NamNguyen} use a related estimate in their weighted
duality argument.

At finitely many terminal times we couple the martingales with Gaussian
martingales independent of the initial sample. In
\Cref{prop:gaussian-comparison}, a mean square error of order $N^{-b_*}$
for the empirical measure, uniform over scalar tests bounded by one,
gives an $L^4$ bound of order $N^{-b_*/4}$ on the conditional $W_4$
distance. The exponent is sharp in this class of stochastic integrals
(\Cref{cor:outer}, Appendix~\ref{app:stochastic}). For $\mathcal A_N$,
\Cref{thm:iid-path} combines coordinatewise interpolation with the
finite-dimensional estimates of Fang, Su, Wang and Wang \cite{FSWW}.

\section{Main results}

We assume throughout that the initial density $f_0$ satisfies
\begin{equation}\label{eq:intro-initial-decay}
 0\le f_0(x,v)\le C_0\langle x\rangle^{-M}e^{-a_0|v|^2},
 \qquad M>d,\quad a_0>0,
\end{equation}
where $\langle x\rangle=(1+|x|^2)^{1/2}$. Since the initial positions are
almost surely distinct under $F_N^0$,
\cite[Proposition~B.2]{JiangWuWeighted} gives a pathwise unique global
strong solution of \eqref{eq:intro-riesz-particle} without collisions.

A solution with bounded field on $[0,T]$ is a distributional solution
of \eqref{eq:intro-riesz-vpfp} with initial trace $f_0$ such that
\[
 f\in L^\infty(0,T;L^1(\R^{2d})),\qquad
 E_f\in L^\infty((0,T)\times\R^d).
\]
By \cite[Lemma~A.3]{JiangWuWeighted}, $f$ has a representative in
$C([0,T];L^1)$ with $f_t\ge0$ and $\int f_t\dd z=1$.
We identify densities with their associated measures. Write
$z_i=(x_i,v_i)$, $\mathbf z_k=(z_1,\ldots,z_k)$ and similarly for $\mathbf
x_k,\mathbf v_k$. For $n\in L^1(\R^{2d})$ we denote its spatial marginal
by $\rho_n(x)=\int n(x,v)\dd v$. For a finite signed measure $\mu$ we
write
\[
 \langle\mu,g\rangle=\int g\dd\mu,\qquad
 \|\mu\|_{\TV}=\sup_{|\psi|\le1}\left|\int\psi\dd\mu\right|,
\]
where the supremum is over measurable functions.

We work with real-valued functions. Let $(h_n)_{n\ge0}$ be the normalized
Hermite functions on $\R$ and $h_\alpha=\bigotimes_{j=1}^{2d}h_{\alpha_j}$
the corresponding orthonormal basis of $L^2(\R^{2d})$. Here
$\alpha\in\N_0^{2d}$, $\N_0=\{0,1,\ldots\}$ and
$|\alpha|=\sum_{j=1}^{2d}\alpha_j$. For $m>0$ we denote by $\mathcal
H_{-m}$ the completion of $\mathcal S(\R^{2d})$ with respect to the norm
\[
 \|u\|_{\mathcal H_{-m}}^2
 =\sum_\alpha(1+|\alpha|)^{-2m}|\langle u,h_\alpha\rangle|^2 .
\]
We equip $\mathcal X=C([0,T];\mathcal H_{-m})$ with the norm
$\|u\|_{\mathcal X}=\sup_{t\le T}\|u(t)\|_{\mathcal H_{-m}}$ and take
$m>3/2+11d/6$ in the estimates on $\mathcal X$. For probability measures
$P,Q$ on $\mathcal X$ we define
\begin{align*}
 d_{\rm BL}(P,Q)&=\sup_{\|F\|_\infty\le1,\ \operatorname{Lip}(F)\le1}|\langle P-Q,F\rangle|,\\
 W_p(P,Q)&=\inf_{\Law(X)=P,\ \Law(Y)=Q}\big(\E\|X-Y\|_{\mathcal X}^p\big)^{1/p},\qquad 1\le p<\infty .
\end{align*}
The infimum is over all couplings of the two laws.

For $g\in\mathcal S(\R^{2d})$, let $Q_{r,t}g$ be the mild solution of the
backward equation
\[
 (\partial_r+A_r)Q_{r,t}g=0,\qquad Q_{t,t}g=g,
\]
where $A_r$ is the adjoint of the linearized Vlasov--Riesz--Fokker--Planck
operator. For $z=(x,v)$ and $z'=(y,v')$ we have
\begin{equation}\label{lin:operators}
 \begin{aligned}
 L^0g(z)&=v\cdot\nabla_x g(z)+\sigma\Delta_v g(z),\qquad
 L_rg(z)=L^0g(z)+E_f(r,x)\cdot\nabla_v g(z),\\
 \mathcal B_rg(z')&=\int_{\R^{2d}} f_r(z)K(x-y)\cdot\nabla_v g(z)\dd z,
 \qquad A_r=L_r+\mathcal B_r .
 \end{aligned}
\end{equation}
For $g,h\in\mathcal S(\R^{2d})$, Fubini's theorem gives
\[
 \int f_r(z)(K*\rho_h)(x)\cdot\nabla_vg(z)\dd z
 =\int h(z')\,\mathcal B_rg(z')\dd z'.
\]
We construct $Q_{r,t}$ in Section~\ref{lin:section}. With
$\eta_t(g)=\langle\eta(t),g\rangle$, the centered Gaussian process $\eta$
is characterized by the covariance
\begin{equation}\label{fl:cov}
\begin{aligned}
 \E[\eta_t(g)\eta_u(h)]
 =\operatorname{Cov}_{f_0}(Q_{0,t}g,Q_{0,u}h)+2\sigma\int_0^{t\wedge u}
 \langle f_r,\nabla_vQ_{r,t}g\cdot\nabla_vQ_{r,u}h\rangle\dd r .
\end{aligned}
\end{equation}

Here $\operatorname{Cov}_{f_0}(a,b)=\langle f_0,ab\rangle-
\langle f_0,a\rangle\langle f_0,b\rangle$.
The terms in \eqref{fl:cov} are the covariances of independent centered
Gaussian processes $\mathcal A$ and $\mathcal G$, respectively.
Section~\ref{sec:pathproof} gives continuous versions of these processes.
Their sum $\eta=\mathcal A+\mathcal G$ satisfies
\eqref{fl:weak}, with $\mathcal G(0)=0$.

For $Z_i^0=Z_i(0)$ we set
\begin{equation}\label{eq:initial-path}
 \mathcal A_N(t,g)=\frac1{\sqrt N}\sum_{i=1}^N
 \big(Q_{0,t}g(Z_i^0)-\langle f_0,Q_{0,t}g\rangle\big),\qquad
 S_N=\eta_N-\mathcal A_N .
\end{equation}
Equivalently, $\mathcal A_N(t,g)=\langle\eta_N(0),Q_{0,t}g\rangle$ since
$\eta_N(0)$ is a finite signed measure and $Q_{0,t}g$ is bounded. Denote
by $\Law_{\mathbf z_N}$ the law of the system starting from $\mathbf z_N$
with distinct positions. For an initial law $\Lambda_N$ supported on such
configurations, write $\Law_{\Lambda_N}=\int\Law_{\mathbf
z_N}\dd\Lambda_N(\mathbf z_N)$.

The integral of $|K|$ over a ball of radius $\delta$ centered at the
origin is proportional to $\delta^{\lambda_*}$. Write $a_+=\max\{a,0\}$
and set
\[
 m_*=\min\left\{2,\frac{d-1}s\right\},\qquad
 \lambda_0=\min\{\lambda_*,(d-1)/2\}.
\]
The estimates on the marginals involve the thresholds
\[
 j_0=\max\left\{2,\frac{d-1}{\lambda_*}\right\},\qquad
 \ell_0=\max\left\{2,\frac{d-1/2}{\lambda_*}\right\}.
\]
We define the exponents
\begin{equation}\label{eq:exponents}
 \begin{aligned}
 P&=m_*-1=\frac{m_*}{j_0},\qquad
 A=\frac12\left(m_*-\frac{(2\nu-d)_+}{d-\lambda_0}\right),\\
 B&=\min\left\{\frac12\left(P+\frac{m_*}{\ell_0}\right),\frac{(P+2)\lambda_*}{d}\right\}.
 \end{aligned}
\end{equation}
For $1\le p<2$ let
\begin{equation}\label{eq:range}
 \begin{aligned}
 s_d&=\min\left\{\frac d2,\frac{d-2+\sqrt{d^2-d+1}}3\right\},\\
 \gamma_{d,s}(p)&=\min\left\{\frac P4,\,\frac{(2-p)A+(p-1)B}{p}-\frac12\right\}.
 \end{aligned}
\end{equation}
For $0<s<s_d$, \Cref{prop:double} gives $1/2<A\le B\le P\le1$. In
$\gamma_{d,s}(p)$ the first exponent comes from the conditional Gaussian
approximation and the second from interpolation between the first two
moments of the remainder.

\Needspace{23\baselineskip}
\begin{theorem}\label{fl:main}
Let $d\ge2$, $0<s<s_d$, $c_{d,s}>0$, $\sigma>0$ and $T>0$.
Let the initial law in \eqref{eq:intro-riesz-particle} be $F_N(0)=F_N^0=f_0^{\otimes N}$.
Assume \eqref{eq:intro-initial-decay} and let $f$ be a solution of
\eqref{eq:intro-riesz-vpfp} with bounded field on $[0,T]$.
For every $m>3/2+11d/6$ we have
\[
 \eta_N\Longrightarrow\eta
 \quad\text{in } C([0,T];\mathcal H_{-m}),
\]
where $\eta$ is centered Gaussian with covariance \eqref{fl:cov}.
For all $N\ge1$ the laws satisfy
\begin{equation}\label{fl:rate}
 \begin{aligned}
 &d_{\rm BL}\big(\Law_{F_N^0}(\eta_N),\Law(\eta)\big)
 +\int d_{\rm BL}\big(\Law_{\mathbf z_N}(S_N),\Law(\mathcal G)\big)\dd F_N^0(\mathbf z_N)\\
 &\hspace{25mm}\le C_{T,m,\gamma}N^{-\gamma},\qquad 0<\gamma<\min\{\gamma_{d,s}(1),d/s-2\}.
 \end{aligned}
\end{equation}
If the order and rate satisfy
\begin{equation}\label{fl:wp-range}
 1\le p<2,\qquad 0<\gamma<\min\left\{\gamma_{d,s}(p),\,
\frac{d/s-2}{p}-\frac12\right\},
\end{equation}
then the Wasserstein distances satisfy
\begin{equation}\label{fl:riesz-wp}
 \begin{aligned}
 &W_p\big(\Law_{F_N^0}(\eta_N),\Law(\eta)\big)
 +\left(\int W_p^p\big(\Law_{\mathbf z_N}(S_N),\Law(\mathcal G)\big)\dd F_N^0(\mathbf z_N)\right)^{1/p}
 \le C_{T,m,p,\gamma}N^{-\gamma}.
 \end{aligned}
\end{equation}
The constants are independent of $N$ and may also depend on
$d,s,c_{d,s},\sigma,M,a_0,C_0$ and $\|E_f\|_\infty$. The same rates hold for the laws on continuous paths
of any fixed finite family of Schwartz projections, with constants
depending on the tests. Moreover $\eta_N\Longrightarrow\eta$ in
$C([0,T];\mathcal S'(\R^{2d}))$ with the uniform strong dual topology.
\end{theorem}

\begin{corollary}[Three-dimensional Coulomb force]\label{thm:global-coulomb}
Let $d=3$, $s=1$, $c_{3,1}>0$ and $\sigma>0$.
Take independent initial states with common density $f_0$ satisfying
\eqref{eq:intro-initial-decay}. Let $f$ be the unique global solution of \eqref{eq:intro-riesz-vpfp} with bounded field on each
finite interval. For every $T>0$ and $m>7$, the functional central
limit theorem and both comparisons in \eqref{fl:riesz-wp} hold for
\[
 1\le p<\frac{12}{7},\qquad 0<\gamma<\frac{12-7p}{20p}.
\]
In particular, both $W_1$ errors are $O(N^{-\gamma})$ for every
$0<\gamma<1/4$. The constants depend only on
$T,m,p,\gamma,c_{3,1},\sigma,M,a_0,C_0$.
\end{corollary}

\begin{proof}
Existence, uniqueness and the field bound follow from
\cite[Lemma~A.3 and Proposition~A.6]{JiangWuWeighted}.
Since $\lambda_*=\lambda_0=1$, $m_*=j_0=2$ and $\ell_0=5/2$, we have
$P=1$, $A=3/4$ and $B=9/10$. Hence
\[
 \frac{(2-p)A+(p-1)B}{p}-\frac12
 =\frac{12-7p}{20p}\le\min\{1/4,1/p-1/2\}.
\]
The conclusion follows from \Cref{fl:main}.
\end{proof}

\begin{remark}
Under \eqref{eq:intro-initial-decay} a solution with bounded field exists
locally in time and, for $s\le 2(d-1)/(d+2)$ or $(d,s)=(3,1)$, on every
finite interval \cite[Lemma~A.3 and Propositions~A.4
and~A.6]{JiangWuWeighted}. For $d=2$ and $1/2<s<s_2$, \Cref{fl:main}
applies as long as the field is bounded. The uniform density on a product
of two balls satisfies the assumptions of \Cref{thm:global-coulomb}.
\end{remark}

\begin{remark}
Let $D$ denote $d_{\rm BL}$ or $W_p$. For every initial configuration
$\mathbf z_N$ with distinct positions, translation invariance gives
\[
 D\big(\Law_{\mathbf z_N}(S_N),\Law(\mathcal G)\big)
 =D\big(\Law_{\mathbf z_N}(\eta_N),\Law(\mathcal A_N(\mathbf z_N)+\mathcal G)\big).
\]
The tests in $d_{\rm BL}$ and in the dual formula for $W_1$
\cite[Theorem~1.14]{Villani2003} may thus depend on $\mathbf z_N$. For
$1\le p<\infty$ we prove in Section~\ref{sec:pathproof} that
\begin{equation}\label{eq:prop-initial}
 W_p\big(\Law_{F_N^0}(\mathcal A_N),\Law(\mathcal A)\big)
 \le C_{T,m,p,\rho}N^{-(2-\rho)/4},\qquad
 \max\left\{\frac23,\frac{2d}{m-3/2+d/6}\right\}<\rho\le1 .
\end{equation}
Since $m>3/2+11d/6$, we may choose $\rho<1$ and obtain an exponent greater
than $1/4$.
\end{remark}

\begin{remark}
By \eqref{gau:empirical}, conditioning as in \Cref{lem:bridge} contributes
$O(N^{2-d/s})$ to the total variation estimate and $O(N^{p/2+2-d/s})$ to
the bound on $W_p^p$. Since $1/2+A-B>0$, \eqref{fl:wp-range} admits a
positive $\gamma$ if and only if
\[
 1\le p<\min\left\{2,\frac{2A-B}{1/2+A-B},\,2(d/s-2)\right\}.
\]
Thus for $0<s<s_d$, $p=1$ is admissible precisely when $s<2d/5$. For $d=3$
and $0<s\le1/2$, \eqref{fl:wp-range} reduces to
\[
 1\le p<2,\qquad 0<\gamma<\min\left\{\frac14,\frac1p-\frac12\right\}.
\]
For $d=3$ and $p=1$, \eqref{eq:range} gives
\[
 \gamma_{3,s}(1)=\begin{cases}
 1/4,&0<s\le1,\\
 (2+2s-3s^2)/(2s(s+1)),&1<s<(1+\sqrt7)/3.
 \end{cases}
\]
For $(d,s)=(3,6/5)$ we have $\gamma_{3,s}(1)=1/66$ and
$d/s-2=1/2$. Hence \eqref{fl:rate} holds for $0<\gamma<1/66$,
whereas \eqref{fl:wp-range} admits no positive exponent.
\end{remark}

\subsection*{Outline of the proof}

For the modified system of \Cref{lem:bridge}, the test function $Q_{u,t}g$
cancels the linear part of the drift. By \eqref{fl:rep} we may write
\[
 \widetilde\eta_N=\mathcal A_N+\mathcal M_N+e_N
\]
with $\mathcal A_N$ the propagated initial fluctuation and $\mathcal M_N$
a stochastic integral. The remainder satisfies
\[
 \widetilde{\E}\|e_N\|_{\mathcal X}\le C_\zeta N^{1/2-A+\zeta},
 \qquad
 \widetilde{\E}\|e_N\|_{\mathcal X}^2\le C_\zeta N^{1-B+\zeta}
\]
for arbitrarily small $\zeta>0$. Interpolation gives the second exponent
in \eqref{eq:range}.

For the first moment we center the truncated kernel in each variable.
The backward equation in Section~\ref{sec:corrector} preserves centering.
For distinct $i,j,k$, the scalar product of the $v_i$-gradients for
$(i,j)$ and $(i,k)$ integrates to zero in $z_j$ or $z_k$ under the product law. We apply
\Cref{lem:crossing} to the average of the gradients and \Cref{lem:frozen}
when the force and gradient involve the same pair.

For the second moment we apply It\^o's formula to the square of the
fluctuation against a fixed test function. For four distinct indices,
assigning half the weight in \eqref{br:four} to each of the two disjoint
pairs gives the threshold $\ell_0$. In the three-dimensional Coulomb case
the two moment estimates have exponents $-1/4+\zeta$ and $1/10+\zeta$,
respectively.

Section~\ref{gau:section} compares the conditional law of $\mathcal
M_N$ with $\Law(\mathcal G)$. Dyadic increments in the terminal time
yield a trace norm estimate for the error in the quadratic covariation.
For $\mathcal A_N$ we interpolate each Hermite coefficient on a separate
grid. Section~\ref{fl:gaussian-section} combines these estimates,
transfers them to the original system and treats correlated initial laws
in \Cref{thm:contig,thm:mix}.

\section{Backward equations}\label{lin:section}

\subsection{The linearized equation and It\^o's formula}

Throughout this section let $d\ge2$, $0<s<d/2$ and assume
\eqref{eq:intro-initial-decay}. Let $f$ solve \eqref{eq:intro-riesz-vpfp}
with bounded field on $[0,T]$. By \cite[Lemma~A.3,
(A.7)]{JiangWuWeighted}, $f\in C([0,T];L^1)$, $E_f\in
C([0,T];C_b(\R^d;\R^d))$ and for some $a_f>0$ we have
\begin{equation}\label{eq:common-derived-f-envelope}
 0\le f_t(x,v)\le C_T\langle x\rangle^{-M}e^{-a_f|v|^2},
 \qquad 0\le t\le T .
\end{equation}
In particular $\sup_{t\le T}\|\rho_f(t)\|_\infty<\infty$. Unless otherwise
stated, constants may depend on $T$, the bounds on the data and the field,
and the fixed exponents. They are uniform in $N$ and the truncation radii
of the test kernels.

Let $P_{r,t}$ be the transition operator with generator $L_r$ in
\eqref{lin:operators}. Write $S_\theta$ for the free kinetic semigroup
with velocity diffusivity $\theta>0$ and $S_\theta^*$ for its adjoint on
densities. For bounded Borel $H$ we have
\[
 S_\theta(\tau)H(x,v)
 =\int H(x+\tau v+\tau^{3/2}\xi,v+\sqrt\tau\,\zeta)p_\theta(\xi,\zeta)\dd\xi\dd\zeta ,
\]
where $p_\theta$ is the density of
$\sqrt{2\theta}(\int_0^1 B_a\dd a,B_1)$ for a standard $d$-dimensional
Brownian motion $B$.

For $r<t$ the backward Duhamel formula reads
\begin{equation}\label{eq:kernel-backward}
 P_{r,t}H=S_\sigma(t-r)H+
 \int_r^t S_\sigma(u-r)\big(E_f(u)\cdot\nabla_vP_{u,t}H\big)\dd u .
\end{equation}
Let $P^{(n)}_{r,t}$ denote the operator with kernel $p_{r,t,n}$ in the
expansion $P_{r,t}=\sum_{n\ge0}P^{(n)}_{r,t}$ of
\cite[Lemma~A.1]{JiangWuWeighted}. Then $P^{(0)}_{r,t}=S_\sigma(t-r)$ and
\[
 P^{(n+1)}_{r,t}H=\int_r^t S_\sigma(u-r)\big(E_f(u)\cdot\nabla_vP^{(n)}_{u,t}H\big)\dd u .
\]
For $r<u<t$, the kernel estimate in \cite[(A.3)]{JiangWuWeighted} gives
\[
 \sup_z\sum_{n\ge0}\int|\nabla_v p_{u,t,n}(z,z')|\dd z'
 \le \sum_{n\ge0}\frac{C^{n+1}(t-u)^{(n-1)/2}}{\Gamma((n+1)/2)}
 \le C_T(t-u)^{-1/2}.
\]
Integrability of $(t-u)^{-1/2}$ justifies summation and proves
\eqref{eq:kernel-backward}. The expansion in dimension $2d$ with drift
$(E_f(u,x_1),E_f(u,x_2))$ gives the same formula for $P_{r,t}^{\otimes2}$.
Time integrals in the mild equations are understood pointwise in the phase
variables.

For $0<\beta<1$ let $\mathcal V_\beta$ be the space of bounded continuous
functions $h$ with bounded continuous velocity gradient and finite norm
\[
 \|h\|_{\mathcal V_\beta}
 =\|h\|_\infty+\|\nabla_v h\|_\infty+
 [h]_{x,\beta},\qquad
 [h]_{x,\beta}=\sup_{x\ne y,\,v}\frac{|h(x,v)-h(y,v)|}{|x-y|^\beta}.
\]
The seminorm $[h]_{v,\beta}$ is defined by interchanging $x$ and $v$. We
write $C_b^k$ for the space of functions with bounded continuous
derivatives up to order $k$. For $g\in\mathcal S(\R^{2d})$ we set
\begin{equation}\label{lin:b}
 \|g\|_{3,1}=\|g\|_{C_b^3}+\|\langle v\rangle g\|_{C_b^2}.
\end{equation}

\begin{lemma}\label{lin:backward}
For $0\le r<t\le T$ we have $P_{r,t}^* f_r=f_t$. Let $\tau=t-r$ and
$j\in\{1,2\}$. Every bounded Borel function $H$ of $j$ phase points satisfies
\begin{equation}\label{lin:gaussian}
 |P_{r,t}^{\otimes j}H|+\sqrt{\tau}\,
 |\nabla_{\mathbf v_j}P_{r,t}^{\otimes j}H|
 \le C_T (S_{2\sigma}(\tau))^{\otimes j} |H|.
\end{equation}
Here $\mathbf v_j=(v_1,\ldots,v_j)$.

Write
$\mathcal C_u=E_f(u)\cdot\nabla_v+\mathcal B_u$.
For $1/3<\beta<1$ and $h\in\mathcal V_\beta$ the mild equation
\begin{equation}\label{lin:free-volterra}
 Q_{r,t}h=S_\sigma(t-r)h+
 \int_r^t S_\sigma(u-r)\mathcal C_uQ_{u,t}h\dd u
\end{equation}
has a unique bounded continuous solution with bounded continuous velocity gradient.
It satisfies $(\partial_r+A_r)Q_{r,t}h=0$ in distributions and $Q_{t,t}h=h$.
The solution and its velocity gradient are jointly continuous in
$(r,t,z)$ up to $r=t$ and satisfy
\[
 \|Q_{r,t}h\|_\infty+\|\nabla_v Q_{r,t}h\|_\infty
 \le C_{T,\beta}\|h\|_{\mathcal V_\beta}.
\]

If $\lambda_*>1/3$ and $g\in\mathcal S(\R^{2d})$,
the functions $Q_{r,u}g$, $Q_{r,u}A_ug$ and their velocity gradients
are jointly continuous in $(r,u,z)$ up to $r=u$ and satisfy
\begin{equation}\label{lin:backward-bounds}
 \sup_{0\le r\le u\le T}
 \sum_{h\in\{g,A_ug\}}\big(\|Q_{r,u}h\|_\infty+\|\nabla_v Q_{r,u}h\|_\infty\big)\le C_T \|g\|_{3,1}.
\end{equation}
The identity
\begin{equation}\label{lin:time}
 Q_{r,t}g=g+\int_r^t Q_{r,u}A_ug\dd u
\end{equation}
holds pointwise and after differentiation in $v$. For $r\le u\le t$ it implies
\begin{equation}\label{lin:time-bound}
 \|Q_{r,t}g-Q_{r,u}g\|_\infty+
 \|\nabla_v Q_{r,t}g-\nabla_v Q_{r,u}g\|_\infty
 \le C_T(t-u)\|g\|_{3,1}.
\end{equation}
The constants depend on $f$ only through the field bound and
\eqref{eq:common-derived-f-envelope}.
\end{lemma}

\begin{proof}
Since $f\in C([0,T];L^1)$, uniqueness for the forward equation with
prescribed drift $E_f$ and initial value $f_r$ at time $r$ gives
$P_{r,t}^*f_r=f_t$ \cite[Lemma~A.1]{JiangWuWeighted}. For $r<t$ the
density and its gradient in the initial velocity are jointly continuous.
Applying \cite[(A.1)]{JiangWuWeighted} to each factor gives
\eqref{lin:gaussian}.

We first estimate $\nabla_v S_\sigma(\tau)h$ for $h\in\mathcal V_\beta$.
Put $z_\tau=(x+\tau v+\tau^{3/2}\xi,v+\sqrt{\tau}\,\zeta)$. Translating
$\xi$ before taking the derivative and using $\int\nabla_\xi
p_\sigma(\xi,\zeta)\dd\xi=0$ for every $\zeta$, we obtain
\[
 \nabla_v S_\sigma(\tau) h
 =S_\sigma(\tau)\nabla_v h-\tau^{-1/2}\int
 \nabla_\xi p_\sigma(\xi,\zeta)
 \big[h(z_\tau)-h(x+\tau v,v+\sqrt{\tau}\,\zeta)\big]\dd\xi\dd\zeta .
\]
The H\"older continuity of $h$ in $x$ implies
\[
 \|\nabla_v S_\sigma(\tau) h-S_\sigma(\tau)\nabla_v h\|_\infty
 \le \tau^{(3\beta-1)/2}[h]_{x,\beta}\int|\xi|^\beta|\nabla_\xi p_\sigma|\dd\xi\dd\zeta .
\]
Since $\beta>1/3$, this bound tends to zero as $\tau\downarrow0$. Thus
$\nabla_v S_\sigma(\tau)h\to\nabla_v h$ locally uniformly, as does
$S_\sigma(\tau)\nabla_v h$. For bounded Borel $H$ we translate both
Gaussian variables before differentiation and obtain
\[
 \nabla_v S_\sigma(\tau)H
 =-\tau^{-1/2}\int H(z_\tau)
(\nabla_\xi+\nabla_\zeta)p_\sigma(\xi,\zeta)\dd\xi\dd\zeta .
\]
Each derivative in $x$ acts on the density as $-\tau^{-3/2}\nabla_\xi$.
Hence
\[
 \|\nabla_v S_\sigma(\tau)H\|_\infty
 +\tau^{3/2}\|\nabla_x\nabla_v S_\sigma(\tau)H\|_\infty
 +\tau^{1/2}\|\nabla_v^2 S_\sigma(\tau)H\|_\infty
 \le C\tau^{-1/2}\|H\|_\infty .
\]
Interpolation with the spatial and velocity derivative bounds at exponents
$1/6$ and $1/2$, respectively, yields
\begin{equation}\label{lin:smoothing}
 [\nabla_v S_\sigma(\tau)H]_{x,1/6}
 +[\nabla_v S_\sigma(\tau)H]_{v,1/2}
 \le C\tau^{-3/4}\|H\|_\infty .
\end{equation}

For the nonlocal term in \eqref{lin:free-volterra} take $\gamma\in
L^1\cap L^\infty(\R^d)$ and $0<\beta<\min\{1,\lambda_*\}$. Then
\begin{equation}\label{lin:holder}
 \|K*\gamma\|_\infty+[K*\gamma]_{x,\beta}
 \le C_\beta(\|\gamma\|_1+\|\gamma\|_\infty).
\end{equation}
Splitting the convolution at radius one gives the $L^\infty$ estimate,
also with $K$ replaced by $|K|$. For $\ell=|a|\in(0,1/4]$, we integrate
separately over the two balls of radius $2\ell$ centered at the
singularities and use the mean value theorem on their complement. We
obtain
\[
 \|(K*\gamma)(\cdot+a)-K*\gamma\|_\infty
 \le C\|\gamma\|_\infty
  \left(\ell^{\lambda_*}+\ell\int_{2\ell}^1 y^{\lambda_*-2}\dd y\right)
  +C\ell\|\gamma\|_1 .
\]
The expression in parentheses is $O(\ell^\beta)$. At $\lambda_*=1$
we use $\ell\log(1/(2\ell))=O(\ell^\beta)$. For $|a|>1/4$ the $L^\infty$
bound gives \eqref{lin:holder}.

Applying the $L^\infty$ estimate to $|K|*\rho_f(u)$ gives
\begin{equation}\label{lin:perturbation}
 \|\mathcal C_u h\|_\infty\le C_T\|\nabla_v h\|_\infty .
\end{equation}
Set $\gamma_u(x)=\int f_u(x,v)\nabla_v h_u(x,v)\dd v$, so that
$\mathcal B_u h_u(y,v')=\int K(x-y)\cdot\gamma_u(x)\dd x$.
Suppose that the gradients $\nabla_v h_u$ are uniformly bounded and
converge locally uniformly to $\nabla_v h_{u_0}$ as $u\to u_0$. By
dominated convergence and the continuity of $f$ in $L^1$ we have
\[
 \|\gamma_u-\gamma_{u_0}\|_1\le C\|f_u-f_{u_0}\|_1+
 \int f_{u_0}|\nabla_v h_u-\nabla_v h_{u_0}|\dd z\longrightarrow0.
\]
Splitting the integral at $|x-y|=\varepsilon$ for $0<\varepsilon<1$ gives
\[
 \|\mathcal B_u h_u-\mathcal B_{u_0}h_{u_0}\|_\infty
 \le C\varepsilon^{\lambda_*}\sup_a\|\gamma_a\|_\infty
+C\varepsilon^{-\nu}\|\gamma_u-\gamma_{u_0}\|_1 .
\]
Letting first $u\to u_0$ and then $\varepsilon\downarrow0$ proves
continuity in time in the supremum norm. Joint continuity of $\mathcal
B_uh_u$ follows from \eqref{lin:holder}.

Let $(h_t)_{0\le t\le T}$ be bounded in $\mathcal V_\beta$, with $h_t$ and
$\nabla_v h_t$ jointly continuous in $(t,z)$. We solve
\eqref{lin:free-volterra} by iteration. Set
\[
 \varphi^{(0)}_{r,t}=S_\sigma(t-r)h_t,\qquad
 \varphi^{(n+1)}_{r,t}=\int_r^t S_\sigma(u-r)\mathcal C_u \varphi^{(n)}_{u,t}\dd u .
\]
By \eqref{lin:perturbation} and the gradient bound for $S_\sigma$, each
iteration contributes a factor $C_T(u-r)^{-1/2}$. With $\tau=t-r$ the
identity
\[
 \int_r^t\frac{(t-u)^{n/2}}{\sqrt{u-r}}\dd u
 =\frac{\sqrt{\pi}\,\Gamma(1+n/2)}{\Gamma(1+(n+1)/2)}
 (t-r)^{(n+1)/2}
\]
gives by induction
\[
 \|\varphi^{(n)}_{r,t}\|_\infty+\|\nabla_v\varphi^{(n)}_{r,t}\|_\infty
 \le C_{T,\beta}
 \frac{(C_T\sqrt{\pi\tau})^n}{\Gamma(1+n/2)}\|h_t\|_{\mathcal V_\beta}.
\]
With $u=r+\theta(t-r)$, the integrands for $\varphi^{(n+1)}_{r,t}$ and its
velocity gradient are bounded by
$C_{n,T}\theta^{-1/2}\sup_t\|h_t\|_{\mathcal V_\beta}$. The continuity of
the nonlocal term and dominated convergence give, by induction, joint
continuity of each iterate and its velocity gradient for $r<t$. Summing
over $n$ gives
\[
 Q_{r,t}h_t=\sum_{n\ge0}\varphi^{(n)}_{r,t},\qquad
 \left\|\sum_{n\ge1}(\varphi^{(n)}_{r,t},\nabla_v\varphi^{(n)}_{r,t})\right\|_\infty
 \le C_{T,\beta}\sqrt\tau\|h_t\|_{\mathcal V_\beta}.
\]
The estimate for $\nabla_v S_\sigma(\tau)h_t$ as $\tau\downarrow0$, joint
continuity of $\nabla_v h_t$ and $\sup_t[h_t]_{x,\beta}<\infty$ give
continuity up to $r=t$. Termwise integration proves
\eqref{lin:free-volterra}.

For $\psi\in C_c^\infty((0,t)\times\R^{2d})$ we have
\[
 \partial_r\big(S_\sigma^*(u-r)\psi_r\big)
 =S_\sigma^*(u-r)\big(\partial_r\psi_r-(L^0)^*\psi_r\big),\qquad r<u .
\]
Testing \eqref{lin:free-volterra} against $\partial_r\psi_r-(L^0)^*\psi_r$
and integrating first in $r$ gives the distributional equation. Fubini's
theorem applies by the $L^1$ contraction of $S_\sigma^*$ and
\eqref{lin:perturbation}.

For the difference of two solutions, $n$ iterations bound the supremum
norm of its velocity gradient by $(C_T\sqrt{\pi T})^n/\Gamma(1+n/2)$ times
that norm. Letting $n\to\infty$ gives equality of the gradients.
Uniqueness follows from \eqref{lin:perturbation} and
\eqref{lin:free-volterra}.

\Needspace{9\baselineskip}
To differentiate in the terminal time, assume $\lambda_*>1/3$ and fix
$1/3<\beta<\min\{1,\lambda_*\}$. We first prove $A_ug\in\mathcal
V_\beta$. The free part satisfies
\[
 \|L^0g\|_{C_b^1}
 \le C\left(\|\langle v\rangle\nabla_x g\|_{C_b^1} +\|\Delta_v g\|_{C_b^1}\right)
 \le C\left(\|\langle v\rangle g\|_{C_b^2}+\|g\|_{C_b^3}\right),
\]
since $v/\langle v\rangle\in C_b^1$. We apply \eqref{lin:holder} to
$\rho_f(u)$ and to each component of $\int f_u\nabla_vg\dd v$. Since
$\mathcal B_ug$ depends only on position,
$\nabla_v(A_ug)=\nabla_v(L^0g)+(\nabla_v^2g)E_f(u)$. For the spatial
seminorm we have
\[
 [A_ug]_{x,\beta}
 \le C\|L^0g\|_{C_b^1}
 +C\|E_f(u)\|_\infty\|\nabla_vg\|_{C_b^1}
 +[E_f(u)]_{x,\beta}\|\nabla_vg\|_\infty
 +[\mathcal B_ug]_{x,\beta}.
\]
These estimates and \eqref{lin:b} yield
\[
 \|g\|_{\mathcal V_\beta}+
 \sup_{u\le T}\|A_ug\|_{\mathcal V_\beta}\le C_{T,\beta} \|g\|_{3,1}.
\]
Continuity of $E_f$ and $\mathcal B_\cdot g$ in $C_b$ implies joint
continuity of $A_ug$ and $\nabla_v A_ug$. Taking $h_u=g$ and $h_u=A_ug$ in
the series expansion, with $\beta$ fixed in terms of $d,s$, proves
\eqref{lin:backward-bounds}.

To prove \eqref{lin:time}, let
\[
 F_r=g+\int_r^t Q_{r,u}A_ug\dd u.
\]
By \eqref{lin:backward-bounds} we can differentiate under the integral
with respect to $v$ and, since $|K|*\rho_f$ is uniformly bounded,
interchange $\mathcal B_a$ and the integral defining $F_a$. As $\|\mathcal
C_a Q_{a,u}A_ug\|_\infty\le C_T\|g\|_{3,1}$ by \eqref{lin:perturbation},
\eqref{lin:free-volterra} and Fubini's theorem yield
\begin{align*}
 F_r
 &=g+\int_r^t S_\sigma(u-r) A_ug\dd u
 +\int_r^t S_\sigma(a-r)\mathcal C_a\left(\int_a^t Q_{a,u}A_ug\dd u\right)\dd a\\
 &=g+\int_r^t S_\sigma(u-r) L^0g\dd u+\int_r^t S_\sigma(a-r)\mathcal C_aF_a\dd a\\
 &=S_\sigma(t-r)g+\int_r^t S_\sigma(a-r)\mathcal C_aF_a\dd a .
\end{align*}
In the last step we used $\partial_u S_\sigma(u-r)g=S_\sigma(u-r)L^0g$.
Uniqueness gives $F_r=Q_{r,t}g$, proving \eqref{lin:time} and its velocity
derivative. Thus $\partial_t Q_{r,t}g=Q_{r,t}A_tg$ with the right
derivative at $t=r$. Now \eqref{lin:backward-bounds} implies
\eqref{lin:time-bound}.
\end{proof}

We apply It\^o's formula to the one- and two-particle backward equations
along trajectories with an additional drift.

\begin{lemma}\label{lin:ito}
Let $Z_i=(X_i,V_i)$ be adapted continuous processes satisfying
\[
 \dd X_i=V_i\dd r,\qquad
 \dd V_i=\big(E_f(r,X_i)+D_i(r)\big)\dd r+\sqrt{2\sigma}\dd B_i(r)
\]
with independent Brownian motions relative to the common filtration
and progressively measurable drifts
satisfying $\int_0^T|D_i(r)|\dd r<\infty$ almost surely.
For $g\in\mathcal V_\beta$, $1/3<\beta<1$, and $0\le r\le t\le T$
the backward solution $\varphi_r=Q_{r,t}g$ satisfies
\begin{equation}\label{lin:single-ito}
 \dd\varphi_r(Z_i(r))
 =-\mathcal B_r\varphi_r(Z_i(r))\dd r+
 \nabla_v\varphi_r(Z_i(r))\cdot
 \big(D_i(r)\dd r+\sqrt{2\sigma}\dd B_i(r)\big),
\end{equation}
and
\begin{equation}\label{lin:continuum}
 \langle f_r,\varphi_r\rangle
 =\langle f_t,g\rangle+\int_r^t\langle f_u,\mathcal B_u\varphi_u\rangle\dd u .
\end{equation}

Let $0<U\le T$ and let $h_t(z,z')$ be a bounded Borel function of
$(t,z,z')$ on $[0,U]\times\R^{4d}$, jointly continuous on each open
time interval of a finite partition of $[0,U]$.
For $0\le r\le U$ define
\begin{equation}\label{lin:pair-def}
 u_r(z,z')=\int_r^U P_{r,t}^{\otimes2}h_t(z,z')\dd t .
\end{equation}
The function $u_r$ and its velocity gradient are bounded and jointly
continuous up to $r=U$. For $i\ne j$ set $i_1=i$ and $i_2=j$. Evaluating the
particle coordinates at time $r$, we have
\begin{equation}\label{lin:pair-ito}
 \begin{aligned}
 \dd u_r(Z_i,Z_j)
 =-h_r(Z_i,Z_j)\dd r+\sum_{\ell=1}^2\nabla_{v_\ell}u_r(Z_i,Z_j)\cdot
\big(D_{i_\ell}(r)\dd r+\sqrt{2\sigma}\dd B_{i_\ell}(r)\big).
 \end{aligned}
\end{equation}
If $\int h_t(z,z')f_t(z')\dd z'=0$ for almost every $t$ and every $z$,
then for all $r,z$ we have
\begin{equation}\label{lin:pair-center}
 \int u_r(z,z')f_r(z')\dd z'=0,\qquad
 \int\nabla_{v_1}u_r(z,z')f_r(z')\dd z'=0 .
\end{equation}
The analogous assertion holds with the two variables interchanged
if $\int h_t(z,z')f_t(z)\dd z=0$ for almost every $t$ and every $z'$.
\end{lemma}

\begin{proof}
By \eqref{lin:gaussian}, for $j=0,1$ we have
\[
 \int_r^{(r+\varepsilon)\wedge U}
 \|\nabla_{\mathbf v_2}^j P_{r,t}^{\otimes2}h_t\|_\infty\dd t
 \le C_T\varepsilon^{1-j/2}\sup_{t\le U}\|h_t\|_\infty .
\]
For $t\ge r+\varepsilon$, the kernel and its velocity gradient are
continuous by \cite[Lemma~A.1]{JiangWuWeighted}. On compact sets of
$(r,z,z')$, \eqref{lin:gaussian} gives an integrable Gaussian majorant in
the terminal variables. Dominated convergence and the preceding estimate
as $\varepsilon\downarrow0$ give continuity up to $r=U$. Under the first
centering assumption, $P_{r,t}^*f_r=f_t$ gives
\[
 \int u_r(z,z')f_r(z')\dd z'
 =\int_r^U P_{r,t}\left(\int h_t(\cdot,z')f_t(z')\dd z'\right)(z)\dd t=0 .
\]
The gradient bound justifies differentiation in $v_1$.
Interchanging the variables gives the other identity.

We prove \eqref{lin:single-ito} and \eqref{lin:pair-ito} together. In the
first case take $k=1$, $i_1=i$ and $(F,J,b)=(\varphi,\mathcal
B_\cdot\varphi_\cdot,t)$. In the second take $k=2$ and $(F,J,b)=(u,h,U)$.
In both cases
\[
 (\partial_r+\mathbf v_k\cdot\nabla_{\mathbf x_k}+\sigma\Delta_{\mathbf v_k})F_r=-W_r,\qquad
 W_r=J_r+\sum_{\ell=1}^kE_f(r,x_\ell)\cdot\nabla_{v_\ell}F_r
\]
in distributions. For $k=1$ this follows from \Cref{lin:backward}. For
$k=2$ we substitute \eqref{eq:kernel-backward} into \eqref{lin:pair-def}.
By \eqref{lin:gaussian} the drift integrand is bounded by
$C_T(t-a)^{-1/2}\|h_t\|_\infty$ for $r<a<t<U$. Fubini's theorem therefore
gives
\[
 u_r=\int_r^U (S_\sigma(a-r))^{\otimes2}
 \left(h_a+\sum_{\ell=1}^2 E_f(a,x_\ell)\cdot\nabla_{v_\ell}u_a\right)\dd a .
\]
Testing this identity with the adjoint of the free two-particle operator
as in the proof of \Cref{lin:backward} gives the distributional equation.

Let $\rho\in C_c^\infty(B_1(0))$ be a nonnegative function of unit mass on
$\R^{2dk}$ and set
$\rho_\varepsilon(Y)=\varepsilon^{-2dk}\rho(Y/\varepsilon)$. Convolving in
the phase variables and writing $F^\varepsilon=F*\rho_\varepsilon$,
$Y=(Y_x,Y_v)$, we obtain
\begin{align*}
 &(\partial_r+\mathbf v_k\cdot\nabla_{\mathbf x_k}+\sigma\Delta_{\mathbf v_k})F_r^\varepsilon
 =-W_r*\rho_\varepsilon+R_r^\varepsilon,\\
 &R_r^\varepsilon(\mathbf z_k)
 =\int Y_v\cdot\nabla_{Y_x}\rho_\varepsilon(Y)\big(F_r(\mathbf z_k-Y)-F_r(\mathbf z_k)\big)\dd Y .
\end{align*}
We used $\int Y_v\cdot\nabla_{Y_x}\rho_\varepsilon\dd Y=0$ in the
commutator. On each ball $B_R$, rescaling $Y=\varepsilon Y'$ gives
\[
 \sup_r\|R_r^\varepsilon\|_{L^\infty(B_R)}
 \le \||Y_v|\nabla_{Y_x}\rho\|_1
 \sup_{\substack{0\le r\le b,\ \mathbf z_k\in B_R\\ |Y|\le\varepsilon}}
 |F_r(\mathbf z_k-Y)-F_r(\mathbf z_k)|\longrightarrow0 .
\]
Replacing the last supremum by $2\|F\|_\infty$ gives a global bound.

On each open interval of the partition, continuity of $W$ implies that
$F^\varepsilon$ is $C^1$ in time. We apply It\^o's formula on compact
subintervals and stop the processes upon exit from a ball. Independence of
the Brownian motions makes the cross-variations vanish. Evaluating the
drift along the particle paths, we obtain almost surely for almost every
$r$
\begin{align*}
 -W_r*\rho_\varepsilon+R_r^\varepsilon+
 \sum_{\ell=1}^k
 \big(E_f(r,X_{i_\ell})+D_{i_\ell}(r)\big)\cdot\nabla_{v_\ell}F_r^\varepsilon
 \ \longrightarrow\
 -J_r+\sum_{\ell=1}^kD_{i_\ell}(r)\cdot\nabla_{v_\ell}F_r .
\end{align*}
The drift is bounded by $C(1+\sum_\ell |D_{i_\ell}(r)|)$, which is almost
surely integrable in time. For the martingale term, local uniform
convergence of the gradients, Doob's inequality and bounded convergence
give
\[
 \E\sup_{a\le b}\left|\int_0^a
 \nabla_{v_\ell}(F^\varepsilon_r-F_r)\cdot\dd B_{i_\ell}(r)\right|^2
 \le 4\E\int_0^b|\nabla_{v_\ell}(F^\varepsilon_r-F_r)|^2\dd r
 \longrightarrow0 .
\]
By continuity the identities extend to the endpoints of each subinterval.
Summing over the partition cancels the intermediate values. The drift
errors vanish in $L^1(0,b)$ almost surely and the martingale errors
converge uniformly in probability. Letting the stopping radius tend to
infinity proves \eqref{lin:single-ito} and \eqref{lin:pair-ito}.

For $D_i=0$ start the diffusion at time $r$ with law $f_r$. Taking
expectations in \eqref{lin:single-ito} gives \eqref{lin:continuum} since
$P_{r,u}^*f_r=f_u$.
\end{proof}

To estimate $Q_{r,t}$ in $L^2(f_r)$, let $Z_r$ be the diffusion with
generator $L_r$ and law $f_r$. For $h\in\mathcal V_\beta$, $1/3<\beta<1$,
set $u_r=Q_{r,t}h$. By \eqref{lin:single-ito} we have
\[
 \dd u_r(Z_r)=-\mathcal B_r u_r(Z_r)\dd r+\sqrt{2\sigma}\,\nabla_v u_r(Z_r)\cdot\dd B_r .
\]
Write $C_K=\sup_{r\le T}\||K|*\rho_f(r)\|_\infty<\infty$.
Cauchy--Schwarz with weight $|K(x-y)|$ and Fubini's theorem give
\[
 \|\mathcal B_r u_r\|_{L^2(f_r)}^2
 \le C_K\iint |K(x-y)|\,|\nabla_vu_r(z)|^2 f_r(z)f_r(z')\dd z\dd z'
 \le C_K^2\|\nabla_vu_r\|_{L^2(f_r)}^2 .
\]
Since $u$ and $\nabla_v u$ are bounded, the martingale term in It\^o's
formula for $u_r(Z_r)^2$ has mean zero. Integrating from $r$ to $t$ and
taking expectations, we obtain
\begin{align*}
 \|u_r\|_{L^2(f_r)}^2+2\sigma\int_r^t\|\nabla_v u_a\|_{L^2(f_a)}^2\dd a
 &=\|h\|_{L^2(f_t)}^2+2\int_r^t\langle f_a,u_a\mathcal B_a u_a\rangle\dd a\\
 &\le\|h\|_{L^2(f_t)}^2+\int_r^t
 \left(\frac{C_K^2}{\sigma}\|u_a\|_{L^2(f_a)}^2+
 \sigma\|\nabla_vu_a\|_{L^2(f_a)}^2\right)\dd a .
\end{align*}
We absorb the last gradient term into the left-hand side. Gronwall's
inequality gives $\|u_r\|_{L^2(f_r)}^2\le
e^{C_K^2(t-r)/\sigma}\|h\|_{L^2(f_t)}^2$. Substituting this bound in the
preceding inequality at $r=0$, we find
\begin{equation}\label{lin:energy}
 \|Q_{0,t}h\|_{L^2(f_0)}^2+
 \sigma\int_0^t\|\nabla_vQ_{r,t}h\|_{L^2(f_r)}^2\dd r
 \le e^{C_K^2t/\sigma}\|h\|_{L^2(f_t)}^2 .
\end{equation}

\subsection{Time integrals of singular kernels}

Write $\xi=x-y$ and $w=v-v'$ for the initial relative position and
velocity. Under the free dynamics the relative position at time $\tau$ is
Gaussian with mean $\xi+\tau w$ and standard deviation proportional to
$\tau^{3/2}$ in each direction.

\begin{lemma}\label{lem:time-kernels}
Let $n$ be a probability density on $\R^{2d}$ such that
$n(x,v)\le C\langle x\rangle^{-M_1}e^{-c|v|^2}$ for some $M_1>d$ and $c>0$.
Let $1\le a<d/\nu$ and $0<\delta\le1$. Define
\[
 k_\tau(\xi,w)=(|\xi+\tau w|+\delta+\tau^{3/2})^{-\nu},\qquad
 I_\delta(z,z')=\int_0^T \tau^{-1/2}(1+k_\tau(\xi,w))\dd\tau .
\]
With norms taken in $n^{\otimes2}$, we have
\begin{equation}\label{pair:free-moments}
 \|I_\delta\|_{2a}^2
 \le C_T\log^2(e/\delta)\delta^{-(2\nu-d/a-1)_+}.
\end{equation}
The constants depend only on $d,s,a,T$ and the bounds on $n$.
\end{lemma}

\begin{proof}
For a standard Gaussian vector $G$ in $\R^d$ we have
\begin{equation}\label{pair:gaussian}
 \E(|y+\varepsilon G|+\delta)^{-\gamma}
 \le C_\gamma(|y|+\varepsilon+\delta)^{-\gamma},
 \qquad 0<\gamma<d,\quad \varepsilon,\delta>0.
\end{equation}
For $|y|\le2(\varepsilon+\delta)$ we use the bound $\delta^{-\gamma}$ if
$\delta\ge\varepsilon$. Otherwise we rescale by $\varepsilon$ and use the
local integrability of $|x|^{-\gamma}$. For $|y|>2(\varepsilon+\delta)$ we
split at $|y+\varepsilon G|=|y|/2$ and bound the expectation by
\[
 (2/|y|)^\gamma+C\varepsilon^{-d}e^{-c|y|^2/\varepsilon^2}\int_{|x|<|y|/2}|x|^{-\gamma}\dd x
 \le C|y|^{-\gamma}.
\]

The density of $(\xi,w)$ under $n^{\otimes2}$ satisfies
\[
 \int n(y+\xi,v'+w)n(y,v')\dd y\dd v'
 \le C\int \langle y\rangle^{-M_1}e^{-c(|v'+w|^2+|v'|^2)}\dd y\dd v'
 \le C e^{-c'|w|^2}.
\]
For $0\le u<\tau\le T$ we first prove
\begin{equation}\label{pair:overlap}
 \|(1+k_u)(1+k_\tau)\|_a
 \le C\left(1+\frac{\delta^{-(2\nu-d/a-1)_+}}{\delta+\tau-u}\right).
\end{equation}
Set $y_0=\xi+uw$ and $R=\delta+\tau-u$. The density of $(y_0,w)$ is
bounded by $Ce^{-c'|w|^2}$. Since $\nu a<d$, integrating over $|\xi+\tau
w|\le1$ and using $k_\tau\le1$ elsewhere gives $\sup_\tau\|k_\tau\|_a\le
C$. For $|y_0|>1$ we have $k_u\le1$. For $|y_0|\le1$ we use $k_u^a\le
|y_0|^{-\nu a}$ and $\xi+\tau w=y_0+(\tau-u)w$. Applying
\eqref{pair:gaussian} with scale proportional to $\tau-u$, cutoff
$\delta+\tau^{3/2}$ and exponent $\nu a$ gives
\[
 \int\frac{e^{-c'|w|^2}\dd w}
 {(|y_0+(\tau-u)w|+\delta+\tau^{3/2})^{\nu a}}
 \le C(|y_0|+R)^{-\nu a}.
\]
For $R\le1$ we split the radial integral at $R$ and obtain
\begin{align*}
 \|k_u k_\tau\|_a^a
 &\le C+C\int_0^1 y^{d-1-\nu a}(y+R)^{-\nu a}\dd y\\
 &\le C\left(1+R^{d-2\nu a}+\int_R^1 y^{d-1-2\nu a}\dd y\right)\\
 &\le C R^{-a}\delta^{-(2\nu a-d-a)_+}.
\end{align*}
Indeed, for $\delta\le R\le y\le1$ we have $y^{d-2\nu a}\le
y^{-a}\delta^{-(2\nu a-d-a)_+}$ and $\int_R^1 y^{-1-a}\dd y\le R^{-a}/a$.
The estimate includes $2\nu a=d$. For $R>1$ the integral is bounded since
$\nu a<d$. This proves \eqref{pair:overlap}.

To integrate \eqref{pair:overlap} in time, set $h=\tau-u$ and use
\[
 \int_0^{T-h}\frac{\dd u}{\sqrt{u(u+h)}}
 =2\operatorname{arsinh}\sqrt{\frac{T-h}{h}}
 \le C(1+\log(T/h)),\qquad 0<h<T.
\]
Applying Minkowski's inequality to $I_\delta^2$ and using
\eqref{pair:overlap} yields
\begin{align*}
 \|I_\delta\|_{2a}^2
 &\le 2\int_{0<u<\tau<T}\frac{\|(1+k_u)(1+k_\tau)\|_a}{\sqrt{u\tau}}\dd u\dd\tau\\
 &\le C_T+C\delta^{-(2\nu-d/a-1)_+}\int_0^T\frac{1+\log(T/h)}{\delta+h}\dd h .
\end{align*}
The substitution $h=Ty$ gives
\[
 \int_0^T\frac{1+\log(T/h)}{\delta+h}\dd h
 \le C_T\left(\frac1\delta\int_0^\delta(1-\log y)\dd y+\int_\delta^1\frac{1-\log y}{y}\dd y\right)
 \le C_T\log^2(e/\delta).
\]
This proves \eqref{pair:free-moments}.
\end{proof}

\section{The integrated quadratic drift}
\subsection{The modified system and the fluctuation equation}

Fix $0<\theta<1$ and a finite set $\mathcal P$ of exponents satisfying
\begin{equation}\label{eq:intro-q-range}
 u>2,\qquad u\lambda_*>d-\theta,\qquad
 0<b_u<m_*/u,\qquad u'=u/(u-1)\quad (u\in\mathcal P).
\end{equation}
Take $j,q,q_1,\ell\in\mathcal P$ with $j<q<q_1$, $q\lambda_*>d$ and
$\ell\lambda_*>d-\theta/2$. Then $\nu q_1'<\nu q'<d$. The modified
system has a common radius $a_N$ for all $u\in\mathcal P$.
We split the force at radius $R$ in \eqref{pair:mean-def} and truncate
the kernel in \eqref{br:drift} at radius $\delta$ or $h$.

Let $\Pp_N$ denote the path law on $C([0,T];\R^{2dN})$ of
\eqref{eq:intro-riesz-particle} with initial law $F_N^0$ and time
marginals $F_N(t)$. Fix a smooth function $\chi:[0,\infty)\to[0,1]$ equal
to one on $[0,1]$ and zero on $[2,\infty)$. For $h>0$ set
\[
 K_h(x)=(1-\chi(|x|/h))K(x),\qquad K_h^\circ=K-K_h .
\]

\Needspace{12\baselineskip}
\begin{lemma}\label{lem:bridge}
Let $d\ge2$, $0<s<d/2$, $c_{d,s}>0$ and $\sigma>0$. Assume
\eqref{eq:intro-initial-decay} and let $f$ solve \eqref{eq:intro-riesz-vpfp}
with bounded field on $[0,T]$. There exist $L>0$ independent of $N$,
radii $0<a_N\le1/2$ and exchangeable particles
$\widetilde Z_i=(\widetilde X_i,\widetilde V_i)$ satisfying
\[
 \dd\widetilde X_i=\widetilde V_i\dd t,\qquad
 \dd\widetilde V_i=\left(\frac1N\sum_{k\ne i}
 K(\widetilde X_i-\widetilde X_k)+\Delta_i\right)\dd t+\sqrt{2\sigma}\dd B_i,
\]
where
\[
 \overline E_{i,N}=\frac1N\sum_{k\ne i}K_{a_N}(\widetilde X_i-\widetilde X_k),
 \qquad \Delta_i=\big(\chi(|\overline E_{i,N}|/L)-1\big)\overline E_{i,N} .
\]
The initial sample is independent of the Brownian motions. Its law
$G_N^0$ is obtained by conditioning $F_N^0$ on a
permutation-invariant event of probability $p_N\ge1/2$ with
\begin{equation}\label{eq:common-riesz-conditioning-cost}
 G_N^0\le2F_N^0,\qquad
 \|G_N^0-F_N^0\|_{\TV}=2(1-p_N)\le C_TN^{2-d/s}.
\end{equation}
The paths are continuous and free of collisions. Write
$\widetilde{\Pp}_N$ for their law, $\widetilde{\E}$ for expectation
and $\widetilde G_{N,k}(t)$ for the density of the first $k$ particles.
There is a probability density $n$ independent of $N$ and $t$ such
that for $u\in\mathcal P$, $1\le k\le\min\{3,N\}$ and
$w\in L^{u'}(n^{\otimes k})$ we have
\begin{equation}\label{br:dual}
 \int |w|\,|\widetilde G_{N,k}(t)-f_t^{\otimes k}|\dd\mathbf z_k
 \le C_T N^{-b_u}\|w\|_{L^{u'}(n^{\otimes k})}.
\end{equation}
With $M_1=(M+3d)/4>d$ and some $\gamma_*>0$ we have
\begin{equation}\label{br:envelope}
 f_t(x,v)\le C_T n(x,v),\qquad
 n(x,v)\le C_T\langle x\rangle^{-M_1}e^{-\gamma_*|v|^2}.
\end{equation}
For $1\le i<k\le4$ put
\[
 S_{ik}=\ind_{\{0<|x_i-x_k|<1\}}|x_i-x_k|^{-\theta}|v_i-v_k|^2,
 \qquad W=1+\sum_{1\le i<k\le4}S_{ik},
\]
where $S_{ik}=0$ for $x_i=x_k$. For $N\ge4$, $u\in\mathcal P$ and
any measurable $w$ with finite right-hand side, we have
\begin{equation}\label{br:four}
 \int_0^T\!\!\int |w|\,|\widetilde G_{N,4}-f_t^{\otimes4}|\dd\mathbf z_4\dd t
 \le C_T N^{-b_u}\left(\int_0^T\!\!\int
 \frac{|w|^{u'}}{W^{1/(u-1)}}\dd n^{\otimes4}\dd t\right)^{1/u'} .
\end{equation}
The change in the drift and the distance between the path laws satisfy
\begin{align}
 &\widetilde{\E}\sup_{t\le T}\max_{i\le N}\big(|\Delta_i(t)|+|\Delta_i(t)|^2\big)
 \le C_T N^{-b_j},\label{br:clip}\\
 &\|\widetilde{\Pp}_N-\Pp_N\|_{\TV}
 \le C_T\big(N^{-b_j}+N^{2-d/s}\big).\label{br:path}
\end{align}
The constants are uniform in $N$ and $t\in[0,T]$ and may depend on
the data and field bounds, $d,s,c_{d,s},\sigma,T$, the fixed cutoff
and the fixed parameters in this subsection.
\end{lemma}

\begin{proof}
The bound on $E_f$ and the continuation criterion of
\cite[Lemma~A.3]{JiangWuWeighted} imply $T<T_*$ in the notation of that
paper. Since \eqref{eq:common-derived-f-envelope} bounds
$\|\rho_f(0)\|_\infty$, we choose the event of
\cite[Proposition~3.1]{JiangWuWeighted} with a threshold uniform in the
approximations of \cite[Lemma~A.3]{JiangWuWeighted}. Restricting the
product density to this event and dividing by $p_N$ proves
\eqref{eq:common-riesz-conditioning-cost}.

With the cutoff of \cite[(3.7), (3.14)]{JiangWuWeighted} and $L$ equal to
$B$ in \cite[(3.16)]{JiangWuWeighted}, the acceleration in
\cite[(3.17)--(3.18)]{JiangWuWeighted} takes the form
\[
 \frac1N\sum_{k\ne i}K_{a_N}^\circ(\widetilde X_i-\widetilde X_k)
 +\chi(|\overline E_{i,N}|/L)\overline E_{i,N}
 =\frac1N\sum_{k\ne i}K(\widetilde X_i-\widetilde X_k)+\Delta_i .
\]
For fixed $N$, the map $y\mapsto\chi(|y|/L)y$ has bounded derivative, and
\[
 \|\overline E_{i,N}\|_\infty\le C a_N^{-\nu},\qquad
 \sum_{k=1}^N\|\nabla_{x_k}\overline E_{i,N}\|_\infty
 \le \frac{2(N-1)}{N}\|\nabla K_{a_N}\|_\infty
 \le C a_N^{-\nu-1}.
\]
Thus \cite[Proposition~B.2]{JiangWuWeighted} applies with the potential
associated with $K_{a_N}^\circ$. Pathwise uniqueness and permutation
invariance imply exchangeability.

The inequalities in \eqref{eq:intro-q-range} give
\[
 \min_{u\in\mathcal P}(u\lambda_*-d+\theta)>0,\qquad
 \max_{u\in\mathcal P}u b_u<m_* .
\]
By \cite[Proposition~5.11, (5.27), (5.42)]{JiangWuWeighted} we may
choose a common radius $a_N$ for all $u\in\mathcal P$, taking $a_1=\bar a$
as in that proof. Both \cite[(5.41)]{JiangWuWeighted}
and the subsequent acceleration estimate are uniform for this choice of $a_N$.
Setting $u=j$ gives \eqref{br:path} and \eqref{br:clip}.

For $u\in\mathcal P$ let $\omega_u(z)=e^{c_u(1+|v|^2)}\langle
x\rangle^{(u-1)M_1}$ be the weight of \cite[Lemma~5.7]{JiangWuWeighted},
where $c_u=\lambda_1(T)/4>0$ is independent of $N$ and $a_N$. For $1\le
k\le\min\{3,N\}$ we have by \cite[Proposition~5.11,
(5.40)]{JiangWuWeighted}
\[
 \sup_{t\le T}\|\widetilde G_{N,k}(t)-f_t^{\otimes k}\|_{L^u(\omega_u^{\otimes k})}
 \le C_T N^{-b_u}.
\]
Since $\mathcal P$ is finite, we can choose
$0<\gamma_*\le\min\{a_f,\min_{u\in\mathcal P}c_u/(u-1)\}$ with $a_f$ as in
\eqref{eq:common-derived-f-envelope}. Let $n(z)=c\langle
x\rangle^{-M_1}e^{-\gamma_*|v|^2}$, where $c$ normalizes the mass to one.
Then \eqref{br:envelope} holds and $\omega_u^{-1/(u-1)}\le Cn$. H\"older's
inequality with weight $\omega_u^{\otimes k}$ proves \eqref{br:dual}.

For $k=4$ take $S_{ik}$ as in \cite[(4.2)]{JiangWuWeighted}.
For the same $a_N$, absorbing $C^k=C^4$ into the constant in
\cite[Corollary~5.12, (5.44)]{JiangWuWeighted} yields
\[
 \int_0^T\!\!\int W|\widetilde G_{N,4}-f_t^{\otimes4}|^u\omega_u^{\otimes4}\dd\mathbf z_4\dd t\le C N^{-u b_u}.
\]
Since $(W\omega_u^{\otimes4})^{-1/(u-1)}\le C W^{-1/(u-1)}n^{\otimes4}$,
another application of H\"older's inequality on $[0,T]\times\R^{8d}$
proves \eqref{br:four}.
\end{proof}

For $k\le\min\{3,N\}$, \eqref{br:dual} at $u=q_1$ and
\eqref{br:envelope} imply the uniform bound
\begin{equation}\label{br:small}
 \widetilde{\E}|w(\widetilde Z_1(t),\ldots,\widetilde Z_k(t))|
 \le C_T\big(\|w\|_{L^1(n^{\otimes k})}+N^{-b_{q_1}}\|w\|_{L^{q_1'}(n^{\otimes k})}\big)
 \le C_T\|w\|_{L^{q_1'}(n^{\otimes k})}.
\end{equation}
We use the usual augmentation of the filtration generated by the
initial sample and the Brownian motions. Set
\[
 \widetilde\mu_N(t)=\frac1N\sum_i\delta_{\widetilde Z_i(t)},\qquad
 \widetilde\eta_N(t)=\sqrt N(\widetilde\mu_N(t)-f_t\dd z).
\]

For every bounded deterministic $\varphi$ and $0\le t\le T$,
\eqref{eq:exchange} for the modified system and \eqref{br:dual} with $u=j$
yield
\begin{equation}\label{br:fixed}
 \widetilde{\E}|\langle\widetilde\eta_N(t),\varphi\rangle|^2
 \le C(1+N^{1-b_j})\|\varphi\|_\infty^2
 \le C N^{1-b_j}\|\varphi\|_\infty^2 .
\end{equation}

Let $b:[0,T]\times\R^{2d}\to\R^d$ be a bounded deterministic Borel
field. Write $b_t=b(t,\cdot)$ and $\|b\|_\infty=\sup_{t,z}|b_t(z)|$.
For $z=(x,v)$ and $z'=(y,v')$ define
\begin{equation}\label{br:drift}
 \begin{aligned}
 R_N(t,b)&=\frac1{2\sqrt N}\iint K(x-y)\cdot\big(b_t(z)-b_t(z')\big)\widetilde\eta_N(t,\dd z)\widetilde\eta_N(t,\dd z'),\\
 \mathcal D_N(t,b)&=R_N(t,b)+\frac1{\sqrt N}\sum_{i=1}^N\Delta_i(t)\cdot b_t(\widetilde Z_i(t)).
 \end{aligned}
\end{equation}
The integral converges absolutely since $K(0)=0$, the particles never
collide and $\sup_{t\le T}\||K|*\rho_f(t)\|_\infty<\infty$. For $a=1,2$ we
deduce from \eqref{br:clip} that
\begin{equation}\label{br:drift-error}
 \begin{aligned}
 \widetilde{\E}\int_0^T|\mathcal D_N(u,b)-R_N(u,b)|^a\dd u
 &\le T N^{a/2}\|b\|_\infty^a\widetilde{\E}\sup_{u\le T}\max_i|\Delta_i(u)|^a\\
 &\le C_T\|b\|_\infty^a N^{a/2-b_j}.
 \end{aligned}
\end{equation}

Fix $t\le T$ and $g\in\mathcal S(\R^{2d})$. For $u\le t$ take either
$\varphi_u=g$ or $\varphi_u=Q_{u,t}g$. The drift relative to $E_f$ is
\[
 D_i(u)=\frac1{\sqrt N}\int K(\widetilde X_i(u)-y)\widetilde\eta_N(u,\dd z')+\Delta_i(u).
\]

Almost surely the minimum distance between distinct particles on $[0,T]$
is positive. Thus $D_i$ is integrable in time. Substituting
$\widetilde\mu_N=f_u\dd z+N^{-1/2}\widetilde\eta_N$ and using the oddness
of $K$, we find
\begin{align*}
 \frac1{\sqrt N}\sum_i (D_i(u)-\Delta_i(u))\cdot\nabla_v\varphi_u(\widetilde Z_i(u))
 &=\iint K(x-y)\cdot\nabla_v\varphi_u(z)\widetilde\mu_N(u,\dd z)\widetilde\eta_N(u,\dd z')\\
 &=\langle\widetilde\eta_N(u),\mathcal B_u\varphi_u\rangle +R_N(u,\nabla_v\varphi).
\end{align*}
For $\varphi_u=g$ we use It\^o's formula and \eqref{eq:intro-riesz-vpfp}.
For $\varphi_u=Q_{u,t}g$ we use \eqref{lin:single-ito} and
\eqref{lin:continuum} in \Cref{lin:ito}. Subtracting the equation for $f$
from that for the empirical measure gives
\begin{equation}\label{fl:both}
 \begin{aligned}
 \dd\langle\widetilde\eta_N(u),\varphi_u\rangle
 &=\mathcal D_N(u,\nabla_v\varphi)\dd u
 +\sqrt{2\sigma/N}\sum_i \nabla_v\varphi_u(\widetilde Z_i(u))\cdot\dd B_i(u)\\
 &\quad+
 \begin{cases}
 \langle\widetilde\eta_N(u),A_ug\rangle\dd u,&\varphi_u=g\ \text{for all }u,\\
 0,&\varphi_u=Q_{u,t}g\ \text{for all }u.
 \end{cases}
 \end{aligned}
\end{equation}
Integrating from $0$ to $t$ with $\varphi_u=Q_{u,t}g$ gives
\begin{equation}\label{fl:rep}
 \begin{aligned}
 \langle\widetilde\eta_N(t),g\rangle
 &=\langle\widetilde\eta_N(0),Q_{0,t}g\rangle
  +\sqrt{2\sigma/N}\sum_i\int_0^t
  \nabla_vQ_{u,t}g(\widetilde Z_i(u))\cdot\dd B_i(u)+e_N(t,g),\\
 e_N(t,g)&=\int_0^t\mathcal D_N(u,\nabla_v Q_{u,t}g)\dd u .
 \end{aligned}
\end{equation}
We first estimate the integral of $\mathcal D_N(u,b)$ for $b$ independent
of the terminal time $t$. Section~\ref{sec:pathproof} treats $\nabla_v
Q_{u,t}g$ using \eqref{lin:time}.

\subsection{The two-particle backward equation}\label{sec:corrector}

Assume $\|b\|_\infty\le1$ and suppose that $b$ is Borel and jointly
continuous on each open interval of a finite partition of $[0,T]$. Fix
$N\ge3$ and $0<\delta\le1$.

Let $R_{N,\delta}$ denote $R_N$ in \eqref{br:drift} with $K$ replaced
by $K_\delta$. By definition, $K_h(0)=K_h^\circ(0)=0$.
For $1\le a\le q'$ we have $\nu a<d$. By \eqref{br:envelope}, polar
integration gives uniformly in $x$
\begin{equation}\label{pair:radial}
 \begin{aligned}
& \|K(x-\cdot)\|_{L^a(\rho_n)}\le C,\qquad
 \|K_\delta^\circ(x-\cdot)\|_{L^a(\rho_n)}\le C\delta^{d/a-\nu},\\
& \|K_\delta(x-\cdot)\|_{L^{2a}(\rho_n)}^2\le C \log(e/\delta)\delta^{-(2\nu-d/a)_+}.
 \end{aligned}
\end{equation}
For $a\in\{1/2,1\}$ and $u\in\mathcal P$ satisfying
$u\lambda_*>d-a\theta$, we also have the weighted estimate
\begin{equation}\label{pair:weighted-radial}
 \sup_{z_1}\left(\int_{|x_1-x_2|<R}
 \frac{(1+|K(x_1-x_2)|)^{u'}}{(1+S_{12})^{a/(u-1)}}\dd n(z_2)
 \right)^{1/u'}
 \le C R^{\lambda_*-(d-a\theta)/u},\qquad 0<R\le1 .
\end{equation}
By \eqref{br:envelope} the integral on the left is bounded by
\begin{align*}
 &C\int_0^R y^{d-1-\nu u'+a\theta/(u-1)}\dd y
 \int_{\R^d}|v_1-v_2|^{-2a/(u-1)}e^{-\gamma_*|v_2|^2}\dd v_2
 \le C R^{(u\lambda_*-d+a\theta)/(u-1)}.
\end{align*}
For $r=2a/(u-1)<2\le d$, the velocity integral is bounded by
$|\mathbb S^{d-1}|/(d-r)+(\pi/\gamma_*)^{d/2}$, uniformly in $v_1$.
The radial integral equals
$(u-1)R^{(u\lambda_*-d+a\theta)/(u-1)}/(u\lambda_*-d+a\theta)$.

The diagonal of $\widetilde\mu_N^{\otimes2}$ contributes zero to
$R_N-R_{N,\delta}$. For distinct indices we write $\widetilde
G_{N,2}=f_t^{\otimes2}+(\widetilde G_{N,2}-f_t^{\otimes2})$. Using
$\||K_\delta^\circ|*\rho_f(t)\|_\infty\le C\delta^{\lambda_*}$ for terms
containing $f_t$, and \eqref{br:dual} and \eqref{pair:radial} for the
difference of densities, we obtain
\begin{equation}\label{pair:truncation}
 \widetilde{\E}\int_0^T |R_N(t,b)-R_{N,\delta}(t,b)|\dd t
 \le C\sqrt N(\delta^{\lambda_*}+N^{-b_u}\delta^{\lambda_*-d/u}),
 \qquad u\in\{q,q_1\}.
\end{equation}

The oddness of $K_\delta$ makes $\mathcal K_{t,\delta}$ symmetric. We
center it in each variable by setting
\[
 \begin{aligned}
 \mathcal K_{t,\delta}(z,z')&=\tfrac12 K_\delta(x-y)\cdot\big(b_t(z)-b_t(z')\big),\quad 
 a_t(z)=\int \mathcal K_{t,\delta}(z,z') f_t(z')\dd z',\\
 h_t(z,z')&=\mathcal K_{t,\delta}(z,z')-a_t(z)-a_t(z')+\langle f_t,a_t\rangle .
 \end{aligned}
\]
As $\widetilde\mu_N$ and $f_t$ both have mass one, we have
\[
 \iint \mathcal K_{t,\delta}\dd(\widetilde\mu_N-f_t)^{\otimes2}
 =\iint h_t\dd\widetilde\mu_N^{\otimes2}.
\]
Separating the diagonal yields
\begin{equation}\label{pair:center}
 R_{N,\delta}(t,b)
 =N^{-3/2}\sum_{i\ne k}h_t(\widetilde Z_i,\widetilde Z_k)+N^{-3/2}\sum_ih_t(\widetilde Z_i,\widetilde Z_i).
\end{equation}
Since $h_t(z,z)=\langle f_t,a_t\rangle-2a_t(z)$ and $\|a_t\|_\infty\le C$
by \eqref{pair:radial}, the diagonal contributes at most $C N^{-1/2}$.

We solve the backward equation with source $h_t$ by setting
\begin{equation}\label{pair:corrector}
 u_t=\int_t^T P_{t,u}^{\otimes2}h_u\dd u,\qquad
 g_t=\nabla_{v_1}u_t .
\end{equation}
For fixed $\delta$, the continuity of $f$ in $L^1$ implies that $h_t$ is
bounded and jointly continuous on each open time interval. By symmetry and
\eqref{lin:pair-center} we have
\begin{equation}\label{pair:zero}
 \int u_t(z,z')f_t(z')\dd z'=\int u_t(z',z)f_t(z')\dd z'=0,
 \qquad \int g_t(z,z')f_t(z')\dd z'=0 .
\end{equation}
Let $\xi=x-y$, $w=v-v'$ and let $k_\tau$ be as in \Cref{lem:time-kernels}.
By \eqref{pair:radial} we have $|h_t|\le C(1+(|\xi|+\delta)^{-\nu})$.
Under the free evolution $(S_{2\sigma}(\tau))^{\otimes2}$ in
\eqref{lin:gaussian}, the relative position has the law of $\xi+\tau
w+\sqrt{8\sigma/3}\,\tau^{3/2}G$ with $G$ a standard Gaussian vector. Thus
\eqref{lin:gaussian} and \eqref{pair:gaussian} imply
\begin{equation}\label{pair:pointwise}
 \begin{aligned}
 |u_t(z,z')|\le C\int_0^{T-t}(1+k_\tau(\xi,w))\dd\tau,\quad
 |g_t(z,z')|\le C\int_0^{T-t}\tau^{-1/2}(1+k_\tau(\xi,w))\dd\tau .
 \end{aligned}
\end{equation}
By \eqref{pair:pointwise}, $|u_t|+|g_t|\le C_T I_\delta$. For $1\le a\le
q'$ we have $\nu a<d$. Taking norms in $n^{\otimes2}$ and applying
\eqref{pair:free-moments}, we obtain
\begin{equation}\label{pair:moments}
 \|u_t\|_{2a}^2+\|g_t\|_{2a}^2
 \le C\log^2(e/\delta)\delta^{-(2\nu-d/a-1)_+}.
\end{equation}

Integration along free trajectories gives an $L^{j'}(n)$ bound on the
velocity gradient, including the case $\nu j'\ge d$.

\begin{lemma}\label{lem:crossing}
The gradient in \eqref{pair:corrector} satisfies
\begin{equation}\label{pair:conditional}
 \sup_{t,z}\|g_t(z,\cdot)\|_{L^{j'}(n)}\le C_{T,j}.
\end{equation}
The constant is independent of $\delta$.
\end{lemma}

\begin{proof}
For $0<R\le1$ put
\[
 J_R(\xi,w)=\int_0^T \tau^{-1/2}\ind_{\{|\xi+\tau w|\le R\}}\dd\tau .
\]
For $w\ne0$ the set of $\tau\in[0,T]$ with $|\xi+\tau w|\le R$ has length
at most $2R/|w|$. Since $1<j'<2$, H\"older's inequality gives
\[
 J_R(\xi,w)^{j'}
 \le (2R/|w|)^{j'-1}\int_0^T\tau^{-j'/2}\ind_{\{|\xi+\tau w|\le R\}}\dd\tau .
\]
For fixed $z=(x,v)$, $\tau$ and $v'$, we integrate in $y$ over
$B_R(x+\tau(v-v'))$. By \eqref{br:envelope} we obtain
\begin{align*}
 \int J_R(x-y,v-v')^{j'} n(y,v')\dd y\dd v'
 &\le C R^{d+j'-1}\int_0^T\tau^{-j'/2}\dd\tau \int_{\R^d}|v-v'|^{1-j'}e^{-\gamma_*|v'|^2}\dd v'\\
 &\le C_{T,j}R^{d+j'-1}.
\end{align*}
The time integral is finite since $j'<2$. Splitting at $|v-v'|=1$ bounds
the velocity integral by $|\mathbb S^{d-1}|/(d+1-j')+(\pi/\gamma_*)^{d/2}$
uniformly in $v$. The set $v'=v$ is $n$-null. To sum over dyadic radii we
use
\[
 k_\tau(\xi,w)\le C\left(1+\sum_{k\ge0}2^{k\nu} \ind_{\{|\xi+\tau w|\le 2^{-k}\}}\right).
\]
Inserting this bound in \eqref{pair:pointwise} and applying Minkowski's
inequality to the partial sums, we obtain by monotone convergence
\[
 \|g_t(z,\cdot)\|_{L^{j'}(n)}
 \le C_{T,j}\left(1+\sum_{k\ge0}2^{-k(\lambda_*-(d-1)/j)}\right).
\]
The series converges since $1+(d-1)/j'-\nu=\lambda_*-(d-1)/j>0$ by
\eqref{eq:intro-q-range}.
\end{proof}

Put $e_a=(2\nu-d-a)_+$ for $a\ge0$.
At time $t$ write $g_{ik}=g_t(\widetilde Z_i,\widetilde Z_k)$ and
$\widetilde X_{ik}=\widetilde X_i-\widetilde X_k$. In integrals against
a density we use the corresponding functions of $z_i,z_k$. For
$0<R\le1$ define
\begin{equation}\label{pair:mean-def}
 \Gamma_i=\frac1N\sum_{k\ne i}g_{ik},\qquad
 D_{i,R}=\frac1N\sum_{k\ne i}K_R(\widetilde X_{ik})-(K_R*\rho_f(t))(\widetilde X_i).
\end{equation}
Replacing $K_R$ by $K_R^\circ$ in $D_{i,R}$ defines
$D_{i,R}^\circ$, so $D_i=D_{i,R}+D_{i,R}^\circ+\Delta_i$.

For $\Gamma_1$ and $D_{1,R}$ we use the same variance estimate. Let $c$ be
a bounded vector kernel with $\int c(z,z')\dd f_t(z')=0$ and
$\sup_z\|c(z,\cdot)\|_{L^{u'}(n)}\le C$ for some $u\in\mathcal P$. Set
$c_{1k}=c(\widetilde Z_1,\widetilde Z_k)$. Since $c_{12}\cdot c_{13}$
integrates to zero against $f_t^{\otimes3}$, \eqref{br:dual} gives
\begin{align*}
 \big|\widetilde{\E}(c_{12}\cdot c_{13})\big|
 &=\left|\int c_{12}\cdot c_{13}(\widetilde G_{N,3}-f_t^{\otimes3})\dd\mathbf z_3\right|\\
 &\le C N^{-b_u}\left(\int\left(\int |c(z_1,z)|^{u'}\dd n(z)\right)^2\dd n(z_1)\right)^{1/u'}\le C N^{-b_u}.
\end{align*}
Exchangeability now yields
\begin{equation}\label{pair:average}
 \begin{aligned}
 \widetilde{\E}\left|\frac1N\sum_{k=2}^N c_{1k}\right|^2
 &=\frac{N-1}{N^2}\widetilde{\E}|c_{12}|^2
   +\frac{(N-1)(N-2)}{N^2}\widetilde{\E}[c_{12}\cdot c_{13}]\\
 &\le N^{-1}\widetilde{\E}|c_{12}|^2+C N^{-b_u}.
 \end{aligned}
\end{equation}
For $\Gamma_1$, \eqref{pair:zero} and \Cref{lem:crossing} allow us to take
$c=g_t$ and $u=j$. For $D_{1,R}$ we take $u=q$ and
$c(z,z')=K_R(x-y)-(K_R*\rho_f(t))(x)$ by \eqref{pair:radial}. In this case
\[
 D_{1,R}=\frac1N\sum_{k=2}^N c_{1k}
 -\frac1N(K_R*\rho_f(t))(\widetilde X_1),
 \qquad \|K_R*\rho_f(t)\|_\infty\le C .
\]
Applying \eqref{br:dual} with $u=q$ to the diagonal term $|c_{12}|^2$ and
using \eqref{pair:radial}, we find
\[
 \widetilde{\E}|c_{12}|^2
 \le C\big(\|c\|_{L^2(n^{\otimes2})}^2 +N^{-b_q}\|c\|_{L^{2q'}(n^{\otimes2})}^2\big)
 \le C\log(e/R)R^{-e_0}(1+N^{-b_q}R^{-d/q}).
\]
Here $(2\nu-d/q')_+\le e_0+d/q$. The square of the correction term in
$D_{1,R}$ is bounded by $C/N^2$, so \eqref{pair:average} yields
\begin{equation}\label{pair:far}
 \widetilde{\E}|D_{1,R}|^2
 \le C\left(N^{-b_q}+N^{-1}\log(e/R)R^{-e_0}(1+N^{-b_q}R^{-d/q})\right).
\end{equation}

\subsection{First moment of the integrated drift}

\begin{lemma}
Let $X$ be a jointly measurable real process on $[0,T]$, with
$|X|\le L$ almost everywhere. Then for every integer $J\ge0$ we have
\begin{equation}\label{pair:dyadic}
 \E\sup_{t\le T}\left|\int_0^t X_u\dd u\right|
 \le (J+1)\sup_{\varepsilon}
 \E\left|\int_0^T\varepsilon(u)X_u\dd u\right|+LT2^{-J},
\end{equation}
where $\varepsilon$ ranges over deterministic signs constant on
the dyadic intervals of length $T2^{-J}$.
\end{lemma}

\begin{proof}
Let $a_{\ell k}$ be the integral of $X$ over the $k$th dyadic interval of
level $\ell$. The interval from $0$ to a grid point of level $J$ is a
disjoint union of at most one dyadic interval per level. Rounding $t$ down
to the nearest such point gives
\[
 \sup_{t\le T}\left|\int_0^t X_u\dd u\right|
 \le\sum_{\ell=0}^J\max_{k\le 2^\ell}|a_{\ell k}|+LT2^{-J}.
\]
For independent symmetric signs $\varepsilon_i$ we have pathwise
\[
 \max_k|a_{\ell k}|
 =\max_k\left|\E_\varepsilon\varepsilon_k \sum_i\varepsilon_i a_{\ell i}\right|
 \le\E_\varepsilon\left|\sum_i\varepsilon_i a_{\ell i}\right|.
\]
For each realization of the signs, the resulting function is constant on
the intervals of level $J$. We conclude by taking expectations and
applying Fubini's theorem.
\end{proof}

Since $\|\widetilde\eta_N(t)\|_{\TV}\le2\sqrt N$ and
$\|K_\delta\|_\infty\le C\delta^{-\nu}$, \eqref{br:drift} gives
$|R_{N,\delta}(t,b)|\le C\sqrt N\delta^{-\nu}$ for $\|b\|_\infty\le1$.
Furthermore $\varepsilon(t)R_{N,\delta}(t,b)=R_{N,\delta}(t,\varepsilon
b)$. For $\delta=N^{-\kappa}$ with $\kappa>0$, taking
$J=\lceil\log_2(N^2\delta^{-\nu})\rceil$ in the lemma yields
\[
 \widetilde{\E}\sup_{t\le T}\left|\int_0^t R_{N,\delta}(u,b)\dd u\right|
 \le C_{T,\kappa}\log(eN)\sup_{\varepsilon}
 \widetilde{\E}\left|\int_0^T R_{N,\delta}(u,\varepsilon b)\dd u\right|
 +C_TN^{-3/2}.
\]
Multiplication by $\varepsilon$ preserves the supremum norm and the
H\"older seminorms in $x,v$ and only refines the time partition.
It thus suffices to bound the integral up to $T$ uniformly in the partition.

For $u_t$ in \eqref{pair:corrector} set
\[
 Y_t=N^{-3/2}\sum_{i\ne k}u_t(\widetilde Z_i,\widetilde Z_k).
\]
By symmetry $\nabla_{v_2}u_t(\widetilde Z_i,\widetilde Z_k)=g_{ki}$.
Interchanging $i$ and $k$ in the second sum and using
\eqref{pair:mean-def}, we obtain for arbitrary vectors $a_i$
\[
 N^{-3/2}\sum_{i\ne k}(a_i\cdot g_{ik}+a_k\cdot g_{ki})
 =\frac2{\sqrt N}\sum_i a_i\cdot\Gamma_i .
\]
Applying this identity to the drift and martingale terms in
\eqref{lin:pair-ito} gives
\begin{equation}\label{pair:ito}
 \dd Y_t=-N^{-3/2}\sum_{i\ne k} h_t(\widetilde Z_i,\widetilde Z_k)\dd t
+\frac2{\sqrt N}\sum_i D_i\cdot\Gamma_i\dd t
 +2\sqrt{\frac{2\sigma}{N}}\sum_i\Gamma_i\cdot\dd B_i(t).
\end{equation}
Since $u_T=0$, we have $Y_T=0$. In the expansion of $|Y_0|^2$ under
$F_N^0$, each term in which an index occurs only once vanishes by
\eqref{pair:zero}. The two orderings of each remaining pair give
\[
 \int |Y_0|^2\dd F_N^0(\mathbf z_N)
 =\frac{2(N-1)}{N^2}\int |u_0|^2f_0^{\otimes2}\dd\mathbf z_2 .
\]
Since $G_N^0\le2F_N^0$ by \eqref{eq:common-riesz-conditioning-cost}, we
deduce from \eqref{pair:moments} that
\[
 \widetilde{\E}|Y_0|^2\le\frac{4(N-1)}{N^2}\int |u_0|^2 f_0^{\otimes2}\dd\mathbf z_2
 \le C \log^2(e/\delta) N^{-1}\delta^{-e_1}.
\]
For fixed $\delta>0$, \eqref{pair:pointwise} gives
$\sup_{i,t}|\Gamma_i(t)|\le C_T(1+\delta^{-\nu})$.
Thus the martingale $M$ in \eqref{pair:ito}, with $M_0=0$, is square
integrable. Orthogonality and exchangeability give
\[
 [M]_T=\frac{8\sigma}{N}\sum_i\int_0^T|\Gamma_i|^2\dd t,\qquad
 \widetilde{\E}[M]_T=8\sigma\int_0^T\widetilde{\E}|\Gamma_1|^2\dd t .
\]
Integrating \eqref{pair:ito} from $0$ to $T$ and adding the diagonal term
in \eqref{pair:center}, we obtain
\begin{equation}\label{pair:terminal}
 \int_0^T R_{N,\delta}(t,b)\dd t
 =Y_0+M_T+\frac2{\sqrt N}\sum_i\int_0^T D_i(t)\cdot\Gamma_i\dd t +N^{-3/2}\sum_i\int_0^Th_t(\widetilde Z_i,\widetilde Z_i)\dd t .
\end{equation}

We split the force in $D_i$ at $R>\delta$ and retain $K_\delta$ in
\eqref{pair:corrector}. When the force and $g_t$ involve the same pair, we
use cancellation in the velocity derivative of the free kernel.

\begin{lemma}\label{lem:frozen}
Assume $q_1>4d$ and $\nu q_1'<d$. Let $b$ be a bounded deterministic
Borel field, jointly continuous on the open time intervals of a finite
partition of $[0,T]$. Assume that the H\"older seminorms
$[b_t]_{x,1/6}$ and $[b_t]_{v,1/2}$, taken in the indicated variable,
are integrable in $t$. For $0<\delta\le1$ the gradient in
\eqref{pair:corrector} satisfies
\[
 \begin{aligned}
 &~\int_0^T\big\||K(x-y)|\,|g_t|\big\|_{L^{q_1'}(n^{\otimes2})}\dd t\\
 &\le C_{T,q_1}\log(e/\delta)\,\delta^{-(2\nu-d/q_1'-3/4)_+}
 \left(\|b\|_\infty+\int_0^T\big([b_t]_{x,1/6}+[b_t]_{v,1/2}\big)\dd t\right).
 \end{aligned}
\]
The bound is uniform in the time partition.
\end{lemma}

\begin{proof}
By homogeneity take $\|b\|_\infty+\int_0^T([b_t]_{x,1/6}+[b_t]_{v,1/2})\dd
t\le1$. For $0<\tau\le T-t$ write $S(\tau)=(S_\sigma(\tau))^{\otimes2}$
and $\bar S(\tau)=(S_{2\sigma}(\tau))^{\otimes2}$.
For fixed $\delta$ the kernel $h$ is bounded, so we may differentiate
\eqref{pair:corrector} under the integral by \eqref{lin:gaussian}. In the
two-particle version of \eqref{eq:kernel-backward} we apply
$|\nabla_{v_1}S(r)J|\le C r^{-1/2}\bar S(r)|J|$ to the outer semigroup and
\eqref{lin:gaussian} to the inner one. Since $E_f$ is bounded, we obtain
\[
 |\nabla_{v_1}(P_{t,t+\tau}^{\otimes2}-S(\tau))h_{t+\tau}|
 \le C\int_0^\tau
 \frac{\bar S(r)\bar S(\tau-r)|h_{t+\tau}|}{\sqrt{r(\tau-r)}}\dd r
 \le C_T(1+k_\tau).
\]
Here $C[r(\tau-r)]^{-1/2}\|h\|_\infty$ is integrable in $r$ for fixed
$\delta$. In the last inequality we used $\bar S(r)\bar S(\tau-r)=\bar
S(\tau)$, the identity $\int_0^\tau[r(\tau-r)]^{-1/2}\dd r=\pi$ and
\eqref{pair:gaussian}. In $\nabla_{v_1}S(\tau)h_{t+\tau}$ the terms
arising from centering are bounded by $C\tau^{-1/2}$.

Write $z_1=(x,v)$, $z_2=(y,v')$ and $K_\delta(z_1,z_2)=K_\delta(x_1-x_2)$.
For $t+\tau$ in the interior of a partition interval and $i=1,2$ put
\[
 \bar z_i=(x_i+\tau v_i,v_i),\qquad
 z_i^\tau=\bar z_i+(\tau^{3/2}\xi_i,\sqrt\tau\,\zeta_i).
\]
For $1\le j\le d$ we first differentiate the Gaussian density and then
subtract $b_{t+\tau}(\bar z_i)$ inside the integral. We obtain
\begin{align*}
 &~\partial_{v_{1,j}}S(\tau)\mathcal K_{t+\tau,\delta}
 -\tfrac12\big(b_{t+\tau}(\bar z_1)-b_{t+\tau}(\bar z_2)\big)\cdot\partial_{v_{1,j}}S(\tau)K_\delta\\
 &=-\frac1{2\sqrt\tau}\int K_\delta(z_1^\tau,z_2^\tau)\cdot \sum_{i=1}^2(-1)^{i+1}\big(b_{t+\tau}(z_i^\tau)-b_{t+\tau}(\bar z_i)\big)\\
 &\hspace{22mm}\times
(\partial_{\xi_{1,j}}+\partial_{\zeta_{1,j}})p_\sigma(\xi_1,\zeta_1)\,p_\sigma(\xi_2,\zeta_2)\dd\xi_1\dd\zeta_1\dd\xi_2\dd\zeta_2 .
\end{align*}
Each increment of $b_{t+\tau}$ is bounded in absolute value by
\[
 \tau^{1/4}\big([b_{t+\tau}]_{x,1/6}|\xi_i|^{1/6}+[b_{t+\tau}]_{v,1/2}|\zeta_i|^{1/2}\big).
\]
Absorbing the powers of $\xi_i,\zeta_i$ into $p_{2\sigma}$ and using
\eqref{pair:gaussian}, we bound the absolute value of the integral by
\[
 C_T\tau^{-1/4}
 \big([b_{t+\tau}]_{x,1/6}+[b_{t+\tau}]_{v,1/2}\big)(1+k_\tau).
\]

For the term containing $b_{t+\tau}(\bar z_i)$, let $G_h$ denote the
centered Gaussian density with covariance $h^2 I_d$, where
$h=\sqrt{4\sigma/3}\,\tau^{3/2}$. Since only the mean $\xi+\tau w$ depends
on the initial velocities, we have
\[
 \nabla_{v_1}S(\tau)K_\delta
 =\tau\,\nabla(G_h*K_\delta)(\xi+\tau w),\qquad
 |\nabla(G_h*K_\delta)(y)|\le C(|y|+\delta+h)^{-\nu-1}.
\]
Indeed, by \cite[Lemma~B.1]{JiangWuWeighted}, $|\nabla^i K_\delta(y)|\le
C(|y|+\delta)^{-\nu-i}$ for $i=0,1$, since $\delta^{-1}|y|^{-\nu}\le
2|y|^{-\nu-1}$ on the transition annulus. Put $m=|y|+\delta$. If $h\ge m$,
the estimate follows from $|\nabla G_h|\le Ch^{-1}G_{2h}$ and
\eqref{pair:gaussian}. For $h<m$ we use $\int\nabla G_h=0$ to replace
$K_\delta(y-z)$ by $K_\delta(y-z)-K_\delta(y)$. On $|z|\le m/2$ the
difference is bounded by $C|z|m^{-\nu-1}$ and $\int |z|\,|\nabla
G_h(z)|\dd z\le C$. On the complement, $|\nabla G_h(z)|\le
Ch^{-1}e^{-cm^2/h^2}G_{2h}(z)$, so \eqref{pair:gaussian} bounds the
remaining integral by $Ch^{-1}e^{-cm^2/h^2}m^{-\nu}\le Cm^{-\nu-1}$.

For $0<R\le1$ the relative density estimate in the proof of
\Cref{lem:time-kernels} gives
\begin{align*}
 \big\||K(\xi)|\ind_{\{|\xi+\tau w|\le R\}}\big\|_{L^{q_1'}(n^{\otimes2})}^{q_1'}
 &\le C\int_{|y|\le R}\int_{\R^d}|y-\tau w|^{-\nu q_1'}
e^{-c|w|^2}\dd w\dd y\\
 &\le C\int_{|y|\le R}(|y|+\tau)^{-\nu q_1'}\dd y
 \le C R^d(R+\tau)^{-\nu q_1'}.
\end{align*}
For the second inequality we use \eqref{pair:gaussian} with $\gamma=\nu
q_1'$ and Gaussian scale $\tau/\sqrt{2c}$, and let the cutoff decrease to
zero by monotone convergence. For the last inequality we bound the
integrand by $\tau^{-\nu q_1'}$ if $\tau\ge R$ and integrate $|y|^{-\nu
q_1'}$ if $\tau<R$. Since $\nu q_1'<d$, we have $|K(\xi)|\in
L^{q_1'}(n^{\otimes2})$. Thus the centering terms and the integral over
$|\xi+\tau w|+\delta+\tau^{3/2}>1$ contribute at most $C_T$ after
integration in $t$ and $\tau$.

Consider the shells $R/2<|\xi+\tau w|+\delta+\tau^{3/2}\le R$ with
$R=2^{-k}\ge\delta$ and $k\ge0$. On such a shell
$\tau\le R^{2/3}$ and $1+k_\tau\le C R^{-\nu}$.
For fixed $\tau$, the integral of the two seminorms of $b_{t+\tau}$
over $0<t<T-\tau$ is at most one. By Minkowski's inequality the
contribution of the shell is bounded by
\begin{align*}
 &C_T\int_0^{R^{2/3}}
 \big(R^{-\nu}+\tau^{-1/4}R^{-\nu}+\tau R^{-\nu-1}\big)
 \big\||K(\xi)|\ind_{\{|\xi+\tau w|\le R\}}\big\|_{L^{q_1'}(n^{\otimes2})}\dd\tau\\
 &\qquad\le C_T R^{d/q_1'-\nu}\int_0^{R^{2/3}}
 \frac{1+\tau^{-1/4}+\tau/R}{(R+\tau)^\nu}\dd\tau .
\end{align*}
The three terms in the numerator correspond to the drift, the increments
of $b$ and the derivative of $S(\tau)K_\delta$, respectively. Since
$\tau\le1$ and $\nu>1$, the substitution $\tau=Ry$ gives
\[
 \int_0^{R^{2/3}}\frac{1+\tau^{-1/4}}{(R+\tau)^\nu}\dd\tau
 \le 2 R^{3/4-\nu}\int_0^\infty\frac{y^{-1/4}}{(1+y)^\nu}\dd y
 \le C R^{3/4-\nu}.
\]
For the third term the same substitution yields
\[
 R^{-1}\int_0^{R^{2/3}}\frac{\tau}{(R+\tau)^\nu}\dd\tau
 = R^{1-\nu}\int_0^{R^{-1/3}}\frac{y}{(1+y)^\nu}\dd y
 \le C
 \begin{cases}
 R^{1/3-2\nu/3},&1<\nu<2,\\
 R^{-1}\log(e/R),&\nu=2,\\
 R^{1-\nu},&\nu>2 .
 \end{cases}
\]
For $5/4\le\nu<2$ we have
$(1/3-2\nu/3)-(3/4-\nu)=(4\nu-5)/12\ge0$.
For $\nu\ge2$ the bound is again $C R^{3/4-\nu}$ since
$\log(e/R)\le C R^{-1/4}$. For $1<\nu<5/4$, the exponent after
multiplication by $R^{d/q_1'-\nu}$ satisfies
$d/q_1'+1/3-5\nu/3>7/4+1/3-25/12=0$ by $q_1>4d$.
Summing over shells gives
\[
 C_T\sum_{0\le k\le\log_2(1/\delta)}2^{k(2\nu-d/q_1'-3/4)_+}
 \le C_T\log(e/\delta)\delta^{-(2\nu-d/q_1'-3/4)_+}.
\]
The bound involves the seminorms only through their time integrals.
\end{proof}

\begin{proposition}\label{prop:double}
Let $0<s<s_d$ and assume the hypotheses of \Cref{lem:bridge}.
The exponents in \eqref{eq:exponents} satisfy $1/2<A\le B\le P\le1$.
Given $0<\zeta<A-1/2$, we can choose the system in
\Cref{lem:bridge} with
\begin{equation}\label{pair:simul}
 b_j>P-\zeta/4,\qquad b_\ell>m_*/\ell_0-\zeta/4,\qquad
 \ell\lambda_*>d-\theta/2,\qquad \frac{Bd}{\lambda_*q_1}<\frac{\zeta}4
\end{equation}
such that
\begin{equation}\label{pair:double}
 \widetilde{\E}\sup_{t\le T}
 \left|\int_0^t\mathcal D_N(u,b)\dd u\right|
 \le C_{T,\zeta} N^{1/2-A+\zeta}
 \left(\|b\|_\infty+\int_0^T\big([b_t]_{x,1/6}+[b_t]_{v,1/2}\big)\dd t\right)
\end{equation}
for all fields of \Cref{lem:frozen}. This also holds for $R_N$.
The constant may depend on the fixed exponents and is independent of
the partition and $N$.
\end{proposition}

\begin{proof}
By homogeneity we may assume that the last factor in \eqref{pair:double}
is at most one.

Let $F=1-e_0/(d-\lambda_0)$, so $2A=P+F$. For $N\ge2$ split
$D_i=D_{i,R}+D_{i,R}^\circ+\Delta_i$ at $R>\delta$.
The balance $N^{-1}R^{-e_0}=R^{2\lambda_*-\lambda_0}$ for $2\nu\ge d$
and the condition $\delta^{\lambda_*}\le N^{-A}$ lead us to take
\[
 R=N^{-\rho},\quad \rho=\frac1{d-\lambda_0},
 \qquad \delta=N^{-\kappa},\quad
 \kappa=\frac A{\min\{\lambda_*,d/2\}} .
\]
With $j_0=(d-1)/\lambda_0$ and $q_0=\max\{2,d/\lambda_*\}$ we have
\begin{align*}
 &m_*/j_0=P,\qquad \rho d<m_*,\qquad
 \rho d/q_0\le F\le m_*/q_0\le P,\qquad
 \rho(2\lambda_*-\lambda_0)\ge F,\\
 &\kappa>\rho,\qquad \kappa\lambda_*\ge A,\qquad
 1-\kappa e_1\ge P,\qquad 1-\kappa e_{3/4}\ge A .
\end{align*}

If $2s\le d-1$, then $m_*=2$, $\rho=2/(d+1)$, $0\le e_0\le1$ and
$A=1-e_0/(d+1)\ge d/(d+1)$. Hence
\[
 \frac{\rho d}{q_0}=\frac{d-e_0}{d+1}\le F=1-\frac{2e_0}{d+1}
 \le1-\frac{e_0}d=\frac{m_*}{q_0},\qquad
 \rho(2\lambda_*-\lambda_0)=1-\frac{2(2\nu-d)}{d+1}\ge F .
\]
For $e_0=0$ we have $\kappa=2/d>\rho$. Otherwise
$\kappa=A/\lambda_*$ and $A-\rho\lambda_*=1/(d+1)>0$.
Here $e_1=0$. To prove $1-\kappa e_{3/4}\ge A$ it suffices to consider
$e_0>3/4$, in which case
\[
 2(d+1)\lambda_*(1-\kappa e_{3/4}-A)
 =\frac{d-2}{2}+(1-e_0)(d+5/2-e_0)\ge0 .
\]
If $2s>d-1$, then $\lambda_0=\lambda_*$, $\rho=1/(s+1)$,
$P=\lambda_*/s$, $F=\rho\lambda_*=\rho d/q_0<P$ and
$\kappa=(2s+1)/(2s(s+1))>\rho$. Direct substitution gives
\begin{align*}
 m_*-\rho d&=\frac{\lambda_*}{s(s+1)},&
 m_*/q_0-F&=\frac{\lambda_*^2}{ds(s+1)},\\
 1-\kappa e_1-P&=\frac{2s-d+1}{2s(s+1)},&
 1-\kappa e_{3/4}-A&=\frac{2s-1}{8s(s+1)} .
\end{align*}
Here $2s(s+1)(A-1/2)=d-1+2(d-2)s-3s^2>0$ by \eqref{eq:range}.

Since $j_0\le\ell_0\le q_0$, we have $F\le m_*/\ell_0\le P$.
Using $\lambda_*\ge(d-e_0)/2$ in the first case, we obtain
\[
 \frac{(P+2)\lambda_*}{d}-A\ge
 \begin{cases}
 \dfrac{d(d+1)-(d+3)e_0}{2d(d+1)},&2s\le d-1,\\[4pt]
 \dfrac{\lambda_*(d+2s^2-2)}{2ds(s+1)},&2s>d-1 .
 \end{cases}
\]
Both lower bounds are nonnegative. Thus $A\le B\le P$.

For $0<\varepsilon<\min\{1,m_*-\rho d\}$ put $\theta=1-\varepsilon/2$ and
\[
 j=\frac{d-1+\varepsilon}{\lambda_0},\quad
 \ell=\ell_0+3\varepsilon,\quad q=q_0+4\varepsilon,\qquad
 b_u=\frac{m_*-\varepsilon}{u}\ (u=j,\ell),\quad
 b_q=\min\{F,(m_*-\varepsilon)/q\}.
\]
Since $s<1/\sqrt3$ for $d=2$ and $s<d/2$ for $d\ge3$, we have
$\lambda_0>1/3$. Thus $2<j<\ell<q$ and
\[
 j\lambda_*-d+\theta\ge\varepsilon/2,\qquad
 \ell\lambda_*-d+\theta/2\ge(3\lambda_*-1/4)\varepsilon>0,\qquad
 q\lambda_*>d .
\]
As $\rho d/q<\rho d/q_0\le F$ and $\rho d<m_*-\varepsilon$,
we have $\rho d/q<b_q<b_j$. By continuity we may choose $\varepsilon$
so that $\max\{P-b_j,m_*/\ell_0-b_\ell,F-b_q\}<\zeta/4$. Fix $q_1$
independently of $N$ with
\[
 q_1>\max\left\{q,4d,\frac d{\lambda_0},\frac{4\kappa d}{\zeta},\frac{4Bd}{\lambda_*\zeta}\right\},
 \qquad b_{q_1}=\frac{m_*}{2q_1}.
\]
We apply \Cref{lem:bridge} with $\mathcal P=\{j,\ell,q,q_1\}$, for which
$\min_{u\in\mathcal P}(m_*-u b_u)\ge\min\{\varepsilon,m_*/2\}>0$.
The denominators $u\lambda_*-d+a\theta$ and $d-2a/(u-1)$ in the proof of
\eqref{pair:weighted-radial} are positive and independent of $N$ for
$(u,a)=(j,1),(\ell,1/2)$. We use
\[
 N^{-b_q}R^{-d/q}=N^{\rho d/q-b_q}\le1,\qquad
 \delta^{-d/q_1}=N^{\kappa d/q_1}\le N^{\zeta/4},\qquad
 \log^2(eN)\le C_\zeta N^{\zeta/4}.
\]
For $d=3$ and $s=1$, $\kappa d=9/4>m_*=2$ gives
$N^{-b_q}\delta^{-d/q}\ge N^{1/(4q)}$, so we use $q_1$ at scale $\delta$.

For $N<4$ or $2R>1$, \eqref{br:dual} at $q$, \eqref{br:envelope}
and $\nu q'<d$ give
\[
 \widetilde{\E}|R_N(t,b)|\le
 N^{-3/2}\sum_{i\ne k}\widetilde{\E}|K(\widetilde X_{ik})|+C\sqrt N
 \le C\sqrt N .
\]
The sum is empty for $N=1$. Together with \eqref{br:drift-error},
this proves the estimate for these finitely many $N$.

Let $N\ge4$ and $2R\le1$. By \eqref{pair:truncation} with $u=q_1$,
\eqref{pair:far}, \eqref{br:clip} and $F\le P$ we have
\begin{align*}
 \widetilde{\E}\int_0^T|R_N(t,b)-R_{N,\delta}(t,b)|\dd t
 &\le C\sqrt N\,\delta^{\lambda_*-d/q_1}\le C N^{1/2-A+\zeta/4},
\end{align*}
and
\begin{align*}
\widetilde{\E}|D_{1,R}+\Delta_1|^2
&\le C\big(N^{-b_q}+N^{-F}\log(eN)+N^{-b_j}\big)
\le C N^{-F+\zeta/2}.
\end{align*}
In \eqref{pair:average} with $c=g_t$ and $u=j$, the terms with
distinct indices contribute at most $C N^{-b_j}$. For the repeated
index we use \eqref{br:small} and \eqref{pair:moments} to get
\[
 N^{-1}\widetilde{\E}|g_{12}|^2
 \le \frac C N\|g_t\|_{L^{2q_1'}(n^{\otimes2})}^2
 \le \frac C N\log^2(eN)\delta^{-e_1-d/q_1}
 \le C N^{-P+\zeta/2}.
\]
Thus $\widetilde{\E}|\Gamma_1|^2\le C N^{-P+\zeta/2}$. By Cauchy--Schwarz
and $P+F=2A$ we obtain
\[
 \sqrt N\,\widetilde{\E}\big[|D_{1,R}+\Delta_1|\,|\Gamma_1|\big]
 \le C N^{1/2-A+\zeta/2}.
\]

For the contribution of $D_{1,R}^\circ$ put
$k_{12}=|K_R^\circ(\widetilde X_{12})|$ and
$\Gamma_1^{(2)}=N^{-1}\sum_{k\ne1,2}g_{1k}$.
By \eqref{br:dual} at $q$ and \eqref{pair:radial} we have
\[
 \widetilde{\E}k_{12}\le C R^{\lambda_*}(1+N^{-b_q}R^{-d/q})
 \le C R^{\lambda_*}.
\]
To apply Cauchy--Schwarz with weight $k_{12}$, we first prove
\begin{equation}\label{pair:weighted-mean}
 \widetilde{\E}\int_0^T k_{12}|\Gamma_1^{(2)}|^2\dd t
 \le C N^{-P+\zeta/2}R^{\lambda_*-\lambda_0}.
\end{equation}
Expanding the square at fixed time and using exchangeability, we obtain
\[
 \widetilde{\E}[k_{12}|\Gamma_1^{(2)}|^2]
 =\frac{N-2}{N^2}\widetilde{\E}[k_{12}|g_{13}|^2]
 +\frac{(N-2)(N-3)}{N^2}\widetilde{\E}[k_{12}g_{13}\cdot g_{14}].
\]
For the first term, \eqref{br:small} and integration in $z_2$ give
\begin{align*}
 N^{-1}\widetilde{\E}[k_{12}|g_{13}|^2]
 &\le \frac C N
 \sup_{z_1}\|K_R^\circ(x_1-\cdot)\|_{L^{q_1'}(\rho_n)}
 \|g_t\|_{L^{2q_1'}(n^{\otimes2})}^2\\
 &\le C N^{-1}R^{\lambda_*-d/q_1}
 \log^2(e/\delta)\,\delta^{-e_1-d/q_1}
 \le C N^{-P+\zeta/2}R^{\lambda_*-\lambda_0}
\end{align*}
by \eqref{pair:radial}, \eqref{pair:moments}, $d/q_1<\lambda_0$ and
$1-\kappa(e_1+d/q_1)\ge P-\zeta/4$.

For the term with four distinct indices, integration in $z_3$ and $z_4$
under the product law gives
\[
 \int k_{12}g_{13}\cdot g_{14}\dd f_t^{\otimes4}
 =\int k_{12}\left|\int g_t(z_1,z)\dd f_t(z)\right|^2
\dd f_t^{\otimes2}=0
\]
by \eqref{pair:zero}. Using $W\ge1+S_{12}$ and integrating in the same
order, we deduce from \eqref{pair:conditional} that
\begin{align*}
 \int\frac{|k_{12}g_{13}\cdot g_{14}|^{j'}}{W^{1/(j-1)}}\dd n^{\otimes4}
 &\le\int\frac{k_{12}^{j'}\|g_t(z_1,\cdot)\|_{L^{j'}(n)}^{2j'}}{(1+S_{12})^{1/(j-1)}}\dd n^{\otimes2}\\
 &\le C R^{j'(\lambda_*-(d-\theta)/j)} .
\end{align*}
The last bound follows from \eqref{pair:weighted-radial} at $2R$ with
$(u,a)=(j,1)$. Subtracting $f_t^{\otimes4}$ before taking absolute
values and applying \eqref{br:four} on $[0,T]$, we obtain
\[
 \int_0^T\big|\widetilde{\E}[k_{12}g_{13}\cdot g_{14}]\big|\dd t
 \le C_T N^{-b_j}R^{\lambda_*-(d-\theta)/j}
 =C_T N^{-b_j}R^{\lambda_*-\lambda_0+\varepsilon/(2j)} .
\]
Since $b_j>P-\zeta/4$, this proves \eqref{pair:weighted-mean}.

Exchangeability and $\|K_R^\circ*\rho_f(t)\|_\infty\le C R^{\lambda_*}$ give
\[
 \widetilde{\E}\big[|D_{1,R}^\circ|\,|\Gamma_1|\big]
 \le C R^{\lambda_*}\widetilde{\E}|\Gamma_1|
 +\frac{N-1}{N}\widetilde{\E}[k_{12}|\Gamma_1^{(2)}+N^{-1}g_{12}|].
\]
By Cauchy--Schwarz with weight $k_{12}$ and \eqref{pair:weighted-mean},
we have
\begin{align*}
 \left(\widetilde{\E}\int_0^T k_{12}|\Gamma_1^{(2)}|\dd t\right)^2
 &\le \left(\widetilde{\E}\int_0^T k_{12}\dd t\right)
 \left(\widetilde{\E}\int_0^T k_{12}|\Gamma_1^{(2)}|^2\dd t\right)\\
 &\le C N^{-P+\zeta/2}R^{2\lambda_*-\lambda_0}
 \le C N^{-2A+\zeta/2}
\end{align*}
since $\rho(2\lambda_*-\lambda_0)\ge F$.
The convolution term is bounded in $L^1(0,T)$ by
$C N^{-P/2+\zeta/4}R^{\lambda_*}\le C N^{-A+\zeta/4}$.
For the repeated pair, $k_{12}\le|K(\widetilde X_{12})|$,
\eqref{br:small} and \Cref{lem:frozen} give
\begin{align*}
 \frac1N\widetilde{\E}\int_0^T k_{12}|g_{12}|\dd t
 &\le\frac C N\int_0^T
 \big\||K(x-y)|\,|g_t|\big\|_{L^{q_1'}(n^{\otimes2})}\dd t
 \le\frac C N\log(e/\delta)\,\delta^{-(2\nu-d/q_1'-3/4)_+}\\
 &\le C\log(eN)N^{-1+\kappa e_{3/4}+\kappa d/q_1}
 \le C_\zeta N^{-A+\zeta/2}.
\end{align*}
Here $1-\kappa e_{3/4}\ge A$, with equality for $d=2$, $s=1/2$,
and $N^{\kappa d/q_1}\log(eN)\le C_\zeta N^{\zeta/2}$.

By the bounds on $Y_0$ and $[M]_T$ following \eqref{pair:ito} we have
\[
 \widetilde{\E}|Y_0|^2+\widetilde{\E}[M]_T
 \le C N^{-1}\log^2(eN)\delta^{-e_1}
 +8\sigma\int_0^T\widetilde{\E}|\Gamma_1|^2\dd t
 \le C N^{-P+\zeta/2}.
\]
By \eqref{pair:terminal}, exchangeability and the diagonal bound
in \eqref{pair:center} we obtain
\begin{align*}
 \widetilde{\E}\left|\int_0^T R_{N,\delta}(t,b)\dd t\right|
 &\le C N^{-P/2+\zeta/4}
 +2\sqrt N\int_0^T\widetilde{\E}|D_1\cdot\Gamma_1|\dd t
 +C N^{-1/2}\\
 &\le C N^{1/2-A+\zeta/2}.
\end{align*}
Here $P/2-(A-1/2)=(1-F)/2\ge0$. The bound is uniform under multiplication
of $b$ by deterministic dyadic signs. With $J=\lceil\log_2(N^2\delta^{-\nu})\rceil$,
\eqref{pair:dyadic}, \eqref{pair:truncation} and \eqref{br:drift-error} for $a=1$ give
\begin{align*}
 &~\widetilde{\E}\sup_{t\le T}\left|\int_0^t R_N(u,b)\dd u\right|
 +\widetilde{\E}\int_0^T|\mathcal D_N(u,b)-R_N(u,b)|\dd u\\
 &\le C\left(\log(eN)N^{1/2-A+\zeta/2}+N^{-3/2}
 +N^{1/2-A+\zeta/4}+N^{1/2-b_j}\right)
 \le C_{T,\zeta}N^{1/2-A+\zeta}
\end{align*}
since $b_j>P-\zeta/4$ and $P\ge A$. This proves \eqref{pair:double} by the triangle inequality.
\end{proof}

\subsection{Second moment of the path supremum}

We apply \eqref{fl:both} to a fixed test function. For four distinct
indices, we assign half the weight in \eqref{br:four} to each of
the two disjoint pairs.

\begin{lemma}\label{lem:path-moment}
For the system chosen in \Cref{prop:double}, with the same
$\zeta>0$, we have for all $g\in\mathcal S(\R^{2d})$
\begin{equation}\label{pair:path-moment}
 \widetilde{\E}\sup_{0\le t\le T}
 |\langle\widetilde\eta_N(t),g\rangle|^2
 \le C_{T,\zeta}N^{1-B+\zeta}\|g\|_{3,1}^2.
\end{equation}
\end{lemma}

\begin{proof}
By homogeneity assume $\|g\|_{3,1}+\|\nabla_vg\|_\infty\le1$.
For $N<4$ use $|\langle\widetilde\eta_N(t),g\rangle|\le2\sqrt N$.
For $N\ge4$ take $b=\nabla_vg$ and $h=N^{-B/\lambda_*}$.
Since $h^{\lambda_*}=N^{-B}$ and $h^{-d/q_1}\le N^{\zeta/4}$
by \eqref{pair:simul}, \eqref{pair:truncation} with $u=q_1$ gives
\begin{equation}\label{pair:h-tail}
 \widetilde{\E}\int_0^T |R_N(t,b)-R_{N,h}(t,b)|\dd t
 \le C\sqrt N\,h^{\lambda_*-d/q_1}
 \le C N^{1/2-B+\zeta/4}.
\end{equation}

Let $H_{ik}$ denote the centered kernel in \eqref{pair:center} at radius
$h$, evaluated at $(\widetilde Z_i(t),\widetilde Z_k(t))$.
By \eqref{pair:radial} we have $|H_{ik}|\le C U_{ik}$ with
$U_{ik}=1+|K_h(\widetilde X_{ik})|$. Grouping ordered pairs according
to the number of common indices and using $H_{ik}=H_{ki}$ and
exchangeability, we find
\begin{align*}
 \widetilde{\E}\left|N^{-3/2}\sum_{i\ne k}H_{ik}\right|^2
 &=\frac{N-1}{N^2}\Big(2\widetilde{\E}H_{12}^2+
 4(N-2)\widetilde{\E}[H_{12}H_{13}]\\
 &\qquad\qquad+(N-2)(N-3)\widetilde{\E}[H_{12}H_{34}]\Big).
\end{align*}
Since $|N^{-3/2}\sum_iH_{ii}|\le C N^{-1/2}$, \eqref{pair:center} gives
\begin{equation}\label{pair:square-split}
 \begin{aligned}
 \widetilde{\E}\int_0^T |R_{N,h}(t,b)|^2\dd t
 &\le \frac C N+\frac C N\int_0^T\widetilde{\E} U_{12}^2\dd t + C\int_0^T\widetilde{\E}(U_{12}U_{13})\dd t\\
 &\quad + CN\int_0^T|\widetilde{\E}(H_{12}H_{34})|\dd t .
 \end{aligned}
\end{equation}
For two or three distinct indices we apply \eqref{br:small} and
\eqref{pair:radial}. Since $(2\nu-d/q_1')_+\le e_0+d/q_1$ and
$\nu q_1'<d$, we obtain
\begin{align*}
 N^{-1}\widetilde{\E} U_{12}^2
 &\le C N^{-1}\|U_{12}\|_{L^{2q_1'}(n^{\otimes2})}^2
 \le C N^{-1}\log(eN)h^{-e_0-d/q_1},\\
 \widetilde{\E}(U_{12}U_{13})
 &\le C\|U_{12}U_{13}\|_{L^{q_1'}(n^{\otimes3})}
 = C\left[\int\left(\int U_{12}^{q_1'}\dd n(z_2)\right)^2\dd n(z_1)\right]^{1/q_1'}\le C .
\end{align*}

For disjoint pairs, $\int H_{12}H_{34}\dd f_t^{\otimes4}
=(\int H_{12}\dd f_t^{\otimes2})^2=0$. Since
$W^2\ge(1+S_{12})(1+S_{34})$, Fubini's theorem gives
\begin{align*}
 \int\frac{|H_{12}H_{34}|^{\ell'}}{W^{1/(\ell-1)}}\dd n^{\otimes4}
 &\le C\int\prod_{(i,k)\in\{(1,2),(3,4)\}}
 \frac{U_{ik}^{\ell'}}{(1+S_{ik})^{1/[2(\ell-1)]}}\dd n^{\otimes4}\\
 &= C\left(\int\frac{U_{12}^{\ell'}}{(1+S_{12})^{1/[2(\ell-1)]}}
 \dd n^{\otimes2}\right)^2\le C .
\end{align*}
Indeed, $U_{12}$ is bounded for $|x_1-x_2|\ge1$. On $|x_1-x_2|<1$
we use \eqref{pair:weighted-radial} with $(u,a)=(\ell,1/2)$.
The radial exponent is
\[
 d-1-\nu\ell'+\frac{\theta}{2(\ell-1)}
 =-1+\frac{\ell\lambda_*-d+\theta/2}{\ell-1}>-1
\]
by \eqref{pair:simul}. The bound is therefore uniform in $h$.
Subtracting $f_t^{\otimes4}$ before taking absolute values, we obtain
from \eqref{br:four} on $[0,T]$
\[
 \int_0^T|\widetilde{\E}(H_{12}H_{34})|\dd t
 \le\int_0^T\!\!\int |H_{12}H_{34}|
 |\widetilde G_{N,4}-f_t^{\otimes4}|\dd\mathbf z_4\dd t
 \le C_T N^{-b_\ell}.
\]

By \eqref{eq:exponents}, $1+P-2B\ge1-m_*/\ell_0\ge0$
and $Bd/\lambda_*\le P+2$. Since $e_0=(d-2\lambda_*)_+$,
\eqref{pair:simul} yields
\begin{align*}
 -1+\frac{B}{\lambda_*}\left(e_0+\frac d{q_1}\right)
 &\le\max\{-1,-1+Bd/\lambda_*-2B\}+\zeta/4\le1+P-2B+\zeta/4,\\
 1-b_\ell&\le1-m_*/\ell_0+\zeta/4\le1+P-2B+\zeta/4 .
\end{align*}
Substituting these bounds in \eqref{pair:square-split} and using
$\log(eN)\le C_\zeta N^{\zeta/4}$, we conclude that
\begin{equation}\label{pair:h-square}
 \widetilde{\E}\int_0^T |R_{N,h}(t,b)|^2\dd t
 \le C\left(N^{-1}\log(eN)h^{-e_0-d/q_1}+1+N^{1-b_\ell}\right)
 \le C_\zeta N^{1+P-2B+\zeta/2}.
\end{equation}

Put $Y_t=\langle\widetilde\eta_N(t),g\rangle$ and denote by $M^g$
the martingale in \eqref{fl:both} for $\varphi=g$. It\^o's formula gives
\begin{align*}
 Y_t^2
 &=Y_0^2+2\int_0^tY_u\big(\langle\widetilde\eta_N(u),A_ug\rangle
   +\mathcal D_N(u,b)\big)\dd u
   +2\int_0^tY_u\dd M_u^g+[M^g]_t,\\
 &\qquad\qquad  \dd[M^g]_t=\frac{2\sigma}N\sum_i|b(\widetilde Z_i(t))|^2\dd t
 \le2\sigma\dd t .
\end{align*}
By \eqref{eq:common-riesz-conditioning-cost} we have
$\widetilde{\E}|Y_0|^2\le2\operatorname{Var}_{f_0}(g)$.
Moreover, \eqref{lin:operators} and \eqref{lin:b} yield
\[
 \|A_tg\|_\infty\le\|\langle v\rangle\nabla_xg\|_\infty
 +\sigma\|\Delta_vg\|_\infty
 +2\||K|*\rho_f(t)\|_\infty\|b\|_\infty\le C_T .
\]
Hence \eqref{br:fixed} and \eqref{br:drift-error} with $a=2$ imply
\[
 \widetilde{\E}\int_0^T\left(|Y_t|^2+
 |\langle\widetilde\eta_N(t),A_tg\rangle|^2+
 |\mathcal D_N(t,b)-R_N(t,b)|^2\right)\dd t
 \le C N^{1-b_j}.
\]
By $2|xy|\le x^2+y^2$ the terms with $A_tg$ and $\mathcal D_N-R_N$
contribute at most $C N^{1-b_j}$ in expectation. Applying Cauchy--Schwarz
in \eqref{pair:h-square} and $|Y_t|\le2\sqrt N$ in \eqref{pair:h-tail}, we
obtain
\begin{align*}
 \widetilde{\E}\int_0^T|Y_t R_{N,h}(t,b)|\dd t
 &\le C N^{(1-b_j)/2}N^{(1+P-2B+\zeta/2)/2}
 \le C N^{1-B+\zeta/2},
\end{align*}
and
\begin{align*}
\widetilde{\E}\int_0^T|Y_t(R_N-R_{N,h})(t,b)|\dd t
&\le 2\sqrt N\, C N^{1/2-B+\zeta/4}
\le C N^{1-B+\zeta/4}.
\end{align*}
Finally Doob's inequality and the It\^o isometry yield
\[
 \widetilde{\E}\sup_{t\le T}\left|\int_0^t Y_u\dd M_u^g\right|
 \le 2\left(\widetilde{\E}\int_0^T|Y_u|^2\dd[M^g]_u\right)^{1/2}
 \le C N^{(1-b_j)/2}.
\]
Taking the supremum in the identity for $Y_t^2$ and then the expectation,
we obtain
\[
 \widetilde{\E}\sup_{t\le T}|Y_t|^2
 \le C\big(1+N^{1-b_j}+N^{1-B+\zeta/2}+N^{(1-b_j)/2}\big).
\]
Since $b_j>P-\zeta/4$ and $B\le P\le1$, we have
$0\le(1-b_j)/2\le1-b_j<1-B+\zeta/4$.
The result follows by homogeneity since
$\|g\|_{3,1}+\|\nabla_v g\|_\infty\le C_d\|g\|_{3,1}$.
\end{proof}

\section{Gaussian approximation on path space}\label{gau:section}

For stochastic integrals conditional on the initial data, we interpolate
on a common grid of terminal times. For sums of independent paths, we
interpolate each coordinate on its own grid.

Cattaneo, Masini and Underwood \cite{CMU} obtained strong Gaussian
approximations for martingales and empirical processes, including Gaussian
mixtures. Cont \cite{Cont} computed the adapted Wasserstein distance from
a continuous martingale to a Gaussian martingale for a quadratic variation
cost. We couple the martingales on the grid and bound the supremum of
their difference.

Let $(\mu_t)_{0\le t\le T}$ be a measurable family of probability measures
on a standard Borel space $S$, with $T>0$. For each $N\ge1$ let
$Z_1,\ldots,Z_N$ be adapted $S$-valued processes with joint initial law
$P_N^0$. Let $B_1,\ldots,B_N$ be independent standard Brownian motions in
$\R^d$ with respect to the same filtration. Suppose that for some
$0<b_*\le1$ and $C<\infty$ we have
\begin{equation}\label{gau:abstract-empirical}
 \E\left|\frac1N\sum_{i=1}^N g(Z_i(\tau))-\int g\dd\mu_\tau\right|^2
 \le C N^{-b_*}\|g\|_\infty^2
\end{equation}
for almost every $\tau\in[0,T]$, simultaneously for all $N$ and
all bounded Borel $g\colon S\to\R$. Here $\|\cdot\|_\infty$ denotes
the supremum over $S$.

Let $\mathcal I$ be countable and suppose $w_\alpha,b_\alpha>0$ satisfy
\begin{equation}\label{gau:weights}
 \sum_{\alpha\in\mathcal I} w_\alpha b_\alpha <\infty .
\end{equation}
Write $\|x\|_{\ell^2(w^2)}^2=\sum_\alpha w_\alpha^2|x_\alpha|^2$ and
equip $\mathcal Y=C([0,T];\ell^2(w^2))$ with the uniform norm.

For $\alpha\in\mathcal I$ let $\Phi_{t,\alpha}(\tau,z)$ be a jointly
Borel $\R^d$-valued function vanishing for $\tau>t$. Assume
$\tau\mapsto\Phi_{t,\alpha}(\tau,Z_i(\tau))$ is predictable for each
$t,\alpha,i$. For $0\le u\le t\le T$ and $\tau\in[0,T]$ suppose
\begin{equation}\label{gau:terminal}
 \begin{aligned}
 \|\Phi_{t,\alpha}(\tau)\|_\infty&\le C b_\alpha,\\
 \|\Phi_{t,\alpha}(\tau)-\Phi_{u,\alpha}(\tau)\|_\infty
 &\le C b_\alpha\big(t-u+\ind_{(u,t]}(\tau)\big).
 \end{aligned}
\end{equation}
Let $W$ be an isonormal Gaussian process over
$L^2(\mu_\tau\dd\tau;\R^d)$. Define
\[
 (\mathcal M_N(t))_\alpha=\frac1{\sqrt N}\sum_i\int_0^t
 \Phi_{t,\alpha}(\tau,Z_i(\tau))\cdot\dd B_i(\tau),\qquad
 (\mathcal M(t))_\alpha=W(\Phi_{t,\alpha}).
\]
The uniform norm on $\mathcal Y$ induces $W_p$. Constants may depend on
$T,b_*$, the sum in \eqref{gau:weights} and the preceding bounds, which are
uniform in $N,\alpha$.

\begin{proposition}\label{prop:gaussian-comparison}
Assume \eqref{gau:abstract-empirical}, \eqref{gau:weights} and the
hypotheses on $\Phi$ above. Then $\mathcal M_N$ and $\mathcal M$
have continuous versions in $\mathcal Y$ with uniformly bounded
fourth moments. For every random element $Y$ measurable at time
zero and taking values in a standard Borel space, we have
\begin{equation}\label{gau:conditional}
 \big\|W_4\big(\Law(\mathcal M_N\mid Y),\Law(\mathcal M)\big)\big\|_{L^4}
 \le C_T N^{-b_*/4}.
\end{equation}
The constant is uniform in $Y$ and in the initial law $P_N^0$
subject to the stated bounds.
\end{proposition}

\begin{proposition}\label{thm:iid-path}
Let $\mu_0$ be any probability measure on $S$ and let $\xi_i$ be
independent with this law. Suppose the real Borel functions $H_{t,\alpha}$ are
centered under $\mu_0$ and satisfy
\[
 \|H_{0,\alpha}\|_\infty+
 \sup_{0\le u<t\le T}\frac{\|H_{t,\alpha}-H_{u,\alpha}\|_\infty}{t-u}
 \le C b_\alpha .
\]
For an isonormal process $W_0$ over $L^2(\mu_0)$ define
\[
 (\mathcal J_N(t))_\alpha=N^{-1/2}\sum_iH_{t,\alpha}(\xi_i),
 \qquad (\mathcal J(t))_\alpha=W_0(H_{t,\alpha}).
\]
If $2/3<\rho\le1$ and $\sum_\alpha(w_\alpha b_\alpha)^\rho<\infty$,
both processes have continuous versions in $\mathcal Y$ with moments
of every finite order bounded uniformly in $N$. For $1\le p<\infty$
we have
\begin{equation}\label{gau:iid}
 W_p\big(\Law(\mathcal J_N),\Law(\mathcal J)\big)
 \le C_{T,p,\rho}
 \left(\sum_\alpha(w_\alpha b_\alpha)^\rho\right)^{1/\rho}
 N^{-(2-\rho)/4}.
\end{equation}
The constant depends only on $T,p,\rho$ and the constant $C$ in
the bound on $H$.
In particular $\rho=1$ gives the rate $N^{-1/4}$ for each finite $p\ge1$.
\end{proposition}

Let $I_J$ denote linear interpolation at $t_{J,i}=iT2^{-J}$,
$0\le i\le 2^J$. With
$\psi_{\ell,i}(t)=(1-2^{\ell+1}|t-t_{\ell+1,2i+1}|/T)_+$
for $0\le i<2^\ell$, we have
\[
 I_{\ell+1}u-I_\ell u=\sum_i\psi_{\ell,i}\Delta_{\ell,i}u,\qquad
 \Delta_{\ell,i}u=u(t_{\ell+1,2i+1})-\tfrac12\big(u(t_{\ell,i})+u(t_{\ell,i+1})\big).
\]

Suppose the coordinates of a process $Z$ satisfy
\[
 \|Z_\alpha(0)\|_{L^h}+
 \sup_{u<t}\frac{\|Z_\alpha(t)-Z_\alpha(u)\|_{L^h}}{(t-u)^\beta}
 \le C b_\alpha,\qquad h\ge2,\quad \beta>1/h.
\]
The supports at level $\ell$ have disjoint interiors. Hence
\[
 \|(I_{\ell+1}-I_\ell)Z_\alpha\|_{L^h(C([0,T]))}
 =\|\max_i|\Delta_{\ell,i} Z_\alpha|\|_{L^h}
 \le\left(\sum_i\|\Delta_{\ell,i}Z_\alpha\|_{L^h}^h\right)^{1/h}
\le C_{T,h,\beta} b_\alpha 2^{-\ell(\beta-1/h)}.
\]
Hence $I_J Z_\alpha$ converges uniformly almost surely and in $L^h$.
Since $\|I_J Z_\alpha(t)-Z_\alpha(t)\|_{L^h}\le C b_\alpha(T2^{-J})^\beta$,
the limit is a continuous version of $Z_\alpha$. Summation gives
\begin{equation}\label{gau:dyadic}
 \|Z_\alpha\|_{L^h(C([0,T]))}
 +2^{J(\beta-1/h)}\|Z_\alpha-I_J Z_\alpha\|_{L^h(C([0,T]))}
 \le C_{T,h,\beta} b_\alpha .
\end{equation}
By \eqref{gau:weights},
$\|\sum_\alpha w_\alpha\sup_t|Z_\alpha(t)|\|_{L^h}
 \le C_{T,h,\beta}\sum_\alpha w_\alpha b_\alpha<\infty$.
Thus finite projections converge in $\mathcal Y$ almost surely and in
$L^h(\mathcal Y)$. For jointly Gaussian coordinates, the limit of the
finite-dimensional interpolants is Gaussian.

\begin{proof}[Proof of \Cref{prop:gaussian-comparison}]
Let $(\mathcal F_s)$ be the given filtration. For fixed $\alpha$ and
$0\le u<t\le T$ consider the scalar martingale
\[
 L_s=\frac1{\sqrt N}\sum_{i=1}^N\int_0^s
 (\Phi_{t,\alpha}-\Phi_{u,\alpha})(\tau,Z_i(\tau))\cdot\dd B_i(\tau),
 \qquad 0\le s\le T .
\]
We have $L_T=(\mathcal M_N(t)-\mathcal M_N(u))_\alpha$. By orthogonality
of the Brownian motions, the Gaussian isometry and \eqref{gau:terminal},
both $[L]_T$ and $\E|(\mathcal M(t)-\mathcal M(u))_\alpha|^2$ are bounded by
\[
 \int_0^T\|\Phi_{t,\alpha}(\tau)-\Phi_{u,\alpha}(\tau)\|_\infty^2\dd\tau
 \le C b_\alpha^2\big(T(t-u)^2+t-u\big)\le C_T b_\alpha^2(t-u).
\]
For $Z=\mathcal M_N$ or $\mathcal M$, the Burkholder--Davis--Gundy inequality
for $L$ and the Gaussian fourth moment formula give
\[
 Z(0)=0,\qquad
 \sup_{u<t}\frac{\|Z_\alpha(t)-Z_\alpha(u)\|_{L^4}}{\sqrt{t-u}}
 \le C_T b_\alpha .
\]
Applying \eqref{gau:dyadic} with $(h,\beta)=(4,1/2)$ and summing with
weights $w_\alpha$ gives continuous versions satisfying
\begin{equation}\label{gau:interpolation}
 \|Z\|_{L^4(\mathcal Y)}
 +2^{J/4}\|Z-I_J Z\|_{L^4(\mathcal Y)}\le C_T.
\end{equation}

We may assume $\mathcal I\ne\varnothing$. For a finite nonempty
$\Lambda\subset\mathcal I$, let $\Pi_\Lambda$ be the coordinate projection
and put $t_i=t_{J,i}$, $J\ge1$. Index the pairs
$(\Delta_{\ell,i},\psi_{\ell,i})$, $\ell<J$, by $j$, including the
evaluations at $0,T$ with functions $1-t/T,t/T$. Set
\[
 r_J(\tau)=T2^{-J}\lceil 2^J\tau/T\rceil,\qquad
 \widehat\Phi_{t_i,\alpha}(\tau,z)
 =\Phi_{t_i\vee r_J(\tau),\alpha}(\tau,z).
\]
The extended integrands are predictable along $Z_k$ since $r_J$ is a
deterministic step function. As $\tau\le(t_i\wedge t_k)\vee r_J(\tau)$,
\eqref{gau:terminal} yields
\[
 \|\widehat\Phi_{t_i,\alpha}(\tau)-\widehat\Phi_{t_k,\alpha}(\tau)\|_\infty
 \le C b_\alpha|(t_i\vee r_J(\tau))-(t_k\vee r_J(\tau))|
 \le C b_\alpha|t_i-t_k|.
\]
Set $q_j=2^{\ell/8}$ for $\psi_j$ of level $\ell$ and $q_j=1$ for the
endpoint functions. For $a=(j,\alpha)$ with $\alpha\in\Lambda$ define
\[
 \Psi_a=w_\alpha q_j\Delta_j\widehat\Phi_{\cdot,\alpha},\qquad
 (\mathcal R_t x)_\alpha=w_\alpha^{-1}\sum_j q_j^{-1}\psi_j(t)x_{j,\alpha}.
\]
Set $(\mathcal R_t x)_\alpha=0$ for $\alpha\notin\Lambda$. Since
$\sum_j q_j^{-2}\psi_j(t)^2\le (1-t/T)^2+(t/T)^2+\sum_{\ell<J}2^{-\ell/4}$,
the Lipschitz bound and Cauchy--Schwarz give
\begin{equation}\label{gau:coordinate-sizes}
 \|\Psi_{j,\alpha}(\tau)\|_\infty\le C_T w_\alpha b_\alpha 2^{-7\ell/8},
 \qquad
 \|\mathcal R_t x\|_{\ell^2(w^2)}^2
 \le\left(1+\sum_{\ell\ge0}2^{-\ell/4}\right)|x|^2 ,
\end{equation}
where we take $\ell=0$ for the endpoints in the first estimate. Write
$B=(B_1,\ldots,B_N)$ and set
\[
 A_{a,i}(\tau)=N^{-1/2}\Psi_a(\tau,Z_i(\tau))^\top,\qquad
 M(t)=\int_0^t A(\tau)\dd B(\tau),
\]
where $A_{a,i}$ is a row vector of length $d$. Since $r_J(\tau)\le t_i$
for $\tau\le t_i$ and $\Phi_{t_i,\alpha}$ vanishes for $\tau>t_i$,
interpolation at $t_i$ gives
\[
 \ind_{[0,t_i]}(\tau)\,w_\alpha^{-1}
 \sum_j q_j^{-1}\psi_j(t_i)\Psi_{j,\alpha}(\tau,z)
 =\ind_{[0,t_i]}(\tau)\widehat\Phi_{t_i,\alpha}(\tau,z)
 =\Phi_{t_i,\alpha}(\tau,z)
\]
for $\alpha\in\Lambda$ and $\tau\in[0,T]$. Stochastic integration yields
\begin{equation}\label{gau:reconstruction}
 \mathcal R_{t_i}M(t_i)=\Pi_\Lambda\mathcal M_N(t_i).
\end{equation}

Write $\|\cdot\|_{\rm tr}$ and $\|\cdot\|_{\rm HS}$ for the trace and
Hilbert--Schmidt norms. Set
\[
 \Gamma_N=AA^\top,\qquad
 \Gamma_{ab}(\tau)=\int \Psi_a(\tau,z)\cdot\Psi_b(\tau,z)\dd\mu_\tau(z),
 \qquad D=\Gamma_N-\Gamma .
\]
The matrices $\Gamma_N$ and $\Gamma$ are positive semidefinite,
$\Gamma_N$ is predictable and $\Gamma$ admits a deterministic Borel
representative. By \eqref{gau:coordinate-sizes} we have
\[
 \dd[M]_\tau=\Gamma_N(\tau)\dd\tau,\qquad
 \operatorname{tr}(\Gamma_N+\Gamma)
 \le C_T\sum_\alpha(w_\alpha b_\alpha)^2\sum_{\ell\ge0}2^{-3\ell/4}<\infty.
\]
Assign the endpoints to level zero. Each block $D_{\alpha\ell,\beta m}$
has at most $3\cdot 2^\ell$ rows and $3\cdot 2^m$ columns. For each pair of indices $a,b$ we have
\[
 D_{ab}(\tau)=\frac1N\sum_{i=1}^N(\Psi_a\cdot\Psi_b)(\tau,Z_i(\tau))-\int(\Psi_a\cdot\Psi_b)(\tau,z)\dd\mu_\tau(z).
\]
Applying \eqref{gau:abstract-empirical} to the deterministic function
$(\Psi_a\cdot\Psi_b)(\tau,\cdot)$ and using \eqref{gau:coordinate-sizes}
gives for almost every $\tau$
\begin{align*}
 \E|D_{ab}(\tau)|^2
 &\le C N^{-b_*}\|\Psi_a(\tau,\cdot)\cdot\Psi_b(\tau,\cdot)\|_\infty^2,\\
 \E\|D_{\alpha\ell,\beta m}\|_{\rm HS}^2
 &\le C_T N^{-b_*}(w_\alpha b_\alpha w_\beta b_\beta)^2
 2^{\ell+m}2^{-7(\ell+m)/4}.
\end{align*}
Since $\operatorname{rank}(D_{\alpha\ell,\beta m})\le3\cdot 2^{\min(\ell,m)}$, Cauchy--Schwarz on the singular values gives
\begin{align*}
 \|D_{\alpha\ell,\beta m}\|_{\rm tr}^2
 &\le \operatorname{rank}(D_{\alpha\ell,\beta m})
 \|D_{\alpha\ell,\beta m}\|_{\rm HS}^2
 \le 3\cdot 2^{(\ell+m)/2}\|D_{\alpha\ell,\beta m}\|_{\rm HS}^2,\\
 &\big(\E\|D_{\alpha\ell,\beta m}\|_{\rm tr}^2\big)^{1/2}
 \le C_T N^{-b_*/2}w_\alpha b_\alpha w_\beta b_\beta 2^{-(\ell+m)/8}.
\end{align*}
Extending the blocks by zero and applying Minkowski's inequality yields
\begin{align*}
 \big(\E\|D(\tau)\|_{\rm tr}^2\big)^{1/2}
 &\le \sum_{\alpha,\beta\in\Lambda}\sum_{\ell,m<J}
\big(\E\|D_{\alpha\ell,\beta m}(\tau)\|_{\rm tr}^2\big)^{1/2}\\
 &\le C_T N^{-b_*/2}
 \left(\sum_\alpha w_\alpha b_\alpha \sum_{\ell\ge0}2^{-\ell/8}\right)^2 .
\end{align*}
Integrating in time, we obtain uniformly in $J$ and $\Lambda$
\begin{equation}\label{gau:bracket}
 \int_0^T\E\|\Gamma_N(\tau)-\Gamma(\tau)\|_{\rm tr}^2\dd\tau
 \le C_T N^{-b_*}.
\end{equation}

With $\dagger$ denoting the Moore--Penrose inverse, the singular value
decomposition of $A$ gives
\begin{align*}
 &O=(\Gamma_N^\dagger)^{1/2}A
   =\lim_{\varepsilon\downarrow0}(\Gamma_N+\varepsilon I)^{-1/2}A,\quad
  P=OO^\top=\Gamma_N\Gamma_N^\dagger=P^\top=P^2,\\
 &\Gamma_N^{1/2}O=A,\qquad 
 \Gamma_N^{1/2}(I-P)=0.
\end{align*}
The limit representation shows that $O$ is predictable, and
$\|O\|_{\rm op}\le1$ for every rank of $A$.
On a product extension take a standard Brownian motion $B'$ in
$\R^{(2^J+1)|\Lambda|}$ independent of $\mathcal F_T$.
In the filtration $\mathcal F_s\vee\sigma(B'_v:0\le v\le s)$ the pair
$(B,B')$ is Brownian. Define the continuous martingales
\[
 \widehat B(t)=\int_0^t O\dd B+\int_0^t(I-P)\dd B',
 \qquad G(t)=\int_0^t\Gamma(\tau)^{1/2}\dd\widehat B(\tau).
\]
Since $[B,B']=0$, we have
\[
 \dd[\widehat B]_\tau=\big(OO^\top+(I-P)^2\big)\dd\tau=I\dd\tau,\qquad
 \Gamma_N^{1/2}\dd\widehat B=A\dd B=\dd M .
\]
By L\'evy's characterization, $\widehat B$ is Brownian in this filtration
and hence independent of $\mathcal F_0$. Since $\Gamma$ is deterministic,
for any finite family of times $s_k\in[0,T]$ and vectors $x_k$ we have
\[
 \E\left[\exp\left(\mathrm i\sum_k x_k^\top G(s_k)\right)
       \,\middle|\,\mathcal F_0\right]
 =\exp\left(-\frac12\int_0^T
 \left|\Gamma(\tau)^{1/2}\sum_{k:\,\tau\le s_k}x_k\right|^2\dd\tau\right).
\]
Thus $G$ is a centered Gaussian process independent of $\mathcal F_0$.
Let $V$ be the linear interpolant of $\mathcal R_{t_i}G(t_i)$.
For $\alpha,\beta\in\Lambda$, It\^o's isometry and the reconstruction
of the integrands give
\begin{align*}
 \E[V_\alpha(t_i)V_\beta(t_k)]
 &=\int_0^{t_i\wedge t_k}
 (\mathcal R_{t_i}\Gamma(\tau)\mathcal R_{t_k}^\top)_{\alpha\beta}\dd\tau\\
 &=\int_0^{t_i\wedge t_k}\!\!\int
 \Phi_{t_i,\alpha}(\tau,z)\cdot\Phi_{t_k,\beta}(\tau,z)
 \dd\mu_\tau(z)\dd\tau\\
 &=\E[(\mathcal M(t_i))_\alpha(\mathcal M(t_k))_\beta].
\end{align*}
Hence $\Law(V\mid\mathcal F_0)=\Law(\Pi_\Lambda I_J\mathcal M)$.

Set $H=\Gamma_N^{1/2}-\Gamma^{1/2}$. Pointwise in $(\tau,\omega)$, choose
an orthonormal basis $(e_i)$ with $He_i=\lambda_i e_i$. Since
$D=\Gamma_N^{1/2}H+H\Gamma^{1/2}$, positivity gives
\[
 \lambda_i^2
 \le |\lambda_i|\langle e_i,(\Gamma_N^{1/2}+\Gamma^{1/2})e_i\rangle
 =|\langle e_i,De_i\rangle|
 \le \langle e_i,|D|e_i\rangle .
\]
Summing over $i$ yields
$\|H\|_{\rm HS}^2\le\|D\|_{\rm tr}\le\operatorname{tr}(\Gamma_N+\Gamma)$.

Write $X=M-G=\int_0^\cdot H\dd\widehat B$ and
$\sigma_R=\inf\{s:|X_s|\ge R\}\wedge T$. Doob's inequality for $|X|$
and It\^o's formula give
\begin{align*}
 (3/4)^4\E\sup_{s\le\sigma_R}|X_s|^4
 &\le \E|X_{\sigma_R}|^4
 =\E\int_0^{\sigma_R}\big(2|X_s|^2\|H_s\|_{\rm HS}^2+4|H_s^\top X_s|^2\big)\dd s\\
 &\le6\left(\E\sup_{s\le\sigma_R}|X_s|^4\right)^{1/2}
 \left(\E\left(\int_0^T\|H_s\|_{\rm HS}^2\dd s\right)^2\right)^{1/2}.
\end{align*}
Letting $R\uparrow\infty$, we obtain by monotone convergence and \eqref{gau:bracket}
\begin{equation}\label{gau:coupling}
 \begin{aligned}
 \E\sup_{t\le T}|M(t)-G(t)|^4
 &\le 36(4/3)^8\E\left(\int_0^T\|\Gamma_N^{1/2}-\Gamma^{1/2}\|_{\rm HS}^2\dd\tau\right)^2\\
 &\le CT\int_0^T\E\|\Gamma_N-\Gamma\|_{\rm tr}^2\dd\tau
 \le C_T N^{-b_*}.
 \end{aligned}
\end{equation}

Since $\mathcal Y$ is Polish, take a regular conditional law
$\kappa(v,\cdot)=\Law(\mathcal M\mid\Pi_\Lambda I_J\mathcal M=v)$.
Extend the probability space by the kernel $\kappa(V,\dd z)$ and let
$\mathcal M^*$ be the new coordinate. Then
\[
 \Law((V,\mathcal M^*)\mid\mathcal F_0)(\dd v,\dd z)
 =\Law(\Pi_\Lambda I_J\mathcal M)(\dd v)\,\kappa(v,\dd z)
 =\Law((\Pi_\Lambda I_J\mathcal M,\mathcal M))(\dd v,\dd z).
\]
In particular $\mathcal M^*$ is independent of $\mathcal F_0$ and
$\Pi_\Lambda I_J\mathcal M^*=V$ almost surely. By linear interpolation,
\eqref{gau:reconstruction} and \eqref{gau:coordinate-sizes} we have
\[
 \|\Pi_\Lambda I_J(\mathcal M_N-\mathcal M^*)\|_{\mathcal Y}
 =\max_i\|\mathcal R_{t_i}(M(t_i)-G(t_i))\|_{\ell^2(w^2)}
 \le C\sup_{t\le T}|M(t)-G(t)|.
\]
For $Z=\mathcal M_N$ or $\mathcal M^*$, \eqref{gau:dyadic} and
\eqref{gau:interpolation} imply
\begin{align*}
 \|Z-\Pi_\Lambda I_J Z\|_{L^4(\mathcal Y)}
 &\le \|Z-I_J Z\|_{L^4(\mathcal Y)}+\sum_{\alpha\notin\Lambda}w_\alpha\|Z_\alpha\|_{L^4(C([0,T]))}\\
 &\le C_T\left(2^{-J/4}+\sum_{\alpha\notin\Lambda}w_\alpha b_\alpha\right).
\end{align*}
Since $Y$ is $\mathcal F_0$-measurable, the coupling
$(\mathcal M_N,\mathcal M^*)$ yields almost surely
\[
 W_4^4\big(\Law(\mathcal M_N\mid Y),\Law(\mathcal M)\big)
 \le \E\big[\|\mathcal M_N-\mathcal M^*\|_{\mathcal Y}^4\mid Y\big].
\]
The left-hand side is measurable by lower semicontinuity of $W_4$.
Taking expectations and applying \eqref{gau:coupling} and Minkowski's inequality, we obtain
\begin{align*}
 \left\|W_4\big(\Law(\mathcal M_N\mid Y),\Law(\mathcal M)\big)\right\|_{L^4}
 &\le \|\mathcal M_N-\mathcal M^*\|_{L^4(\mathcal Y)}\\
 &\le C_T\left(N^{-b_*/4}+2^{-J/4}+\sum_{\alpha\notin\Lambda}w_\alpha b_\alpha\right).
\end{align*}
Since the constant is independent of $J,\Lambda,N$ and $Y$, we let $J\to\infty$
and $\Lambda\uparrow\mathcal I$ to obtain \eqref{gau:conditional}.
\end{proof}

\begin{proof}[Proof of \Cref{thm:iid-path}]
By monotonicity of $W_p$ it suffices to consider $p\ge2$. We may assume
$\mathcal I\ne\varnothing$ and normalize the weights so that
$\sum_\alpha(w_\alpha b_\alpha)^\rho=1$.

Set $u_\alpha=\sqrt N\,w_\alpha b_\alpha$ and define
\[
 (IZ)_\alpha=
 \begin{cases}
 I_{J_\alpha}Z_\alpha,& u_\alpha\ge1,\quad
 u_\alpha^\rho\le 2^{J_\alpha}<2u_\alpha^\rho,\\
 0,& u_\alpha<1.
 \end{cases}
\]
Since $\rho>2/3$, choose an even $h\ge\max\{4,p\}$ with
$\rho(3-2/h)\ge2$. For $F=H_{0,\alpha}$ or
$F=(H_{t,\alpha}-H_{u,\alpha})/(t-u)$, every product in which an index
occurs only once has zero expectation. The remaining tuples number at most
$\sum_{r=1}^{h/2}\binom Nr r^h\le C_hN^{h/2}$. Hence
\begin{align*}
 \E\left|N^{-1/2}\sum_i F(\xi_i)\right|^h
 &\le N^{-h/2}\!\!\sum_{\substack{i_1,\ldots,i_h\\
                 \#\{i_1,\ldots,i_h\}\le h/2}}
 \left|\E\prod_{k=1}^h F(\xi_{i_k})\right|
 \le C_h\|F\|_\infty^h,\\
 \E|W_0(F)|^h&=(h-1)!!\,\|F\|_{L^2(\mu_0)}^h.
\end{align*}
Thus, for $Z=\mathcal J_N$ or $\mathcal J$, we have
\[
 \|Z_\alpha(0)\|_{L^h}+
 \sup_{u<t}\frac{\|Z_\alpha(t)-Z_\alpha(u)\|_{L^h}}{t-u}
 \le C_{T,h} b_\alpha .
\]
By \eqref{gau:dyadic} with $\beta=1$ and $\sum_\alpha w_\alpha b_\alpha\le1$,
these processes have continuous versions with
$\|Z\|_{L^h(\mathcal Y)}\le C_{T,h}$. Minkowski's inequality in $L^{p/2}$ gives
\begin{align*}
 \|Z-IZ\|_{L^p(\mathcal Y)}^2
 &\le\sum_\alpha w_\alpha^2
 \left\|\sup_t|Z_\alpha(t)-(IZ)_\alpha(t)|\right\|_{L^p}^2\\
 &\le \frac{C_{T,h}}N\left(
 \sum_{u_\alpha<1}u_\alpha^2+
 \sum_{u_\alpha\ge1}u_\alpha^2\,2^{-2J_\alpha(1-1/h)}\right)\\
 &\le \frac{C_{T,h}}N\sum_\alpha u_\alpha^\rho
 \le C_{T,p,\rho}N^{-1+\rho/2}.
\end{align*}
Here $u^2\le u^\rho$ for $0\le u<1$, while for $u_\alpha\ge1$ we have
\[
 u_\alpha^2\,2^{-2J_\alpha(1-1/h)}
 \le u_\alpha^{2-2\rho(1-1/h)}\le u_\alpha^\rho .
\]

If all $u_\alpha<1$, the preceding bound suffices. Otherwise retain the
endpoints and levels $\ell<J_\alpha$ for each $u_\alpha\ge1$. With $q_j$
as in \eqref{gau:coordinate-sizes}, set
\[
 X(z)=\big(w_\alpha q_j\Delta_j H_{\cdot,\alpha}(z)\big)_{j,\alpha}
 \in\R^D,\qquad
 D=\sum_{u_\alpha\ge1}(1+2^{J_\alpha})\le3\sum_\alpha u_\alpha^\rho
 =3N^{\rho/2}.
\]
Extension by zero preserves the bound on $\mathcal R_t$.
Since $\|\Delta_{\ell,i}H_{\cdot,\alpha}\|_\infty\le C_T b_\alpha 2^{-\ell}$
and $2^\ell q_j^2 2^{-2\ell}=2^{-3\ell/4}$ at level $\ell$, we obtain
\[
 \|X\|_\infty^2:=\sup_{z\in S}|X(z)|^2
 \le C_T\sum_\alpha(w_\alpha b_\alpha)^2
 \left(1+\sum_{\ell\ge0}2^{-3\ell/4}\right)\le C_T .
\]
For each $N$, the vectors $X_i=X(\xi_i)$ are independent and identically
distributed. Since each $\Delta_j$ is linear and each $H_{t,\alpha}$ is
centered, we have
\[
 \E X_i=0,\qquad
 \Sigma:=\operatorname{Cov}\left(N^{-1/2}\sum_{i=1}^N X_i\right)
 =\frac1N\sum_{i=1}^N\E[X_iX_i^\top]=\E[X_1X_1^\top].
\]
Let $G\sim\mathcal N(0,\Sigma)$ and $r=\operatorname{rank}\Sigma$.
For $v\in\ker\Sigma$ we have
$\E|v^\top X_i|^2=\E|v^\top G|^2=v^\top\Sigma v=0$.
Thus $X_i$ and $G$ lie in $\operatorname{Ran}\Sigma$ almost surely.
If $r=0$, both laws are concentrated at the origin.

For $r\ge1$ let the columns of $U\in\R^{D\times r}$ form an orthonormal
basis of $\operatorname{Ran}\Sigma$. The restriction of $U^\top$ to this
subspace is an isometry and hence preserves $W_p$. Writing $\Sigma^\dagger$
for the Moore--Penrose inverse of $\Sigma$, we have
\[
 U^\top G\sim\mathcal N(0,U^\top\Sigma U),\qquad
 U^\top\Sigma U>0,\qquad U(U^\top\Sigma U)^{-1}U^\top=\Sigma^\dagger .
\]

Let $(X_i')_{i=1}^N$ be an independent copy of $(X_i)_{i=1}^N$ and set
$\delta_i=X_i'-X_i$. Independence and centering give
\[
 \E[\delta_i\delta_i^\top]=2\Sigma,\qquad
 \E[\delta_i^\top\Sigma^\dagger\delta_i]
 =2\operatorname{tr}(\Sigma^\dagger\Sigma)=2r .
\]
Since $|\delta_i|\le2\|X\|_\infty$, for $a\in\{2,p\}$ we obtain
\[
 \frac1N\sum_{i=1}^N\E[|\delta_i|^a\delta_i^\top\Sigma^\dagger\delta_i]
 =\E[|\delta_1|^a\delta_1^\top\Sigma^\dagger\delta_1]
 \le 2r(2\|X\|_\infty)^a .
\]
Applying \cite[Proposition~3.1, (3.1)]{FSWW} to $U^\top X_i$ with
$n=N$ in dimension $r$ gives
\begin{align*}
 W_p\left(\Law\left(N^{-1/2}\sum_i X_i\right),\mathcal N(0,\Sigma)\right)
 &\le\frac{C_p}{\sqrt N}\left[
 \big(\E[|\delta_1|^2\delta_1^\top\Sigma^\dagger\delta_1]\big)^{1/2}
 +\big(\E[|\delta_1|^p\delta_1^\top\Sigma^\dagger\delta_1]\big)^{1/p}\right]\\
 &\le\frac{2C_p\|X\|_\infty}{\sqrt N}
 \left(\sqrt{2r}+(2r)^{1/p}\right)
 \le C_{T,p}\sqrt{r/N}\le C_{T,p}N^{-(2-\rho)/4}.
\end{align*}
We used $p\ge2$ and $r\le D\le3N^{\rho/2}$. The constant $C_p$ depends only on $p$.
For $r=0$ the finite-dimensional distance is zero. The Gaussian isometry gives
\[
 I\mathcal J_N(t)=\mathcal R_t\left(N^{-1/2}\sum_i X_i\right),\qquad
 \Law(I\mathcal J)=\Law\big((\mathcal R_t G)_{t\le T}\big).
\]
Since $\sup_t\|\mathcal R_t\|_{\rm op}\le C$ by \eqref{gau:coordinate-sizes},
the triangle inequality gives
\begin{align*}
 W_p\big(\Law(\mathcal J_N),\Law(\mathcal J)\big)
 &\le \|\mathcal J_N-I\mathcal J_N\|_{L^p(\mathcal Y)}+\|\mathcal J-I\mathcal J\|_{L^p(\mathcal Y)}\\
 &\quad +C W_p\left(\Law\left(N^{-1/2}\sum_i X_i\right),\mathcal N(0,\Sigma)\right)
 \le C_{T,p,\rho} N^{-(2-\rho)/4}.
\end{align*}
Restoring the weights multiplies the distance by
$(\sum_\alpha(w_\alpha b_\alpha)^\rho)^{1/\rho}$, proving \eqref{gau:iid}.
\end{proof}

\section{Proof of the functional central limit theorem}\label{fl:gaussian-section}

\subsection{Moment estimates for the remainder}\label{sec:pathproof}

For the bounded Lipschitz distance take $p=1$ and $\gamma$ as in
\eqref{fl:rate}. For $W_p$ take $p,\gamma$ as in \eqref{fl:wp-range}.
By \eqref{eq:range} we may choose
\begin{equation}\label{fl:slack}
 0<\zeta<\min\left\{A-\tfrac12,\ P-4\gamma,\
 (2-p)A+(p-1)B-p(\gamma+\tfrac12)\right\}.
\end{equation}
Choose the exponents in \Cref{prop:double,lem:path-moment} for these
$d,s,p,\gamma$. The modified system with $b_j>P-\zeta/4$ applies to
every terminal time and test function. Here $\lambda_*\ge\lambda_0>1/3$.

Fix $g\in\mathcal S(\R^{2d})$ and set
$b_a(u)=\nabla_v Q_{u,a}A_ag$ for $u\le a$, extended by zero for $u>a$.
By \Cref{lin:backward}, $b_a(u,z)$ is Borel in $(a,u,z)$ and continuous
on $\{0\le u\le a\le T\}\times\R^{2d}$. For $u<a$,
\eqref{lin:free-volterra}, \eqref{lin:smoothing} and
\eqref{lin:backward-bounds} give
\begin{align*}
 [b_a(u)]_{x,1/6}+[b_a(u)]_{v,1/2}
 &\le C(a-u)^{-3/4}\|A_ag\|_\infty+C\int_u^a(r-u)^{-3/4}\|\mathcal C_r Q_{r,a}A_ag\|_\infty\dd r\\
 &\le C_T\big((a-u)^{-3/4}+(a-u)^{1/4}\big)\|g\|_{3,1}.
\end{align*}
Take $a$ as a partition point in \Cref{lem:frozen}. Since
$\int_0^a(r^{-3/4}+r^{1/4})\dd r=4a^{1/4}+\tfrac45a^{5/4}$, we have
uniformly for $b=b_a$ or $\nabla_vg$
\[
 \|b\|_\infty+\int_0^T\big([b(u)]_{x,1/6}+[b(u)]_{v,1/2}\big)\dd u
 \le C_T\|g\|_{3,1}.
\]
Differentiating \eqref{lin:time} in velocity gives
\[
 \nabla_v Q_{u,t}g=\nabla_v g+\int_u^t b_a(u)\dd a .
\]
For fixed $N$, continuity and absence of collisions on $[0,T]$,
\eqref{br:clip} and the uniform bound on $|K|*\rho_f$ give almost surely
\[
 \sup_{u\le T}|\mathcal D_N(u,b)|
 \le C\sqrt N\,\|b\|_\infty
 \left(1+\sup_{u\le T}\max_{i\ne j}|K(\widetilde X_i(u)-\widetilde X_j(u))|+\sup_{u\le T}\max_i|\Delta_i(u)|\right)<\infty ,
\]
where the maximum over an empty set is zero. This pathwise bound and
$\sup_a\|b_a\|_\infty\le C_T\|g\|_{3,1}$ justify Fubini's theorem. By linearity in $b$ we obtain
\begin{align*}
 e_N(t,g)
 &=\int_0^t\mathcal D_N(u,\nabla_v g)\dd u
+\int_0^t\!\int_u^t\mathcal D_N(u,b_a)\dd a\dd u\\
 &=\int_0^t\mathcal D_N(u,\nabla_v g)\dd u
+\int_0^t\!\int_0^a\mathcal D_N(u,b_a)\dd u\dd a .
\end{align*}
Thus $e_N(\cdot,g)$ is continuous. Since
$(a,u,\omega)\mapsto\mathcal D_N(u,b_a)$ is jointly measurable,
Tonelli's theorem and \eqref{pair:double} with a uniform constant for every $a$ give
\begin{equation}\label{fl:max}
 \begin{aligned}
 \widetilde{\E}\sup_{t\le T}|e_N(t,g)|
 &\le \widetilde{\E}\sup_{t\le T}
\left|\int_0^t\mathcal D_N(u,\nabla_vg)\dd u\right|
+\int_0^T\widetilde{\E}
\left|\int_0^a\mathcal D_N(u,b_a)\dd u\right|\dd a\\
 &\le C_{T,\zeta}N^{1/2-A+\zeta}\|g\|_{3,1}.
 \end{aligned}
\end{equation}

For $g\in\mathcal S(\R^{2d})$ define
\[
 H_t[g]=Q_{0,t}g-\langle f_0,Q_{0,t}g\rangle,\qquad
 \Phi_t[g](\tau)=\sqrt{2\sigma}\,\nabla_v Q_{\tau,t}g\quad (\tau\le t),
\]
and set $\Phi_t[g](\tau)=0$ for $\tau>t$. Let $W_0,W$ be independent
isonormal Gaussian processes over $L^2(f_0)$ and
$L^2(f_\tau\dd\tau;\R^d)$, respectively. By the Gaussian isometry, the
covariance \eqref{fl:cov} is realized by
\begin{equation}\label{gau:isonormal}
 \eta_t(g)=\mathcal A_t(g)+\mathcal G_t(g),\qquad
 \mathcal A_t(g)=W_0(H_t[g]),\qquad \mathcal G_t(g)=W(\Phi_t[g]).
\end{equation}
In Section~\ref{gau:section} take $\mu_\tau=f_\tau\dd z$,
$H_{t,\alpha}=H_t[h_\alpha]$, $\Phi_{t,\alpha}=\Phi_t[h_\alpha]$ and
$b_\alpha=\|h_\alpha\|_{3,1}$. For $u<t$, \eqref{lin:backward-bounds} and
\eqref{lin:time-bound} give
\begin{align*}
 &\|H_{0,\alpha}\|_\infty+
 \frac{\|H_{t,\alpha}-H_{u,\alpha}\|_\infty}{t-u}
 +\|\Phi_{t,\alpha}(\tau)\|_\infty\le C_T b_\alpha,\\
 &\|\Phi_{t,\alpha}(\tau)-\Phi_{u,\alpha}(\tau)\|_\infty
 \le C_T b_\alpha\big((t-u)\ind_{[0,u]}(\tau)+\ind_{(u,t]}(\tau)\big).
\end{align*}
Thus \eqref{gau:terminal} holds. Along the modified paths the integrands
are adapted and left-continuous, hence predictable. By \eqref{br:fixed},
\eqref{gau:abstract-empirical} holds with $b_*=b_j$ since
\[
 \widetilde{\E}\big|\langle\widetilde\mu_N(\tau)-\mu_\tau,\varphi\rangle\big|^2
 =N^{-1}\widetilde{\E}\big|\langle\widetilde\eta_N(\tau),\varphi\rangle\big|^2
 \le C N^{-b_j}\|\varphi\|_\infty^2 .
\]

Set $w_\alpha=(1+|\alpha|)^{-m}$. The normalized Hermite function $h_n$ is
an eigenfunction of $-\partial_x^2+x^2$ with eigenvalue $\lambda^2=2n+1$.
The one-dimensional estimate of Koch and Tataru
\cite[Corollary~3.2]{KochTataru} at $p=\infty$ gives
\[
 \|h_n\|_\infty\le C\lambda^{-1/6}\le C(1+n)^{-1/12}.
\]
For the tensor products the identities
\[
 (z_j+\partial_{z_j})h_\alpha=\sqrt{2\alpha_j}\,h_{\alpha-\mathbf e_j},
 \qquad
 (z_j-\partial_{z_j})h_\alpha=\sqrt{2(\alpha_j+1)}\,h_{\alpha+\mathbf e_j}
\]
hold with the first right-hand side equal to zero when $\alpha_j=0$.
For $|\beta|+|\gamma|\le3$ it follows that
\[
 |z^\gamma\partial^\beta h_\alpha(z)|
 \le C_d(1+|\alpha|)^{(|\beta|+|\gamma|)/2}
 \sum_{|\alpha'-\alpha|_1\le3}|h_{\alpha'}(z)|.
\]
Since $1+\alpha'_j\asymp1+\alpha_j$ in this sum and
$\|\nabla_v\langle v\rangle\|_{C_b^1}<\infty$, \eqref{lin:b} gives
\begin{align*}
 b_\alpha \le C_d\left(\sum_{|\beta|\le3}\|\partial^\beta h_\alpha\|_\infty
  +\sum_{|\beta|\le2}\sum_{j=1}^d\|v_j\partial^\beta h_\alpha\|_\infty\right)\le C_d(1+|\alpha|)^{3/2}\prod_{j=1}^{2d}(1+\alpha_j)^{-1/12}.
\end{align*}
Since $m>3/2$ and $\prod_{j=1}^{2d}(1+\alpha_j)\le(1+|\alpha|)^{2d}$,
we have
\[
 w_\alpha b_\alpha
 \le C_d\prod_{j=1}^{2d}(1+\alpha_j)^{-(m-3/2)/(2d)-1/12}.
\]
Consequently
\[
 \sum_\alpha (w_\alpha b_\alpha)^\rho
 \le C_{d,\rho}\left(
 \sum_{n\ge0}(1+n)^{-\rho((m-3/2)/(2d)+1/12)}
 \right)^{2d}<\infty
 \quad\text{if }\ \rho(m-3/2+d/6)>2d.
\]
For $\rho=1$ this is $m>3/2+11d/6$, or $m>7$ if $d=3$.
Thus \Cref{prop:gaussian-comparison,thm:iid-path} give continuous
versions of $\mathcal G,\mathcal A$ in $\mathcal X$. Under $F_N^0$,
$\langle\mathcal A_N(t),h_\alpha\rangle=N^{-1/2}\sum_i H_{t,\alpha}(Z_i^0)
=(\mathcal J_N(t))_\alpha$, so \eqref{gau:iid} yields \eqref{eq:prop-initial}.

The Hermite expansion identifies $\mathcal H_{-m}$ isometrically with
$\ell^2(w^2)$ by completion. Since
$(-\Delta_z+|z|^2)h_\alpha=(2|\alpha|+2d)h_\alpha$, integration by parts
gives for every $k\in\N_0$
\[
 |\langle g,h_\alpha\rangle|
 \le (2|\alpha|+2d)^{-k}\|(-\Delta_z+|z|^2)^k g\|_2 .
\]
Taking $k>2d+3/2$ gives $\sum_\alpha|\langle g,h_\alpha\rangle|b_\alpha<\infty$
uniformly on bounded subsets of $\mathcal S$. Thus the partial sums
$g^{(J)}=\sum_{|\alpha|\le J}\langle g,h_\alpha\rangle h_\alpha$ converge
in $C_b^3$, and $\langle v\rangle g^{(J)}$ converges in $C_b^2$.
Completeness in $L^2$ identifies the first limit with $g$. Hence
\[
 \|g-g^{(J)}\|_{3,1}\le
 \sum_{|\alpha|>J}|\langle g,h_\alpha\rangle|\,b_\alpha
 \longrightarrow0
\]
uniformly on bounded subsets of $\mathcal S$. For $U=\mathcal A$ or
$\mathcal G$, Cauchy--Schwarz gives almost surely
\[
 \sup_{t\le T}|\langle U_t,g-g^{(J)}\rangle|
 \le\|U\|_{\mathcal X}\left(\sum_{|\alpha|>J}
 w_\alpha^{-2}|\langle g,h_\alpha\rangle|^2\right)^{1/2}\longrightarrow0.
\]
By the Gaussian isometry and \eqref{lin:backward-bounds} we have
\[
 \E|W_0(H_t[g-g^{(J)}])|^2+\E|W(\Phi_t[g-g^{(J)}])|^2
 \le C_T\|g-g^{(J)}\|_{3,1}^2\longrightarrow0.
\]
Passing to the limit in \eqref{gau:isonormal} for $g^{(J)}$ proves
the identity for $g$.

For each finite Hermite projection, $\mathbf z_N\mapsto\mathcal
A_N(\mathbf z_N)$ is continuous in the uniform norm by \Cref{lin:backward}
and compactness of $[0,T]$. The projected empirical fluctuation is
continuous in the particle paths since $f\in C([0,T];L^1)$. By
\eqref{lin:backward-bounds} and the unit mass of both measures, we have
\begin{equation}\label{gau:empirical}
 \|\mathcal A_N\|_{\mathcal X}
 +\max\{\|\eta_N\|_{\mathcal X},\|\widetilde\eta_N\|_{\mathcal X}\}
 \le C_T\sqrt N\sum_\alpha w_\alpha b_\alpha\le C_{T,m}\sqrt N .
\end{equation}
For fixed $N$ and $U=\mathcal A_N,\eta_N,\widetilde\eta_N$, the bound
$\|(I-\Pi_{\{|\alpha|\le J\}})U\|_{\mathcal X}
 \le C_T\sqrt N\sum_{|\alpha|>J}w_\alpha b_\alpha\to0$
is uniform over the paths. Thus the maps are continuous, and
$\|g-g^{(J)}\|_{3,1}\to0$ gives \eqref{eq:initial-path} by duality.

On the modified system set
\[
 \widetilde S_N=\widetilde\eta_N-\mathcal A_N,\qquad
 e_N=\widetilde S_N-\mathcal M_N,
\]
where $\mathcal M_N$ is defined with $Z_i=\widetilde Z_i$.
Applying \eqref{fl:rep} on a countable dense set of times and using continuity gives
$\langle e_N(t),h_\alpha\rangle=e_N(t,h_\alpha)$ almost surely for all $t,\alpha$.
By \eqref{fl:max} and Tonelli's theorem we obtain
\[
 \widetilde{\E}\|e_N\|_{\mathcal X}
 \le\sum_\alpha w_\alpha\widetilde{\E}\sup_{t\le T}|e_N(t,h_\alpha)|
 \le C_{T,\zeta}N^{1/2-A+\zeta}\sum_\alpha w_\alpha b_\alpha .
\]
For the second moment, \eqref{pair:path-moment} gives
\[
 \widetilde{\E}\|\widetilde\eta_N\|_{\mathcal X}^2
 \le\sum_\alpha w_\alpha^2\widetilde{\E}\sup_{t\le T}
|\langle\widetilde\eta_N(t),h_\alpha\rangle|^2
 \le C N^{1-B+\zeta}\sum_\alpha(w_\alpha b_\alpha)^2 .
\]

The bound $G_N^0\le2F_N^0$, \Cref{thm:iid-path} and
\eqref{gau:interpolation} imply
\[
 \widetilde{\E}\|\mathcal A_N\|_{\mathcal X}^2+
 \widetilde{\E}\|\mathcal M_N\|_{\mathcal X}^2
 \le2\E_{F_N^0}\|\mathcal A_N\|_{\mathcal X}^2+C_{T,m}\le C_{T,m}.
\]
Since $B\le1$, we obtain
\[
 \widetilde{\E}\|e_N\|_{\mathcal X}^2
 \le 3\widetilde{\E}\big(\|\widetilde\eta_N\|_{\mathcal X}^2+
 \|\mathcal A_N\|_{\mathcal X}^2+\|\mathcal M_N\|_{\mathcal X}^2\big)
 \le C N^{1-B+\zeta}.
\]
For $1<p<2$ we interpolate by H\"older's inequality. At $p=1$ the
first moment estimate gives the bound with the second factor omitted. Thus
\begin{equation}\label{eq:wp-interp}
 \begin{aligned}
 \widetilde{\E}\|e_N\|_{\mathcal X}^p
 &\le(\widetilde{\E}\|e_N\|_{\mathcal X})^{2-p}
     (\widetilde{\E}\|e_N\|_{\mathcal X}^2)^{p-1}\\
 &\le C N^{(2-p)(1/2-A+\zeta)+(p-1)(1-B+\zeta)}
 = C N^{p/2-(2-p)A-(p-1)B+\zeta}.
 \end{aligned}
\end{equation}
For $d=3$ and $s=1$ this gives
\[
 -\frac{2-p}{4}+\frac{p-1}{10}=-\frac{12-7p}{20},\qquad
 \big(\widetilde{\E}\|e_N\|_{\mathcal X}^p\big)^{1/p}
 \le C N^{-(12-7p)/(20p)+\zeta/p}.
\]

\subsection{Convergence of the fluctuation field}\label{sec:conditional-laws}

\begin{proof}[Proof of \Cref{fl:main}]
For each $\mathbf z_N$ with distinct positions, denote the laws of $S_N$
and $\widetilde S_N$ starting from $\mathbf z_N$ by $R_{\mathbf z_N}$
and $\widetilde R_{\mathbf z_N}$, respectively. Both kernels are Borel
by \cite[Proposition~B.2]{JiangWuWeighted}. Thus for
$Y=(\widetilde Z_i(0))_{i=1}^N$ we have
$\widetilde R_Y=\Law(\widetilde S_N\mid Y)$ almost surely.
Continuity of $d_{\rm BL}$ and lower semicontinuity of $W_p$ for weak
convergence give measurability of the two distances. Set
\[
 (D,c_N)=(d_{\rm BL},1)\quad(p=1),\qquad
 (D,c_N)=(W_p,N^{p/2})\quad\text{for $p$ as in \eqref{fl:wp-range}}.
\]
Let $\Lambda_N$ be supported on configurations with distinct positions.
For a random path $J$ independent of $\mathcal G$, with finite $p$th
moment if $D=W_p$, we have
\begin{equation}\label{eq:translation}
 \begin{aligned}
 D\big(\Law_{\Lambda_N}(\eta_N),\Law(J+\mathcal G)\big)
 &\le\left(\int D(R_{\mathbf z_N},\Law(\mathcal G))^p
\dd\Lambda_N(\mathbf z_N)\right)^{1/p}\\
 &\quad+D\big(\Law_{\Lambda_N}(\mathcal A_N),\Law(J)\big).
 \end{aligned}
\end{equation}
For finite mixtures, joint convexity of $D^p$ follows by testing against
bounded Lipschitz functions or by mixing couplings. For probability kernels
$P_z,Q_z$ take independent $z_i$ of law $\lambda$. The strong law on a
countable convergence-determining class and lower semicontinuity give almost surely
\begin{align*}
 D^p\left(\int P_z\dd\lambda,\int Q_z\dd\lambda\right)
 &\le\liminf_{n\to\infty}D^p\left(\frac1n\sum_{i=1}^n P_{z_i},\frac1n\sum_{i=1}^n Q_{z_i}\right)\\
 &\le\lim_{n\to\infty}\frac1n\sum_{i=1}^n D^p(P_{z_i},Q_{z_i})
 =\int D^p(P_z,Q_z)\dd\lambda
\end{align*}
when the last integral is finite. Apply this bound after translating
$R_{\mathbf z_N}$ and $\Law(\mathcal G)$ by $\mathcal A_N(\mathbf z_N)$.
Since $D(P*Q,P'*Q)\le D(P,P')$, the triangle inequality gives
\eqref{eq:translation}.

To return to the original system, we use the comparison
\begin{equation}\label{gau:rate}
 \begin{aligned}
\int D(R_{\mathbf z_N},\Law(\mathcal G))^p\dd F_N^0(\mathbf z_N)\le C\int D(\widetilde R_{\mathbf z_N},\Law(\mathcal G))^p
\dd G_N^0(\mathbf z_N)+C c_N\|\Pp_N-\widetilde{\Pp}_N\|_{\TV}.
 \end{aligned}
\end{equation}
By \eqref{gau:empirical}, both kernels are supported in the ball of radius
$C\sqrt N$. Hence $D^p(R_{\mathbf z_N},\Law(\mathcal G))\le Cc_N$ since
$\E\|\mathcal G\|_{\mathcal X}^4<\infty$. Coupling the common part
on the diagonal gives
\[
 W_p^p(R_{\mathbf z_N},\widetilde R_{\mathbf z_N})
 \le \tfrac12(2C\sqrt N)^p
 \|R_{\mathbf z_N}-\widetilde R_{\mathbf z_N}\|_{\TV}.
\]
Together with $d_{\rm BL}(P,Q)\le\|P-Q\|_{\TV}$ this gives $D^p(R_{\mathbf z_N},\widetilde R_{\mathbf z_N})
\le Cc_N\|R_{\mathbf z_N}-\widetilde R_{\mathbf z_N}\|_{\TV}$.

Write $G_N^0R$ for the joint law with marginal $G_N^0$ and kernel $R$.
The same Borel map sends particle paths to the initial sample and the
fluctuation minus $\mathcal A_N$ in both systems. Contraction of total
variation under this map and evaluation at time zero give
\begin{align*}
 \int\|R_{\mathbf z_N}-\widetilde R_{\mathbf z_N}\|_{\TV}\dd G_N^0(\mathbf z_N)
 &=\|G_N^0 R-G_N^0\widetilde R\|_{\TV}\\
 &\le\|G_N^0-F_N^0\|_{\TV}+\|F_N^0 R-G_N^0\widetilde R\|_{\TV}\\
 &\le 2\|\Pp_N-\widetilde{\Pp}_N\|_{\TV}.
\end{align*}
For the equality, let $(B_i)$ enumerate a countable generating algebra on
$\mathcal X$ with $B_1=\varnothing$. Define the measurable sets
\[
 E_k=\{(\mathbf z_N,u):u\in B_{i_k(\mathbf z_N)}\},\qquad
 i_k(\mathbf z_N)=\min\operatorname*{arg\,max}_{1\le i\le k}
 (R_{\mathbf z_N}-\widetilde R_{\mathbf z_N})(B_i).
\]
For each $\mathbf z_N$ with distinct positions, approximation by the
algebra in $R_{\mathbf z_N}+\widetilde R_{\mathbf z_N}$ gives
\[
 \max_{1\le i\le k}(R_{\mathbf z_N}-\widetilde R_{\mathbf z_N})(B_i)
 \uparrow \tfrac12\|R_{\mathbf z_N}-\widetilde R_{\mathbf z_N}\|_{\TV}.
\]
Monotone convergence yields
\[
 \int\|R_{\mathbf z_N}-\widetilde R_{\mathbf z_N}\|_{\TV}\dd G_N^0(\mathbf z_N)
 =2\lim_{k\to\infty}(G_N^0R-G_N^0\widetilde R)(E_k)
 \le\|G_N^0R-G_N^0\widetilde R\|_{\TV}.
\]
Integration over sections gives the reverse inequality.
Replacing $F_N^0$ by $G_N^0$ adds at most $Cc_N\|F_N^0-G_N^0\|_{\TV}$
to the bound. The triangle inequality under $G_N^0$ gives \eqref{gau:rate}.

Given $Y$, the pair $(\widetilde S_N,\mathcal M_N)$ couples
$\widetilde R_Y$ to $\Law(\mathcal M_N\mid Y)$. Since
$d_{\rm BL}\le W_1$ and $W_p\le W_4$ for $p<2$, we have
\[
 D(\widetilde R_Y,\Law(\mathcal G))
 \le\big(\widetilde{\E}[\|e_N\|_{\mathcal X}^p\mid Y]\big)^{1/p}
 +W_4\big(\Law(\mathcal M_N\mid Y),\Law(\mathcal G)\big).
\]
Taking $p$th moments and using \eqref{gau:conditional} with $b_*=b_j$ and
\eqref{eq:wp-interp}, we obtain
\begin{align*}
 \int D(\widetilde R_{\mathbf z_N},\Law(\mathcal G))^p\dd G_N^0(\mathbf z_N)
 &\le C\widetilde{\E}\|e_N\|_{\mathcal X}^p
 +C\left(\widetilde{\E}W_4^4\big(\Law(\mathcal M_N\mid Y),\Law(\mathcal G)\big)\right)^{p/4}\\
 &\le C\left(N^{p/2-(2-p)A-(p-1)B+\zeta}+N^{-p b_j/4}\right).
\end{align*}
Combining \eqref{gau:rate} and \eqref{br:path} gives
\begin{align*}
 &\int D(R_{\mathbf z_N},\Law(\mathcal G))^p\dd F_N^0(\mathbf z_N)\\
 &\quad\le C\left(N^{p/2-(2-p)A-(p-1)B+\zeta}+N^{-p b_j/4}+c_N N^{-b_j}+c_N N^{2-d/s}\right)
 \le C N^{-p\gamma}.
\end{align*}
To compare the exponents, use $c_N\le N^{p/2}$ and
\eqref{fl:slack}. Since $A,B\le P$ and $b_j>P-\zeta/4$, we have
\[
 p(\gamma+1/2)<(2-p)A+(p-1)B-\zeta\le P-\zeta<b_j,\qquad
 4\gamma<P-\zeta<b_j .
\]
For the last term the restrictions on $\gamma$ in \eqref{fl:rate}
and \eqref{fl:wp-range}, respectively, imply
\[
 N^{p\gamma}c_N N^{2-d/s}=
 \begin{cases}
 N^{\gamma+2-d/s}, &D=d_{\rm BL},\quad p=1,\\
 N^{p(\gamma+1/2)+2-d/s}, &D=W_p
 \end{cases}
 \longrightarrow0.
\]
The choices of $\zeta,\theta,\mathcal P$ and $(b_u)_{u\in\mathcal P}$ are independent of $N$.
Since $\gamma<P/4\le1/4$, \eqref{eq:translation} with $\Lambda_N=F_N^0$ and $J=\mathcal A$
and \eqref{eq:prop-initial} with $\rho=1$ give
\[
 D\big(\Law_{F_N^0}(\eta_N),\Law(\eta)\big)
 \le C(N^{-\gamma}+N^{-1/4})\le C N^{-\gamma}.
\]
This proves \eqref{fl:rate} and \eqref{fl:riesz-wp}, hence weak
convergence in $\mathcal X$.

For every bounded subset $\mathcal B\subset\mathcal S(\R^{2d})$,
uniform rapid decay of the Hermite coefficients gives
\[
 \sup_{g\in\mathcal B}|\langle u,g\rangle|
 \le \|u\|_{\mathcal H_{-m}}
 \sup_{g\in\mathcal B}
 \left(\sum_\alpha w_\alpha^{-2}|\langle h_\alpha,g\rangle|^2\right)^{1/2}
 \le C_{\mathcal B}\|u\|_{\mathcal H_{-m}}.
\]
Hence the embedding of $\mathcal X$ into $C([0,T];\mathcal S'(\R^{2d}))$
is continuous for the uniform strong dual topology. Each projection onto
finitely many Schwartz tests is Lipschitz in the uniform path norms, so
the stated rates follow by taking pushforwards.
\end{proof}

To derive \eqref{fl:weak}, fix $t$ and $1/3<\beta<1$. For
$h\in\mathcal V_\beta$ define $H_t[h]$ and $\Phi_t[h]$ by the same
formulas as for Schwartz functions, using $Q_{r,t}h$ from
\Cref{lin:backward}. Independence, the Gaussian isometry and
\eqref{lin:energy} give
\[
 \E|W_0(H_t[h])+W(\Phi_t[h])|^2
 =\operatorname{Var}_{f_0}(Q_{0,t}h)+
 2\sigma\int_0^t\|\nabla_vQ_{r,t}h\|_{L^2(f_r)}^2\dd r
 \le 2e^{C_K^2t/\sigma}\|h\|_{L^2(f_t)}^2 .
\]
Thus $\eta_t$ extends by density to a bounded map
$L^2(f_t)\to L^2(\Omega)$. For $h_n\in C_c^\infty$ and $h\in\mathcal V_\beta$
we have
\[
 h_n\xrightarrow{L^2(f_t)}h
 \quad\Longrightarrow\quad
 \eta_t(h_n)\xrightarrow{L^2(\Omega)}
 \eta_t(h)=W_0(H_t[h])+W(\Phi_t[h]).
\]
For $g\in\mathcal S$ and $1/3<\beta<\min\{1,\lambda_*\}$,
the proof of \Cref{lin:backward} gives $A_ug\in\mathcal V_\beta$.
By \eqref{lin:time} and its velocity derivative we obtain
\begin{align*}
 H_t[g]&=H_0[g]+\int_0^t H_u[A_ug]\dd u,\\
 \Phi_t[g](\tau)&=\sqrt{2\sigma}\,\ind_{[0,t]}(\tau)\nabla_v g +\int_0^t \Phi_u[A_ug](\tau)\dd u .
\end{align*}
By \Cref{lin:backward} the integrands are continuous in $u$ for $\tau\ne u$
and bounded by $C_T\|g\|_{3,1}$. Dominated convergence gives
\[
 \lim_{r\to u}\left(
 \|H_r[A_rg]-H_u[A_ug]\|_{L^2(f_0)}
 +\|\Phi_r[A_rg]-\Phi_u[A_ug]\|_{L^2(f_\tau\dd\tau;\R^d)}
 \right)=0.
\]
Applying $W_0$ and $W$ to the Bochner integrals yields in $L^2(\Omega)$
\begin{equation}\label{fl:weak}
 \eta_t(g)=\eta_0(g)+\int_0^t\eta_u(A_ug)\dd u+\sqrt{2\sigma}\,W(\ind_{[0,t]}\nabla_vg).
\end{equation}

\subsection{Correlated initial laws}\label{sec:correlated}

\begin{corollary}\label{thm:contig}
Under the assumptions of \Cref{fl:main} on $f_0,f,d,s,T$ and $m$,
let $\Lambda_N$ be any initial law on configurations with distinct
positions, possibly nonsymmetric. Assume that $\Lambda_N$ is
contiguous to $F_N^0$, meaning that
$F_N^0(B_N)\to0$ implies $\Lambda_N(B_N)\to0$ for every sequence of
measurable sets. Then
\[
 \int d_{\rm BL}\big(\Law_{\mathbf z_N}(S_N),\Law(\mathcal G)\big)
\dd\Lambda_N(\mathbf z_N)\longrightarrow0 .
\]

Suppose in addition that under $\Lambda_N$ the initial fluctuations
converge on every finite family of Schwartz tests to a field $\Xi$.
Then $\Xi$ has an $\mathcal H_{-m}$-valued version with law absolutely
continuous with respect to $\Law(\eta(0))$. Write $\psi$ for its density
relative to that law. On $\mathcal X^2$ and $\mathcal X$, respectively, we have
\begin{equation}\label{eq:contig}
 \begin{aligned}
 (\mathcal A_N,S_N)&\Longrightarrow(\mathcal A^\Lambda,\mathcal G),
 &\Law(\mathcal A^\Lambda)(\dd u)&=\psi(u(0))\Law(\mathcal A)(\dd u),\\
 \eta_N&\Longrightarrow \mathcal A^\Lambda+\mathcal G,
 &\Law(\mathcal A^\Lambda+\mathcal G)(\dd u)&=\psi(u(0))\Law(\eta)(\dd u).
 \end{aligned}
\end{equation}
The limiting summands are independent. With
$H(P\mid Q)=\int\log(\mathrm dP/\mathrm dQ)\dd P$ for $P\ll Q$
and $H(P\mid Q)=+\infty$ otherwise, we have
\[
 H\big(\Law(\mathcal A^\Lambda+\mathcal G)\mid\Law(\eta)\big)
 =H\big(\Law(\Xi)\mid\Law(\eta(0))\big)
 \le\liminf_{N\to\infty}H(\Lambda_N\mid F_N^0).
\]
The limit is Gaussian if and only if $\Xi$ is Gaussian.
\end{corollary}

\begin{proof}
For $\varepsilon>0$ set
$B_N=\{\mathbf z_N:d_{\rm BL}(R_{\mathbf z_N},\Law(\mathcal G))>\varepsilon\}$.
By \eqref{fl:rate}, $F_N^0(B_N)\le C\varepsilon^{-1}N^{-\gamma}\to0$,
so $\Lambda_N(B_N)\to0$ by contiguity. Hence
\[
 \limsup_{N\to\infty}\int d_{\rm BL}(R_{\mathbf z_N},\Law(\mathcal G))
 \dd\Lambda_N(\mathbf z_N)
 \le\varepsilon+2\limsup_{N\to\infty}\Lambda_N(B_N)=\varepsilon .
\]
Letting $\varepsilon\downarrow0$ proves the first assertion.

Assume that the initial projections converge to those of $\Xi$. Write
\[
 P_N=\Law_{F_N^0}(\mathcal A_N),\qquad
 P_N^\Lambda=\Law_{\Lambda_N}(\mathcal A_N),\qquad
 P=\Law(\mathcal A).
\]
By \eqref{eq:prop-initial}, $P_N\Rightarrow P$. For every $\varepsilon>0$,
contiguity gives $\delta>0$ and $N_0$ such that
\[
 P_N(B)<\delta\quad\Longrightarrow\quad
 P_N^\Lambda(B)<\varepsilon
 \qquad\text{for all Borel }B\subset\mathcal X,\quad N\ge N_0.
\]
Otherwise, taking inverse images under $\mathcal A_N$ along a subsequence
and the empty set at the remaining indices would contradict contiguity.
Tightness of $(P_N)$ therefore implies tightness of $(P_N^\Lambda)$. Let
$P^\Lambda$ be a subsequential limit. For a compact set $K$ with $P(K)=0$,
choose an open neighborhood $U$ of $K$ with $P(\overline U)<\delta$. Along
the subsequence the Portmanteau theorem yields
\[
 \limsup_N P_N(U)\le P(\overline U)<\delta,\qquad
 P^\Lambda(K)\le P^\Lambda(U)\le\liminf_N P_N^\Lambda(U)\le\varepsilon .
\]
Inner regularity implies $P^\Lambda\ll P$.

Let $e_0(u)=u(0)$ and fix $g\in\mathcal S$. Since $\mathcal A_N(0)=\eta_N(0)$
and evaluation at time zero is continuous, the joint law of
$(\Xi(h_\alpha))_\alpha$ and $\Xi(g)$ agrees on every finite set of
coordinates with the corresponding projection of $(e_0)_\#P^\Lambda$.
These marginals determine the law on the countable product. Hence
almost surely
\[
 \sum_\alpha w_\alpha^2|\Xi(h_\alpha)|^2<\infty,\qquad
 \Xi(g)=\sum_\alpha\Xi(h_\alpha)\langle h_\alpha,g\rangle .
\]
The Hermite series defines an $\mathcal H_{-m}$-valued version with
\[
 \Law(\Xi)=(e_0)_\# P^\Lambda\ll(e_0)_\# P=\Law(\eta(0)).
\]
Fix a countable dense set $\mathcal T\subset[0,T]$. For each
$t\in\mathcal T$ and $\alpha$ choose $g_j\in\mathcal S$ with
$\|g_j-Q_{0,t}h_\alpha\|_{L^2(f_0)}\le2^{-j}$. By Gaussian isometry we have
\[
 \E\big|\mathcal A_0(g_j)-\mathcal A_t(h_\alpha)\big|^2
 =\operatorname{Var}_{f_0}(g_j-Q_{0,t}h_\alpha)\le 4^{-j}.
\]
By summability, $\langle u(t),h_\alpha\rangle=\lim_j\langle u(0),g_j\rangle$
holds $P$-almost surely for all $t\in\mathcal T$ and all $\alpha$.
By continuity and separability,
$\mathcal B(\mathcal X)=\sigma(u\mapsto\langle u(t),h_\alpha\rangle:
t\in\mathcal T,\ \alpha\in\N_0^{2d})=\sigma(e_0)$ modulo $P$.
Since $P^\Lambda\ll P$, the initial marginal determines the limit uniquely.
Thus
\[
 \frac{\dd P^\Lambda}{\dd P}(u)
 =\frac{\dd\Law(\Xi)}{\dd\Law(\eta(0))}(u(0))
 =\psi(u(0)),\qquad P_N^\Lambda\Longrightarrow P^\Lambda .
\]
If $\Xi$ is Gaussian, the same almost sure limits under $P^\Lambda$
are jointly Gaussian. Uniform approximation by finite Hermite projections
and linear interpolation then shows that $P^\Lambda$ is Gaussian.

With the sum metric on $\mathcal X^2$, conditioning on the initial sample gives
\[
 d_{\rm BL}\big(\Law_{\Lambda_N}(\mathcal A_N,S_N),
 P_N^\Lambda\otimes\Law(\mathcal G)\big)
 \le\int d_{\rm BL}\big(\Law_{\mathbf z_N}(S_N),\Law(\mathcal G)\big)\dd\Lambda_N(\mathbf z_N).
\]
The right-hand side tends to zero. Since
$P_N^\Lambda\otimes\Law(\mathcal G)\Rightarrow
 P^\Lambda\otimes\Law(\mathcal G)$, the limiting summands are independent.
For $F\in C_b(\mathcal X)$, the density formula and $\mathcal G(0)=0$ give
\[
 \E F(\mathcal A^\Lambda+\mathcal G)
 =\E[\psi(\mathcal A(0))F(\mathcal A+\mathcal G)]
 =\E[\psi(\eta(0))F(\eta)] .
\]
This proves \eqref{eq:contig}. Conversely, if the sum is Gaussian, so is
its value $\Xi$ at time zero.

We test the entropy inequality with $F(\eta_N(0))$ and apply
\eqref{eq:contig} and the variational formula. With $0\log0=0$ we obtain
\begin{align*}
 H\big(\Law(\mathcal A^\Lambda+\mathcal G)\mid\Law(\eta)\big)
 &=\E[\psi(\eta(0))\log\psi(\eta(0))]
 = H\big(\Law(\Xi)\mid\Law(\eta(0))\big)\\
 &=\sup_{F\in C_b(\mathcal H_{-m})}
 \left(\E F(\Xi)-\log\E e^{F(\eta(0))}\right)\\
 &\le\liminf_{N\to\infty} H(\Lambda_N\mid F_N^0).\qedhere
\end{align*}
\end{proof}

A uniform bound on $H(\Lambda_N\mid F_N^0)$ implies contiguity
and gives a quantitative conditional estimate. For $0\le Y\le1$
and $a>0$, the entropy inequality and convexity give
\begin{align*}
 a\int Y\dd\Lambda_N
 &\le H(\Lambda_N\mid F_N^0)+\log\int e^{aY}\dd F_N^0\\
 &\le H(\Lambda_N\mid F_N^0)+\log\Big(1+(e^a-1)\int Y\dd F_N^0\Big).
\end{align*}
For $Y=\ind_{B_N}$ and $F_N^0(B_N)\to0$ this yields
$\limsup_N\Lambda_N(B_N)\le a^{-1}\sup_N H(\Lambda_N\mid F_N^0)\to0$
as $a\to\infty$. For any admissible $\gamma>0$, taking
$Y(\mathbf z_N)=\tfrac12d_{\rm BL}(R_{\mathbf z_N},\Law(\mathcal G))$
and $a=\gamma\log N$ in the same inequality and using \eqref{fl:rate} gives
\[
 \int d_{\rm BL}\big(\Law_{\mathbf z_N}(S_N),\Law(\mathcal G)\big)
\dd\Lambda_N(\mathbf z_N)
 \le C_\gamma\frac{H(\Lambda_N\mid F_N^0)+1}{\log N},
 \qquad N\ge2 .
\]

A common random perturbation can preserve the one-particle marginal and
produce a non-Gaussian limit.

Let $h\in C_c^\infty(\R^{2d})$ be real with $\langle f_0,h\rangle=0$
and $v_h=\langle f_0,h^2\rangle>0$. Let $\Theta$ have a compactly supported
law $\Lambda$ on $\R$ with $\E \Theta=0$ and $\operatorname{Var}(\Theta)>0$.
For $N$ sufficiently large define
\begin{equation}\label{eq:mix}
 f_0^{a,N}=(1+ah/\sqrt N)f_0,\qquad
 \Lambda_N=\int (f_0^{a,N})^{\otimes N}\dd\Lambda(a).
\end{equation}
Since $\E\Theta=0$, the one-particle marginal and the pair correlation satisfy
\[
 \int f_0^{a,N}\dd\Lambda(a)=f_0,\qquad
 \E_{\Lambda_N}[h(Z_1^0)h(Z_2^0)]
 =\int\left(\frac{a v_h}{\sqrt N}\right)^2\dd\Lambda(a)
 =\frac{\operatorname{Var}(\Theta)v_h^2}{N}.
\]

\begin{corollary}\label{thm:mix}
With the reference data and parameters of \Cref{fl:main}, start the
particles from \eqref{eq:mix}. Then $\eta_N$ converges in law on
$\mathcal X$ to the non-Gaussian path
\begin{equation}\label{eq:shift}
 Y_t(g)=\eta_t(g)+\Theta c_t(g),\qquad
 c_t(g)=\langle f_0,h Q_{0,t}g\rangle ,
\end{equation}
where $\Theta$ is independent of $(\mathcal A,\mathcal G)$. In both terms
of \eqref{fl:rate} and \eqref{fl:riesz-wp} one can replace $F_N^0$
by $\Lambda_N$ if the unconditional target is changed to $\Law(Y)$.
The conditional target remains $\Law(\mathcal G)$.
For all $p,\rho$ in
\eqref{eq:prop-initial} we have
\[
 W_p\big(\Law_{\Lambda_N}(\mathcal A_N),\Law(\mathcal A+\Theta c)\big)
 \le C_{T,m,p,\rho}N^{-(2-\rho)/4}.
\]
Constants may also depend on $h,\Lambda$.
\end{corollary}

\begin{proof}
Take $N$ large enough that $|a|\|h\|_\infty/\sqrt N\le1/2$ for all
$a\in\supp\Lambda$. For fixed $q>1$, Jensen's inequality, Taylor's formula
on $[1/2,3/2]$ and $\langle f_0,h\rangle=0$ give
\[
 \int \left(\frac{\mathrm d\Lambda_N}{\mathrm d F_N^0}\right)^q\dd F_N^0
 \le\int\left(\int(1+ah/\sqrt N)^q\dd f_0\right)^N\dd\Lambda(a)
 \le (1+C_q/N)^N\le e^{C_q}.
\]
In the notation of Section~\ref{sec:conditional-laws}, H\"older's
inequality with $q'=q/(q-1)$ gives
\[
 \|D(R_{\mathbf z_N},\Law(\mathcal G))\|_{L^p(\Lambda_N)}
 \le \left\|\frac{\mathrm d\Lambda_N}{\mathrm d F_N^0}\right\|_{L^q(F_N^0)}^{1/p}
\|D(R_{\mathbf z_N},\Law(\mathcal G))\|_{L^{pq'}(F_N^0)} .
\]
For $D=d_{\rm BL}$ take $p=1$ and choose $\gamma_1>\gamma$ in the range of
\eqref{fl:rate}. Then choose $q$ large enough that $\gamma_1/q'>\gamma$.
Since $d_{\rm BL}\le2$, \eqref{fl:rate} yields
\[
 \|d_{\rm BL}(R_{\mathbf z_N},\Law(\mathcal G))\|_{L^{q'}(F_N^0)}
 \le 2^{1-1/q'}(C N^{-\gamma_1})^{1/q'}
 \le C N^{-\gamma}.
\]
For $D=W_p$ we have $pq'\downarrow p$ as $q\to\infty$.
By the strict inequalities in \eqref{fl:wp-range} we may fix $q$
independently of $N$ so that $(pq',\gamma)$ is admissible.
Monotonicity of Wasserstein distances and \eqref{fl:riesz-wp} give
\[
 \|W_p(R_{\mathbf z_N},\Law(\mathcal G))\|_{L^{pq'}(F_N^0)}
 \le\|W_{pq'}(R_{\mathbf z_N},\Law(\mathcal G))\|_{L^{pq'}(F_N^0)}
 \le C N^{-\gamma}.
\]
Condition on $\Theta=a$ and write $w=1+ah/\sqrt N$. With $H_t$ and $W_0$
as in \eqref{gau:isonormal}, set
\[
 H_t^a[g]=H_t[g]-\langle wf_0,H_t[g]\rangle
 =H_t[g]-\frac{a}{\sqrt N}c_t(g),\qquad
 \mathcal A_t^a(g)=W_0(\sqrt w\,H_t^a[g]).
\]
Under $(wf_0)^{\otimes N}$ we have
\[
 \langle\mathcal A_N(t)-a c_t,h_\alpha\rangle
 =N^{-1/2}\sum_{i=1}^N H_t^a[h_\alpha](Z_i^0),\qquad
 \langle wf_0,H_t^a[h_\alpha]\rangle=0 .
\]
Since $\|\sqrt w\,F\|_{L^2(f_0)}=\|F\|_{L^2(wf_0)}$ and
$\|H_\cdot^a[h_\alpha]\|_{C^{0,1}([0,T];L^\infty)}\le C_T b_\alpha$
uniformly in $a\in\supp\Lambda$ and $N$, \Cref{thm:iid-path} gives
for the exponents in \eqref{eq:prop-initial}
\[
 W_p\big(\Law_{(wf_0)^{\otimes N}}(\mathcal A_N-a c),\Law(\mathcal A^a)\big)
 \le C_{T,m,p,\rho}N^{-(2-\rho)/4}.
\]
By \eqref{eq:shift}, $\|c_\cdot(h_\alpha)\|_{C^{0,1}([0,T])}\le C_T b_\alpha$,
so $c$ is Lipschitz in $\mathcal H_{-m}$. As $\|\sqrt w-1\|_\infty\le C N^{-1/2}$,
we have uniformly in $a\in\supp\Lambda$
\begin{align*}
 &\sqrt w\,H_t^a[h_\alpha]-H_t[h_\alpha]
 =(\sqrt w-1)H_t[h_\alpha]-\frac{a\sqrt w}{\sqrt N}c_t(h_\alpha),\\
 &\|\sqrt w\,H_\cdot^a[h_\alpha]-H_\cdot[h_\alpha]\|_{C^{0,1}([0,T];L^\infty)}
 \le C_T N^{-1/2}b_\alpha .
\end{align*}
Gaussian moment bounds and \eqref{gau:dyadic} with $\beta=1$ and
moment order $\max\{2,p\}$ yield
\[
 \|\mathcal A^a-\mathcal A\|_{L^p(\mathcal X)}
 \le C_{T,p} N^{-1/2}\sum_\alpha w_\alpha b_\alpha
 \le C_{T,m,p}N^{-1/2}.
\]
The product density depends continuously on $a$ in $L^1$. By convexity
of $W_p^p$, translation invariance and the triangle inequality we obtain
\begin{align*}
 &~W_p^p\big(\Law_{\Lambda_N}(\mathcal A_N),\Law(\mathcal A+\Theta c)\big)\\
 &\le\int W_p^p\big(\Law_{(f_0^{a,N})^{\otimes N}}(\mathcal A_N-a c),\Law(\mathcal A)\big)\dd\Lambda(a)
 \le C_{T,m,p,\rho}N^{-p(2-\rho)/4}.
\end{align*}
Taking $J=\mathcal A+\Theta c$ in \eqref{eq:translation}, with $\Theta$
independent of $(\mathcal A,\mathcal G)$, proves \eqref{fl:rate} and
\eqref{fl:riesz-wp} for the mixture since $(2-\rho)/4\ge1/4>\gamma$.

Finally, $\E e^{\mathrm i tY_0(h)}=e^{-v_ht^2/2}\E e^{\mathrm i t v_h\Theta}$
since $Y_0(h)=\eta_0(h)+v_h\Theta$. Gaussianity of $Y_0(h)$ would imply
that $\Theta$ is Gaussian, contradicting its boundedness and positive variance.
\end{proof}

\appendix

\section{Sharpness for stochastic integrals}\label{app:stochastic}

The exponent $b_*/4$ in \eqref{gau:conditional} is optimal for the class
of stochastic integrals in \Cref{prop:gaussian-comparison}.

\begin{corollary}\label{cor:outer}
Under the assumptions of \Cref{prop:gaussian-comparison}, for every
$Y$ as in that proposition and every $1\le p\le\infty$ we have
\begin{equation}\label{gau:outer}
 \big\|W_4\big(\Law(\mathcal M_N\mid Y),\Law(\mathcal M)\big)\big\|_{L^p}
 \le C_T N^{-b_*/\max\{4,p\}},
\end{equation}
where $1/\infty=0$. For each $0<b_*\le1$ there is a single sequence
of systems with product initial law and a fixed scalar Gaussian target
such that, with $Y$ the full initial sample, for all sufficiently large
$N$ and simultaneously for $1\le p\le\infty$ we have
\[
 \big\|W_1\big(\Law(\mathcal M_N(T)\mid Y),\Law(\mathcal M(T))\big)\big\|_{L^p}
 \ge c_T N^{-b_*/\max\{4,p\}} .
\]
The law of $\mathcal M$ has full support on
$\{y\in C([0,T])\colon y(0)=0\}$ and has positive definite covariance
at every finite set of distinct positive times. For the same
sequence the unconditional $W_1$ distance at the terminal time is
also bounded below by $c_T N^{-b_*/4}$.
\end{corollary}

\begin{proof}
For $A\in\sigma(Y)$ with $\Pp(A)>0$, the driving motions remain Brownian
under $\Pp(\cdot\mid A)$. The deterministic quadratic variation bound
in the proof of \Cref{prop:gaussian-comparison} and \eqref{gau:dyadic} give
\[
 \E[\ind_A\|\mathcal M_N\|_{\mathcal Y}^4]\le C_T\Pp(A),
 \qquad\text{hence}\qquad
 \E[\|\mathcal M_N\|_{\mathcal Y}^4\mid Y]\le C_T
 \quad\text{almost surely}.
\]
For \eqref{gau:outer} set $D_N=W_4(\Law(\mathcal M_N\mid Y),\Law(\mathcal M))$.
The triangle inequality via $\delta_0$ and \eqref{gau:conditional} give
\[
 \|D_N\|_{L^\infty}\le C_T,\qquad
 \|D_N\|_{L^p}\le
 \begin{cases}
 \|D_N\|_{L^4}\le C_TN^{-b_*/4},&1\le p\le4,\\
 \|D_N\|_{L^4}^{4/p}\|D_N\|_{L^\infty}^{1-4/p}
\le C_TN^{-b_*/p},&4<p<\infty.
 \end{cases}
\]

For the lower bound take $T=1$, $d=3$, $S=[0,1]^2$ and
$\mu_\tau=\mathrm{Unif}[0,1]\otimes\delta_0$. Use a single coordinate with
unit weights and set
\[
 \Phi_t(\tau,(u,x))=\ind_{\{\tau\le t\}}
 \big((1-t)\mathbf e_1+t\ind_{\{\tau\le1/2\}}\mathbf e_2+x\mathbf e_3\big).
\]
The kernel satisfies \eqref{gau:terminal}. The processes
$B_t^j=W(\ind_{[0,t]}\mathbf e_j)$, $j=1,2$, have independent standard
Brownian versions. Since $\mu_\tau$ is supported on $\{x=0\}$, we have
\[
 \mathcal M(t)=(1-t)B_t^1+tB^2_{t\wedge1/2},\qquad 0\le t\le1 .
\]
Let $y\in C([0,1])$ with $y(0)=0$. For Brownian motion $B$ and each
grid point $t_{J,i}$ the function $t\mapsto t\wedge t_{J,i}$ is affine
on each grid interval. Hence
\[
 \E[(B_t-(I_JB)(t))B_{t_{J,i}}]
 =t\wedge t_{J,i}-\big(I_J(\cdot\wedge t_{J,i})\big)(t)=0 .
\]
The jointly Gaussian processes $I_JB$ and $B-I_JB$ are therefore independent.
For $\varepsilon>0$ take $J$ large enough that
$\|y-I_Jy\|_\infty<\varepsilon/3$. Almost sure uniform convergence of
$I_JB$ and positivity of the joint density at positive grid times give
for all sufficiently large $J$
\[
 \Pp(\|B-y\|_\infty<\varepsilon)
 \ge\Pp(\|I_J(B-y)\|_\infty<\varepsilon/3)\Pp(\|B-I_J B\|_\infty<\varepsilon/3)>0 .
\]
Set $b_2(t)=2t y(1)$, $r(t)=y(t)-t b_2(t\wedge1/2)$ and
$b_{1,a}(t)=r(t)/((1-t)\vee a)$ for $0<a<1$. Since $r(0)=r(1)=0$,
both paths start at zero and
\[
 \sup_{0\le t\le1}|y(t)-(1-t)b_{1,a}(t)-t b_2(t\wedge1/2)|
 \le\sup_{1-a\le t\le1}|r(t)|\xrightarrow[a\downarrow0]{}0.
\]
Independence gives full support for $\mathcal M$. Linear interpolation
makes evaluation at distinct positive times surjective, so the covariance
matrix is positive definite. It\^o's formula gives
\[
 [\mathcal M]_1
 =\int_0^1\big((1-\tau)^2+\tau^2\ind_{\{\tau\le1/2\}}\big)\dd\tau
 =\tfrac38 .
\]
With terminal time fixed at $1$, the martingale
$L_r=W(\ind_{[0,r]}\Phi_1)=B^2_{r\wedge1/2}$ satisfies
\[
 L_1=\mathcal M(1),\qquad
 [L]_r=\int_0^r\!\int|\Phi_1(\tau,z)|^2\dd\mu_\tau(z)\dd\tau
 =r\wedge\tfrac12 .
\]

Let $U_i$ be independent uniform variables on $[0,1]$, independent of
the driving Brownian motions $B_i$, and let $Y=((U_i,0))_{i=1}^N$.
Use the filtration generated by $Y$ and the $B_i$. Set
\[
 E=\{\min_i U_i\le1-(1-N^{-b_*})^{1/N}\},\qquad
 k=\begin{cases}
 N &\text{on } E,\\
 \lfloor N^{1-b_*/2}\rfloor &\text{on } E^c .
 \end{cases}
\]
Then $\Pp(E)=N^{-b_*}$ and
$\E[(k/N)^2]\le\Pp(E)+N^{-b_*}=2N^{-b_*}$.
Let $I$ index the $k$ smallest $U_i$, breaking ties by increasing index.
Write $B_i^j$ for component $j$ of $B_i$. With
$D=N^{-1/2}\sum_i B_i^2(1/2)$ and $\varepsilon=\sqrt{k/(24N)}$ set
\[
 Z_i(\tau)=\big(U_i,(\tau-1/2)_+\ind_{\{i\in I\}}
\ind_{\{\cos(D/\varepsilon)\ge0\}}\big).
\]
Since $I,k$ are $\sigma(Y)$-measurable and $D$ is measurable at time $1/2$,
the processes are continuous and adapted. The integrands are therefore
left-continuous and predictable.
At most $k$ terms differ from $g(U_i,0)$. Thus
\begin{align*}
 \E\left|\frac1N\sum_i g(Z_i(\tau))-\int g\dd\mu_\tau\right|^2
 &\le \frac2N\operatorname{Var}(g(U_1,0))
 +8\E[(k/N)^2]\|g\|_\infty^2\\
 &\le18N^{-b_*}\|g\|_\infty^2 .
\end{align*}
At the terminal time we have
\[
 \mathcal M_N(1)=D+\varepsilon\ind_{\{\cos(D/\varepsilon)\ge0\}}G,\qquad
 G=\sqrt{24/k}\sum_{i\in I}\int_{1/2}^1(\tau-1/2)\dd B_i^3(\tau).
\]
Independence of the Brownian components gives
\[
 \Law(D\mid Y)=\mathcal N(0,1/2),\qquad
 \Law(G\mid Y,D)=\mathcal N\left(0,\frac{24}{k}\sum_{i\in I}
 \int_{1/2}^1(\tau-1/2)^2\dd\tau\right)=\mathcal N(0,1).
\]
For $0<a\le1/\sqrt{24}$ the function $F_a(x)=a(\cos(x/a)-1)$ on $\R$
satisfies $-2a\le F_a\le0$ and $\|F_a'\|_\infty\le1$.
Take $\mathcal M$ independent of $Y$. Then
$\Law(\mathcal M(1)\mid Y)=\Law(D\mid Y)$ almost surely.
The Gaussian characteristic function gives
\begin{align*}
 \E[\cos(\mathcal M_N(1)/\varepsilon)\mid Y,D]
 &=\cos(D/\varepsilon)-(1-e^{-1/2})(\cos(D/\varepsilon))_+,\\
 \E\cos(D/a)&=e^{-1/(4a^2)},\qquad
 \E\cos^2(D/a)=\tfrac12(1+e^{-1/a^2}).
\end{align*}
Independence of $D$ and $Y$ and the inequality $2x_+\ge x+x^2$
for $|x|\le1$ imply
\[
 \E[(\cos(D/\varepsilon))_+\mid Y]
 \ge\tfrac12 e^{-1/(4\varepsilon^2)}+\tfrac14(1+e^{-1/\varepsilon^2})\ge\tfrac14.
\]
On each of the events $E,E^c\in\sigma(Y)$ the value of $\varepsilon$ is fixed.
Since evaluation at $1$ is $1$-Lipschitz and $W_1\le W_4$, testing with
$F_\varepsilon$ gives almost surely
\begin{align*}
 D_N&\ge W_1\big(\Law(\mathcal M_N(1)\mid Y),\Law(\mathcal M(1))\big)\\
&\ge \E[F_\varepsilon(\mathcal M(1))-F_\varepsilon(\mathcal M_N(1))\mid Y]\\
 &=\varepsilon(1-e^{-1/2})\E[(\cos(D/\varepsilon))_+\mid Y]\\
 &
 \ge c\varepsilon
\end{align*}
with $c=(1-e^{-1/2})/4$. Using $\lfloor x\rfloor\ge x/2$ for $x\ge1$ we obtain
\[
 \varepsilon_0:=\sqrt{\frac{\lfloor N^{1-b_*/2}\rfloor}{24N}}
 \ge \frac{N^{-b_*/4}}{\sqrt{48}},\qquad
 \varepsilon=\varepsilon_0\ind_{E^c}+\ind_E/\sqrt{24}.
\]
Thus $\Pp(E)=N^{-b_*}$ gives for $1\le p\le\infty$
\[
 \|\varepsilon\|_{L^p}
 \ge \max\{\varepsilon_0,\,N^{-b_*/p}/\sqrt{24}\}
 \ge c' N^{-b_*/\max\{4,p\}} .
\]
For the unconditional laws take the deterministic test $F_{\varepsilon_0}$.
The conditional expectation of the difference is at least
$c\varepsilon_0$ on $E^c$ and at least $-2\varepsilon_0$ on $E$.
Averaging gives for all sufficiently large $N$
\begin{align*}
 W_1\big(\Law(\mathcal M_N(1)),\Law(\mathcal M(1))\big)
&\ge \E F_{\varepsilon_0}(\mathcal M(1))-\E F_{\varepsilon_0}(\mathcal M_N(1))\\
 &\ge \varepsilon_0\big(c\,\Pp(E^c)-2\Pp(E)\big)
 \ge \tfrac12 c\varepsilon_0 .
\end{align*}
Brownian scaling extends the construction to $[0,T]$ by taking
\[
 B_i^{(T)}(t)=\sqrt T B_i(t/T),\qquad Z_i^{(T)}(t)=Z_i(t/T),\qquad
 \Phi_t^{(T)}(\tau,z)=T^{-1/2}\Phi_{t/T}(\tau/T,z).\qedhere
\]
\end{proof}

\Needspace{7\baselineskip}
\subsection*{Data availability.}
No datasets were generated or analysed in this study.

\subsection*{Declaration of competing interest}
The authors declare that they have no known competing financial interests or personal relationships that could have appeared to influence the work reported in this paper.

\subsection*{Statement of AI usage}
During the preparation of this work, the authors used ChatGPT 6.3 for language editing and as an auxiliary tool for some algebraic manipulations and derivation checks. All mathematical results, proofs, and references were independently verified by the authors, who take full responsibility for the content of the publication.

\phantomsection

\end{document}